\documentclass[11pt,a4paper]{article}
\usepackage[T1]{fontenc}
\usepackage[margin=28mm,top=26mm,bottom=26mm,footskip=24pt]{geometry}
\usepackage{lmodern,amsmath,mathtools,amssymb,amsthm,microtype,booktabs,tabularx,array,enumitem,xcolor,tikz}
\usetikzlibrary{arrows.meta,positioning}
\definecolor{ink}{RGB}{17,57,86}
\definecolor{sea}{RGB}{5,97,94}
\colorlet{greenink}{sea}
\usepackage[colorlinks=true,linkcolor=ink,citecolor=sea,urlcolor=sea,bookmarksnumbered=true,pdftitle={Absolute continuity and sharp integrability thresholds for algebraic Bernoulli convolutions outside the Salem case}]{hyperref}
\newtheorem{theorem}{Theorem}[section]
\newtheorem{lemma}[theorem]{Lemma}
\newtheorem{proposition}[theorem]{Proposition}
\newtheorem{corollary}[theorem]{Corollary}
\newtheorem{mainthm}{Theorem}

\newtheorem{maincor}[mainthm]{Corollary}
\theoremstyle{definition}
\newtheorem{definition}[theorem]{Definition}
\newtheorem{example}[theorem]{Example}

\newcommand{\A}{\mathcal A}
\newcommand{\I}{\mathcal I}
\newcommand{\stage}[1]{\par\medskip{\bfseries\sffamily\color{greenink}#1}\par\nopagebreak}
\newcommand{\lead}[1]{\par\smallskip\noindent\textbf{#1}\enspace}
\newcommand{\R}{\mathbb R}
\newcommand{\Z}{\mathbb Z}
\newcommand{\Q}{\mathbb Q}

\newcommand{\E}{\mathbb E}
\newcommand{\Prob}{\mathbb P}
\newcommand{\HH}{\mathsf H}
\newcommand{\ind}{\mathbf 1}
\newcommand{\dist}{\operatorname{dist}}

\newcommand{\rr}[1]{[#1]_u}

\newcommand{\ii}{\mathrm i}

\newcommand{\ex}{\mathcal E}
\newcommand{\act}{\mathcal G}
\newcommand{\Nm}{\operatorname{N}}

\newcommand{\ee}[1]{\mathrm e^{2\pi\ii #1}}
\newcommand{\V}{\mathcal V}
\newcommand{\cX}{\mathcal X}
\newcommand{\cH}{\mathcal H}

\newcommand{\cB}{\mathcal B}

\newcommand{\cP}{\mathcal P}
\newcommand{\cJ}{\mathcal J}
\newcommand{\eps}{\varepsilon}

\numberwithin{equation}{section}
\setlist{leftmargin=1.7em,topsep=3pt,itemsep=3pt,parsep=1pt}
\allowdisplaybreaks[2]
\hypersetup{linktoc=all,bookmarksdepth=2,pdfauthor={Guozheng Cheng, Xiang Fang, Xueqing Ma, Hongli Zhang}}
\newcommand{\TermEntry}[4]{\hyperref[#3]{#1}&$#2$&
   \hyperref[#3]{\ref*{#4}}&\pageref{#3}\\}

\begin{document}

\title{\bfseries\Large Absolute continuity and sharp integrability thresholds for\\[2pt]
algebraic Bernoulli convolutions outside the Salem case}
\author{Guozheng Cheng\quad Xiang Fang\quad Xueqing Ma\quad Hongli Zhang}
\date{\vspace{-1.3em}}
\maketitle

\begin{abstract}
This paper continues our work on rational Bernoulli
convolutions \cite{Rational}.
Much of the proof follows the Fourier and entropy arguments used there.

We now consider algebraic ratios $\lambda\in(1/2,1)$ whose
reciprocals are not Salem numbers.
Let $S=\sum_{j=0}^{\infty}\lambda^j X_j$, where the $X_j$ are
independent binary digits with $\Prob(X_j=1)=v\in(0,1)$.
Parallel to the rational case, we show that the law of $S$ is
absolutely continuous exactly when the Shannon entropy rate
exceeds $\log(1/\lambda)$.
Otherwise it is singular.
For $1<r<\infty$, the law has an $L^r(\R)$ density exactly when
the R\'enyi entropy rate of order $r$ exceeds the same threshold.

As in the rational case, we count how often rounding the terms
of a geometric progression breaks their linear recurrence.
Here rounding errors can persist even when the recurrence holds.
\end{abstract}

\pdfbookmark[1]{Contents}{contents}
\begingroup
\small
\setlength{\baselineskip}{11pt}
\setlength{\parskip}{0pt}
\hypersetup{linkcolor=black}
\makeatletter
\renewcommand*\l@section[2]{\addpenalty{-150}\vskip .09em plus .04em
  \begingroup\bfseries\@dottedtocline{1}{0em}{2.1em}{#1}{#2}\endgroup}
\renewcommand*\l@subsection{\@dottedtocline{2}{2.1em}{2.9em}}
\makeatother
\tableofcontents
\endgroup
\clearpage

\section{Introduction}\label{sec:main}

Let $X_0,X_1,\ldots$ be independent random variables with
$\Prob(X_j=1)=v$ and $\Prob(X_j=0)=1-v$ for $j\ge0$, where $0<v<1$.
For $1/2<\lambda<1$ we consider the Bernoulli convolution
\begin{equation}\label{eq:series}
 \mu_{\lambda,v}=\operatorname{law}(S),\qquad
 S=\sum_{j=0}^{\infty}\lambda^j X_j,\qquad \beta=\lambda^{-1}.
\end{equation}
The questions we shall address in this paper are:
(1) When is $\mu_{\lambda,v}$ absolutely continuous?
(2) If it has a density $f$, for which $1<r<\infty$ 
is $\int_{\R} f(x)^r\,dx$ finite?

\subsection{Exact overlaps and overlapping intervals}

For $n\ge1$, we put
\begin{equation}\label{eq:partial}
 S_n^\beta=\sum_{j=0}^{n-1}\beta^{n-1-j}X_j
          =\beta^{n-1}\sum_{j=0}^{n-1}\lambda^j X_j .
\end{equation}
As an example we  consider $\beta=\sqrt\theta$, where $\theta>1$ satisfies
\begin{equation}\label{eq:quartic}
                 \theta^4-\theta^3-\theta^2-\theta+1=0 .
\end{equation}
The words $100000001$ and $001010100$ have the same value,
since $\beta^8+1=\beta^6+\beta^4+\beta^2$. They contribute to the
same location for every choice of the remaining digits. We therefore
add their probabilities. Equality of the values of two distinct words
of the same length is
\phantomsection\label{idx:words}called an \emph{exact overlap}.

Now we compare $101$ with $010$. We have $1.31<\beta<1.32$ by
\eqref{eq:thetabounds}. The difference of their values is
$\beta^2-\beta+1$, smaller than the possible range $1/(\beta-1)$ of
the tail in these units. The two intervals overlap. Yet no finite
extensions of the same length can make these values agree.
Indeed, such an equality would also hold at the conjugate $-\beta$.
There the difference is $\beta^2+\beta+1$, larger than the entire
range available to a difference of tails, since the absolute difference
of the tails at $-\beta$ is at most $\sum_{j\ge1}\beta^{-j}=1/(\beta-1)$.
We check the conjugacy in Section~\ref{sec:split}.

Once we have combined equal partial sums, how much more probability
can the overlap of the intervals contribute?

\subsection{Definition of \texorpdfstring{$h_r(v)$}{hr(v)} and main results}\label{sub:criteria}

\phantomsection\label{idx:ps}We write $p_{n,v}$ for the law of $S_n^\beta$ and $\V_n$ for its support.
For $z\in\V_n$, the mass $p_{n,v}(z)$ is the sum of the probabilities
of all length-$n$ words with value $z$. \phantomsection\label{idx:entropy}For a probability vector
$P=(P_i)_{i\in I}$ on a finite set $I$, we let
\[
 H_1(P)=-\sum_{i\in I}P_i\log P_i,\qquad
 H_\infty(P)=-\log\max_{i\in I}P_i ,
\]
\[
 H_r(P)=\frac{1}{1-r}\log\sum_{i\in I}P_i^r\qquad(1<r<\infty).
\]
Here $H_1$ is Shannon entropy and $H_r$ is R\'enyi entropy
of order $r$ for $1<r\le\infty$. We also write $\HH(Y)$ for
the Shannon entropy of a finite-valued random variable $Y$.
We use natural logarithms and the convention $0\log0=0$. We set
\begin{equation}\label{eq:rates}
 h_r(v)=\lim_{n\to\infty}\frac{H_r(p_{n,v})}{n}
 \quad(1\le r\le\infty),\qquad \chi=\log\beta .
\end{equation}
For each algebraic $\beta\in(1,2)$ the limits exist and are jointly
continuous in $(r,v)$, including at $r=1$ and $r=\infty$
(Section~\ref{sec:split}). We usually fix $\beta$.
When the base varies we write $h_r(\beta,v)$.
For fair digits, $h_1(1/2)$ is the Garsia entropy
\cite{Garsia63}. More generally, $h_1(v)=H(\beta,1-v)$ in the
notation of Akiyama, Feng, Kempton and Persson \cite[Section~1.1]{AFKP},
where the second argument is the probability of the digit zero.
We use the unnormalized entropy rate, without dividing by $\chi$.

\phantomsection\label{idx:sal}A Salem number is a real algebraic integer greater than one whose other
conjugates have modulus at most one, with at least one on the unit circle.
The exclusion of Salem numbers in the following theorems still allows
conjugates of modulus one.

\begin{mainthm}\label{thm:A}
Let $\beta\in(1,2)$ be algebraic and not a Salem number.
We put $\lambda=\beta^{-1}$ and let $0<v<1$. For the law
$\mu_{\lambda,v}$ in \eqref{eq:series} and the quantities in \eqref{eq:rates},
\[
 \mu_{\lambda,v}\ll dx\quad\Longleftrightarrow\quad h_1(v)>\chi .
\]
If $h_1(v)\le\chi$, then $\mu_{\lambda,v}$ is singular with respect
to Lebesgue measure.
\end{mainthm}

\begin{mainthm}\label{thm:B}
Let $\beta,\lambda,v$ and $\mu_{\lambda,v}$ be as in
Theorem~\ref{thm:A}. For each $1<r<\infty$, with $h_r(v)$ and
$\chi$ defined by \eqref{eq:rates},
\[
 \mu_{\lambda,v}\text{ has a density in }L^r(\R)
 \quad\Longleftrightarrow\quad h_r(v)>\chi .
\]
\end{mainthm}

\begin{maincor}\label{cor:C}
Under the hypotheses of Theorem~\ref{thm:A}, the measure
$\mu_{\lambda,v}$ has a density belonging to every $L^r(\R)$,
$1\le r<\infty$, if and only if the rates in \eqref{eq:rates} satisfy
\[
 h_1(v)>\chi\qquad\text{and}\qquad h_\infty(v)\ge\chi .
\]
\end{maincor}

At a finite order $1<r<\infty$, equality $h_r(v)=\chi$
excludes an $L^r(\R)$ density.

At infinity, if $h_\infty(v)=\chi$ and $h_1(v)>\chi$, there is
a density belonging to every $L^s(\R)$ with $1\le s<\infty$.
Corollary~\ref{cor:C} does not say whether this density
belongs to $L^\infty(\R)$.

Hochman \cite[Conjecture~3.1]{HochmanICM} formulated an
absolute continuity conjecture for self-similar measures on
the line without exact overlaps and with Lyapunov dimension
greater than one.
Simon and V\'ag\'o \cite{SimonVago} showed that this
prediction fails in general by exhibiting singular
homogeneous self-similar measures without exact overlaps
and with similarity dimension greater than one.
Varj\'u \cite[Section~6.2]{VarjuSurvey} emphasized that
the prediction might nevertheless hold for Bernoulli
convolutions.
For algebraic $\lambda\in(1/2,1)$ without exact overlaps,
the base $\beta=\lambda^{-1}$ cannot be Salem, by the
counting argument following \eqref{eq:Lambda}.
Theorem~\ref{thm:A} therefore confirms this prediction
in this family whenever $H_1(1-v,v)>\chi$.
Shmerkin \cite[p.~285]{Sh} suggested that, in the absence
of exact overlaps, a self-similar measure on the line
with $L^r$ similarity dimension greater than one should
have a density in $L^r(\R)$.
For each $1<r<\infty$, Theorem~\ref{thm:B} confirms this
prediction in the same family whenever $H_r(1-v,v)>\chi$.

When all words of each length have distinct values, $h_r(v)=H_r(1-v,v)$.
This includes rational $\lambda$ and gives the criteria
of  \cite[Theorems~A and~B, Corollary~C]{Rational}. In the presence of
exact overlaps, replacing $h_r(v)$ by $H_r(1-v,v)$ can give a wrong
answer at any prescribed order above two.

\begin{mainthm}\label{thm:cutoffs}
Let $\theta>1$ be the root of \eqref{eq:quartic}, $\beta=\sqrt\theta$,
$\lambda=\beta^{-1}$ and $\chi=\log\beta$. We consider $\mu_{\lambda,v}$
from \eqref{eq:series} and the rates in \eqref{eq:rates}.
\begin{enumerate}[label=\textup{(\roman*)}]
\item At $v=1/8$ there is a density in $L^{1+\eps}(\R)$ for some
$\eps>0$, but no density in $L^2(\R)$. At $v=1/2$ the density belongs
to every $L^s(\R)$ with $1\le s<\infty$.
\item For every $2<r<\infty$ there exists $v_r\in(1/8,3/8)$
such that the density belongs to $L^s(\R)$ exactly for $1\le s<r$
among finite orders. At the excluded endpoint $H_r(1-v_r,v_r)>\chi$.
\item We can choose the $v_r$ so that
\[
 v_r<v_t\quad(2<r<t<\infty),\qquad
 v_\infty:=\lim_{r\to\infty}v_r<3/8.
\]
Then $h_\infty(v_\infty)=\chi$ and the density of
$\mu_{\lambda,v_\infty}$ belongs to $L^s(\R)$
for every $1\le s<\infty$.
\end{enumerate}
\end{mainthm}

For each $2<r<\infty$, we take $v_r$ to be the least
$v\in[1/8,3/8]$ such that $h_r(v)\ge\chi$.
With this choice, we obtain the strict inequalities in
\textup{(iii)} without assuming that $h_r(v)$ is monotone
in $v$.

\subsection{From individual masses to a density}
To see how the intersections of intervals enter Theorem~\ref{thm:B},
\phantomsection\label{idx:interval} we put $L_*=(1-\lambda)^{-1}$,
set $\ell_n=\lambda^n L_*$ and distribute
$p_{n,v}(z)$ uniformly on $J_{n,z}$, the range of $S$
given $S_n^\beta=z$. Thus
\[
 J_{n,z}=\beta^{1-n}z+[0,\ell_n],\qquad
 g_n=\ell_n^{-1}\sum_{z\in\V_n} p_{n,v}(z)\ind_{J_{n,z}} .
\]
For fair digits and $x\in[0,L_*]$, $2^n\ell_n g_n(x)$ counts
the length-$n$ prefixes of $\beta$-expansions of $x/\beta$
in the convention of Kempton \cite[Sections~1--2]{Kempton}.
The contribution from each interval alone gives
\begin{equation}\label{eq:interval}
 \ell_n^{1-r}\sum_{z\in\V_n} p_{n,v}(z)^r\le\int_{\R}g_n(x)^r\,dx
       \qquad (1<r<\infty).
\end{equation}
On the other hand,
\[
   \sup_{n\ge1}\|g_n\|_r<\infty
       \quad\Longleftrightarrow\quad \mu_{\lambda,v}=f\,dx,\quad f\in L^r(\R).
\]
Indeed, let $U_n$ be uniform on $[0,\ell_n]$ and independent of
the digits $X_0,\ldots,X_{n-1}$. Replace the tail of $S$ by $U_n$.
Conditional on the first $n$ digits, the resulting sum is uniform
on the corresponding interval $J_{n,z}$, where $z=S_n^\beta$.
Weighting these conditional densities by the probabilities of the
prefixes and grouping equal values of $z$ gives $g_n$.
Since both the original tail and $U_n$ lie in $[0,\ell_n]$,
the replacement changes $S$ by at most $\ell_n$. Hence
$g_n\,dx$ converges weakly to $\mu_{\lambda,v}$.
If $(g_n)$ is bounded in $L^r(\R)$, reflexivity for $1<r<\infty$
gives a subsequence converging weakly in $L^r$ to some $f\in L^r$.
Testing against continuous compactly supported functions identifies
$f\,dx$ with $\mu_{\lambda,v}$.
Conversely, $\ell_n g_n(x)\le\mu_{\lambda,v}([x-\ell_n,x+\ell_n])$,
since each prefix counted at $x$ forces the actual sum into that
interval. Averaging translates of $f$ gives $\|g_n\|_r\le2\|f\|_r$.

When $h_r(v)>\chi$, the left-hand side of \eqref{eq:interval} tends to
zero exponentially. The right-hand side is bounded away from zero, since
$g_n$ has integral one on a fixed interval. Thus all the individual
contributions together can account for a vanishing fraction of the
integral. The question is whether the remaining contributions can
make the integral unbounded.

\subsection{Earlier results and the scope of the criteria}

\lead{Varying the contraction.}
For fair digits, Erd\H os proved singularity at reciprocal Pisot
parameters \cite{Erdos} and absolute continuity for almost every
contraction sufficiently close to one \cite{Erdos40}.
Solomyak \cite{Solomyak} proved that the density belongs to $L^2(\R)$
for almost every $\lambda\in(1/2,1)$. For each fixed
$v\in[1/3,2/3]$, Peres and Solomyak \cite[Corollary~1.4]{PS}
proved absolute continuity for almost every $\lambda$ satisfying
$H_1(1-v,v)>\chi$. For each fixed $1<r\le2$, they also obtained
an $L^r$ density for almost every $\lambda$ satisfying
$H_r(1-v,v)>\chi$ in the same range of biases.
For background see \cite{PSS,SolNotes,VarjuSurvey}.

For biased digits, Shmerkin \cite[Theorem~1.1]{ShmerkinAC}
proved absolute continuity under $H_1(1-v,v)>\chi$ outside a set of
contractions of Hausdorff dimension zero. Shmerkin and Solomyak
\cite[Theorem~A]{SS} obtained an $L^s$ density for some $s>1$
under the same entropy condition, again outside a set of dimension
zero. For a prescribed $r>1$, Shmerkin \cite[Theorem~9.2]{Shmerkin}
obtained an $L^r$ density under $H_r(1-v,v)>\chi$ with an exceptional
set of dimension zero. Such a set could contain every algebraic $\lambda\in(1/2,1)$.

\lead{A fixed contraction.}
For fair digits, Breuillard and Varj\'u \cite[Theorem~1]{BV} showed that a
drop in dimension forces close approximation by algebraic parameters
with a dimension drop. Varj\'u \cite{VarjuAnnals} proved that
$\dim_H\mu_{\lambda,1/2}=1$ for every transcendental
$\lambda\in(1/2,1)$. 
For fair digits, Garsia \cite{Garsia62} proved that
the Bernoulli convolution has a bounded density
when $\beta$ is an algebraic integer of norm $\pm2$
and all its conjugates have modulus greater than one.
Breuillard and Varj\'u \cite[Theorem~5]{BVEntropy}
gave bounds for the Garsia entropy in terms of
the Mahler measure.
For each fixed $0<v<1$, Varj\'u \cite[Theorem~1]{Varju}
obtained a density in $L\log L$ for algebraic $\lambda$
sufficiently close to one in terms of its Mahler measure and $v$.
Kittle \cite{Kittle24} gave a criterion involving the Garsia
entropy, the splitting rate and the contraction ratio.
For fair digits without exact overlaps, his Theorem~1.3 gives
a condition in terms of $\lambda$ and its Mahler measure.
For fair digits, Kittle and Kogler
\cite[Corollary~1.15]{KKInhomogeneous} improved the dependence
on the Mahler measure in Varj\'u's absolute continuity criterion.
Streck \cite[Theorems~1.2 and~1.3]{Streck}
proved that, for self-similar measures with a finitely
supported integer-valued digit distribution and an algebraic
contraction $\lambda$ whose conjugates all have modulus
less than one, Garsia entropy equal to the logarithm of
the Mahler measure of $\lambda$ implies a bounded density
and power Fourier decay.
For fair digits, the criterion in \cite[Theorem~2.1]{OAI}
distinguishes singularity from absolute continuity for both
algebraic and transcendental $\lambda$.
The singularity criterion involves one-sided approximations
$0<u-\lambda\le 4^{-n}$ for arbitrarily large $n$, with $u$
drawn from specified finite sets of real algebraic units
subject to additional counting conditions.
Kempton \cite[Theorem~2.1]{Kempton} and, more recently,
Paik and Shmalo \cite[Theorem~1]{PaikShmalo} gave criteria
for absolute continuity of fair Bernoulli
convolutions based on prefix counts.
Batsis and Kempton \cite[Proposition~1.1]{BK}
gave a sufficient condition for absolute continuity
in terms of the growth of the number of pairs
of cylinder intervals with overlapping interiors.
Our criteria use the laws $p_{n,v}$ at the given algebraic base
and allow all $0<v<1$. We assume that $\beta$ is not a Salem number.
For a strict dimension drop when $v=1/2$ and $\beta$
is a quartic Salem number, see \cite[Theorem~1.1]{Quartic}.

\lead{Dimension and integrability.}
For algebraic $\lambda$, with or without exact overlaps,
Hochman's results \cite[Theorem~1.3 and Lemma~5.10]{Hochman}
give
\[
 \dim_H\mu_{\lambda,v}=\min\{1,h_1(v)/\chi\}.
\]
See also the random walk formulation in
\cite[Theorem~2.6]{HochmanICM} and the biased formula in
\cite[equation~(1)]{AFKP}. Indeed, the level-$n$ maps all have
slope $\lambda^n$, and their translations have law $p_{n,v}$
rescaled by $\beta^{1-n}$.
Shmerkin \cite[Corollary~17]{Sh} obtained the parallel formula
\[
 D_r(\mu_{\lambda,v})=\min\{1,h_r(v)/\chi\}\qquad(1<r<\infty),
\]
where $D_r$ is defined in \eqref{eq:dimensiondef}.
Both formulas include Salem bases.

For non-Salem $\beta$, Theorem~\ref{thm:A} gives singularity
at $h_1(v)=\chi$, even though $\dim_H\mu_{\lambda,v}=1$.
In the absence of exact overlaps, singularity at this equality
also follows from \cite[Theorem~1.1(ii)]{NW}, since $1-v$ and $v$
cannot both equal $\lambda>1/2$.
Likewise, for non-Salem $\beta$ and $1<r<\infty$, equality
$h_r(v)=\chi$ gives $D_r(\mu_{\lambda,v})=1$, while
Theorem~\ref{thm:B} rules out an $L^r$ density.
Feng and Wang \cite[Theorems~1.1 and~1.2]{FW} constructed
non-Pisot examples with fair digits for which no $L^2$ density
exists. They also showed \cite[Theorem~1.5]{FW} that whenever
there is an exact overlap, there is an interval of biases for
which $H_1(1-v,v)>\chi$ and the measure is singular.
In Theorem~\ref{thm:cutoffs}(ii), for each $2<r<\infty$
we choose a bias at a single fixed base for which
$H_r(1-v,v)>\chi$ and the density belongs to every $L^s$
with $1\le s<r$ but fails to belong to $L^r$.

\lead{Recent entropy and integrability results.}
For fair digits and algebraic $\lambda$, Kittle and Kogler
\cite[Theorem~1.1]{KKEntropy} proved that $h_1(1/2)>\chi$
implies absolute continuity, allowing exact overlaps.
Their higher integrability theorem \cite[Theorem~1.1]{KK}
gives an $L^s$ density for some $s>1$ whenever a self-similar
measure on the line is absolutely continuous.
For algebraic non-Salem $\beta$, Theorem~\ref{thm:A} gives
both directions for every $0<v<1$, and Theorem~\ref{thm:B}
decides membership in each prescribed $L^r$, $1<r<\infty$.

\phantomsection\label{idx:projection}\lead{The projection $(x,y)\mapsto x+3^{-1/2}y$.}
Let $b\ge2$ be an integer. Let $(U_n,V_n)$, $n\ge1$, be independent
random vectors in $\{0,\ldots,b-1\}^2$ with
$\Prob(U_n=i,V_n=j)=p_{ij}$ for every $n$.
Suppose that $\{(i,j):p_{ij}>0\}$ is not contained in a line.
For every real algebraic irrational $a$, Jiang and Xi
\cite[Theorem~1.2]{JX} proved that
\[
 \sum_{n\ge1} b^{-n}(U_n+aV_n)
 \text{ has an }L^2(\R)\text{ density}
 \quad\Longleftrightarrow\quad
 \sum_{i,j=0}^{b-1}p_{ij}^2<\frac1b .
\]
At $\lambda=3^{-1/2}$, separating even and odd digits gives
\[
 S=\sum_{j=0}^{\infty}3^{-j}X_{2j}
      +3^{-1/2}\sum_{j=0}^{\infty}3^{-j}X_{2j+1}.
\]
The two sums are independent. Taking $U_n=X_{2n-2}$ and
$V_n=X_{2n-1}$ for $n\ge1$, we see that the projection above
with $b=3$ and $a=3^{-1/2}$ is $S/3$. Scaling by three preserves
the existence of an $L^2$ density. The nonzero digit weights are
$p_{00}=(1-v)^2$, $p_{01}=p_{10}=v(1-v)$ and $p_{11}=v^2$.
The condition in base three is
\[
 \sum_{(i,j)\in\{0,1\}^2}p_{ij}^2
       =\big(v^2+(1-v)^2\big)^2<1/3.
\]
Thus, by \cite[Corollary~3.4]{JX},
\[
 \mu_{3^{-1/2},v}\text{ has an }L^2(\R)\text{ density}
 \quad\Longleftrightarrow\quad v^2+(1-v)^2<3^{-1/2}.
\]
This is also Theorem~\ref{thm:B} at $r=2$. Indeed, $\sqrt3$ is
not an algebraic unit, so Lemma~\ref{lem:split} rules out exact overlaps and
$h_2(v)=-\log(v^2+(1-v)^2)$. Under the same strict inequality,
Jiang and Xi also prove continuity of the density at $\lambda=3^{-1/4}$
\cite[Corollary~3.4]{JX}.

\lead{Concurrent work.}
After submitting \cite{Rational}, we became aware of closely related
work on GitHub by Cohen \cite[Theorems~A and~B]{Cohen} and subsequently by
Hokanson \cite[Theorem~1.1]{Hokanson}.
In our setting, apart from the classical Pisot case, both give the
absolute continuity criterion of Theorem~\ref{thm:A}.
Cohen gives the criterion of Theorem~\ref{thm:B} for $r=2$ and
Hokanson for $1<r\le2$.
For $r>2$, both give the necessary inequality, and Cohen also gives
a sufficient condition in terms of $h_2(v)$.

\lead{From rational to algebraic parameters.}
We follow the rational argument of \cite{Rational}, including
Banthia's grouping of frequencies at $\lambda=2/3$ \cite{Banthia}.
Two features of algebraic bases require additional estimates.
First, several pairs of block values can give the same total.
Second, the minimal polynomial $P(Y)=\sum_{k=0}^d u_kY^k$ of
$\beta$ may have a root $\alpha$ with $|\alpha|=1$.
For the $\beta$ in Proposition~\ref{prop:bad},
there is a constant $c>0$ such that for every sufficiently
large $N$ one can choose $x\in\Z$ with
\[
 \sum_{k=0}^d u_k a_{j+k}=0\quad(0\le j<N),
 \qquad
 \sum_{j=0}^{N-1}|\beta^jx-a_j|^2\ge cN,
\]
where $a_j=\lfloor\beta^jx+1/2\rfloor$.
The second sum enters our estimate of the Fourier coefficients
(see \eqref{eq:phasePhi} and \eqref{eq:pathenergy}).
Section~\ref{sec:record} gives a single rule for selecting the intervals
on which the integers $a_j$ remain to be determined. We use this
rule both for $1<r<2$ and for $r>2$.

\subsection{Outline of the proofs}\label{sub:outline}

We first explain how overlapping intervals force strict inequalities
for the rates. For the converse we estimate the Fourier coefficients.
For $1<r<2$ and $r>2$, we use different consequences of the same bound
for $(\lfloor\beta^j x+1-u\rfloor)_j$, where $1/2\le u\le3/5$.
\lead{The loss of entropy at a cut.}
We split a random word of length $n+m$ into two blocks of lengths
$n$ and $m$. Their values $a$ and $b$ are independent, and the
value of the word is $\beta^m a+b$.
If there is an exact overlap, the total may fail to determine the pair.
Lemma~\ref{lem:split} bounds the number of possible pairs by
$B_n=O_\beta(n^{u_*})$, independently of $m$. Here $u_*$ counts the
conjugates of modulus one. To see why $m$ drops out, compare two
decompositions. The difference of their first entries can be written
both in nonnegative powers of $\beta$ and in strictly negative powers.
At each conjugate off the unit circle one of these expressions is
bounded by a geometric series. At a conjugate on the unit circle
the first expression is bounded by $n$. The algebraic norm then
gives separation of the first entries. In particular,
\[
 0\le H_r(p_{n,v})-n h_r(v)\le\log B_n\qquad(1\le r\le\infty).
\]
This uniform approximation gives continuity of the rates. It also
explains why strictness at a single length need not imply strictness
for the rate.

\lead{Why equality is excluded.}
If $d\mu_{\lambda,v}=f\,dx$, Lemma~\ref{lem:positivity} gives
$f(x)>0$ for a.e.\ $x\in[0,L_*]$. We look for two blocks
whose intervals overlap in positive length, although no equal-length
extensions of the blocks have the same value. In the absence of exact
overlaps the digits $0$ and $1$ suffice. With exact overlaps, $\beta$
is an algebraic unit. The Pisot case is singular by the Fourier
argument in Section~\ref{sub:pisot}. Since Salem numbers are excluded,
there is now a conjugate $\gamma\ne\beta$ with $|\gamma|>1$.
Lemma~\ref{lem:pair} constructs the blocks so far apart at $\gamma$
that no subsequent digits can cancel the difference.

At order one we identify just these two blocks by a common label,
leaving all other blocks distinct. Given this label, the infinite sum
still leaves some uncertainty. The exact finite value and the label
determine the block, however long the continuation. Applying the entropy chain rule
at successive cuts gives a gain $\delta>0$ per block of length $m$,
so $h_1(v)\ge\chi+\delta/m$ (Proposition~\ref{prop:strictShannon}).

For $r>1$, a single cut suffices when all word values are distinct.
In the presence of exact overlaps we partition the pair of values at
$\beta$ and $\gamma$ into boxes of fixed size. If $P_k$ is the law of
the box after $k$ digits, Lemma~\ref{lem:boxes} gives
$H_r(P_k)\le k h_r(v)+O(1)$. A bounded error is essential here.
Along a sampled sequence, replacing one of the two blocks by the
other at successive cuts gives disjoint sets of sequences. Their
density contributions at the sampled point tend to zero. In the proof of Proposition~\ref{prop:strictPower}, we show that
if $\mu_{\lambda,v}$ has an $L^r$ density, then
$H_r(P_k)-k\chi\to\infty$ as $k\to\infty$ through multiples of $m$.
This excludes $h_r(v)\le\chi$.

\lead{A recurrence for the rounded phases.}
For sufficiency, we put the support in one period of length $T>L_*$
and write $b_h(v)$ for the Fourier coefficient at $h\in\Z$.
Independence gives
\[
 |b_h(v)|^2\le \exp\{-4v(1-v)C(h)\},\qquad
 C(h)=\sum_{j=0}^{\infty}\sin^2(\pi\lambda^j h/T).
\]
The problem is to sum over frequencies for which many phases are
close to integers. Reverse the first $N$ phases and write them as
$\beta^j x$, where $x=\beta^{1-N}h/T$. Let $P(Y)=\sum_{a=0}^d u_aY^a$ be as in Section~\ref{sub:split}. Then
\[
 \sum_{a=0}^d u_a\beta^{j+a}x=\beta^jxP(\beta)=0.
\]
For $a_j=\lfloor\beta^jx+1/2\rfloor$, define the errors 
\[
 e_j=\sum_{a=0}^d u_a a_{j+a},\qquad 0\le j<N.
\]
We include $d$ further phases to define these errors at the last steps.

On any interval where $e_j=0$, we have
$a_j=\sum_{P(\alpha)=0}c_\alpha\alpha^j$
where the coefficients $c_\alpha$ may depend on the interval. The terms
with $|\alpha|=1$ need not decay in either direction. Even if $e_j=0$ for all $l\le j<t$, we may have
\[
 \sum_{j=l}^{t-1}\nu_j=(t-l)\nu_l>0,
\]
where $\nu_j$ is defined in \eqref{eq:pathcost}. We therefore
add the squared moduli of these coordinates to the count, obtaining
$\A([0,N),x)$ in \eqref{eq:pathcost}. For the frequencies in
question this quantity is bounded by a constant times $1+C(h)$.

\lead{A bound independent of the length.}
A row consists of finitely many starting points with a common
$a_0$ and pairwise distinct values of $a_N$.
The dimension formula of Shmerkin
(Theorem~\ref{thm:dimension}) gives a first estimate for a weighted
sum over one row. It allows a factor $e^{\xi N}$ for arbitrarily
small $\xi>0$. This can still be too large if $\A([0,N),x)\le k$
with $k\ll N$.

Sections~\ref{sec:depth} and~\ref{sec:list} bound the information
needed to specify errors after a long stretch of the recurrence.
We use the quantity $\Lambda$ in \eqref{eq:Lambda},
\[
 \Lambda=\log u_d+
 \sum_{\substack{P(\alpha)=0\\ \alpha\ne\beta,\ |\alpha|>1}}
 \log|\alpha|.
\]
A strict entropy inequality
implies $\Lambda>0$, so the arithmetic estimate of
Theorem~\ref{thm:annulus} applies. Section~\ref{sec:det} adds
independent copies of the progressions with random shifts.
The estimate in terms of length applies once to their sum on each
interval between cuts. For each progression, let $j$ be its current index and put
$\Pi_j=(\epsilon,a'_0,\ldots,a'_{d-1},e'_0,\ldots,e'_{j-1})$.
The conditional entropies given these tuples yield
the lower bound \eqref{eq:low} for the entropy of the sum. We count the contribution at times when exactly one progression
satisfies \eqref{eq:rankrule} at its current index.
Comparing the two entropy bounds replaces the factor $e^{\xi N}$
by $C_\epsilon e^{\epsilon k}$ in \eqref{eq:gibbs}.

For $h_2(v)>\chi$, a sufficiently long block of length $b$ satisfies
\[
 B_b\beta^b\sum_{z\in\V_b}p_{b,v}(z)^2<1 .
\]
We apply Lemma~\ref{lem:circle} with $p=1$, using \eqref{eq:gibbs}
and the decay in Lemma~\ref{lem:reserve}. This gives
\[
 \sum_{h\in\Z} e^{2\sigma C(h)}|b_h(v)|^2<\infty
 \qquad\text{for some }\sigma>0 .
\]
In particular, Parseval's identity gives an $L^2$ density.

\begin{center}
\begin{tikzpicture}[box/.style={draw=ink!60,rounded corners=2pt,inner sep=5pt,
 align=center,font=\small,text width=5.65cm},
 arr/.style={-{Stealth[length=2mm]},color=ink!85}]
\node[box,text width=11cm] (a) at (0,0)
 {Sections~\ref{sec:paths}--\ref{sec:det}\quad Entropy of $(e_j)_{0\le j<N}$};
\node[box,fill=sea!5] (s) at (-3.48,-1.36)
 {Section~\ref{sec:square}\\ Weighted sums of Fourier coefficients};
\node[box,fill=sea!5] (g) at (3.48,-1.36)
 {Section~\ref{sec:record}\\ Selection of intervals};
\node[box] (l) at (-3.48,-3.52)
 {Sections~\ref{sec:conditional} and~\ref{sec:fraction}\\ Conditional measures and $1<r\le2$};
\node[box] (u) at (3.48,-3.52)
 {Sections~\ref{sec:rest}--\ref{sec:fair}\\ \eqref{eq:rest} and $F=T_tG_t$ for $r>2$};
\draw[arr](a.south-|s.north)--(s.north);
\draw[arr](a.south-|g.north)--(g.north);
\draw[arr](s.south)--(l.north);
\draw[arr](g.south)--(u.north);
\draw[arr](s.south east)--(u.north west);
\draw[arr,preaction={draw=white,line width=2.6pt}](g.south west)--(l.north east);
\end{tikzpicture}
\end{center}

\lead{Orders at most two.}
When $1<r<2$, the assumption $h_r(v)>\chi$ need not give
$h_2(v)>\chi$. Instead, we group block values of comparable
probability. Conditioning on the groups and independently replacing
a small proportion of digits gives random measures $\nu_\omega$
whose average is $\mu_{\lambda,v}$. For their Fourier coefficients
$b_h(\omega)$, it suffices by interpolation to prove
\[
 \E\left(\sum_{h\in\Z}|b_h(\omega)|^2\right)^{1-1/r}<\infty .
\]
Let $\pi_i$ be the probability of label $i$ and let $A_i$ be
as in \eqref{eq:factor}. Since $h_r(v)>\chi$, we can choose
$b,\delta_0,\eta$ so that
$\sum_i\pi_i A_i^p<1$ for $p=1-1/r$.
For groups of labels $w=(w_0,\ldots,w_{\ell-1})$, we seek
probabilities $\varpi_w$ in place of
$\pi_w=\prod_{j=0}^{\ell-1}\pi_{w_j}$.
To apply \eqref{eq:row}, we require
\[
 \sum_w\varpi_w\prod_{j=0}^{\ell-1}A_{w_j}\le1 .
\]
Making this change everywhere would introduce
a factor growing with $N$. Lemma~\ref{lem:record} selects intervals
on which the missing integers can be determined successively from
earlier choices. Let $\Gamma$ be the union of these intervals.
For each $B=[jW,(j+1)W)$, we replace $\pi_w$ by $\varpi_w$
for all groups in $B$ if
\[
 B\subseteq\Gamma
 \quad\text{and}\quad
 \A(B,x)\ge\alpha W.
\]
Otherwise we keep $\pi_w$. Proposition~\ref{prop:fraction}
then gives the required estimate for one row.
Continuity at $r=1$ gives the sufficiency in Theorem~\ref{thm:A}
from this range of Theorem~\ref{thm:B}.
Section~\ref{sec:proof-A} completes the proof by invoking the
necessity and singularity arguments of Section~\ref{sec:necessity}.

\lead{Orders above two.}
Given $h_r(v)>\chi$ with $r>2$, we choose $s>r$ with $h_s(v)>\chi$.
We now have the weighted square estimate for the original law.
On $\R/T\Z$, write $dm=dx/T$ and $d\mu_{\lambda,v}=F\,dm$.
Let $T_t$ denote convolution with Fourier multipliers $e^{-tC(h)}$.
The square estimate allows us to write $F=T_tG_t$ with $G_t\in L^2$
for small $t>0$. Using \eqref{eq:rest}, we obtain
\[
 G_t\in L^p\quad\Longrightarrow\quad F\in L^{1+p(1-1/s)}
 \qquad(2\le p<\infty).
\]
To repeat the argument we recover integrability of $G_t$ at slightly
smaller exponents by shortening $t$. The map $p\mapsto1+p(1-1/s)$
has fixed point $s$, so the iteration reaches every order below $s$.

The difficulty in \eqref{eq:rest} is that the same random word
occurs in every row. Section~\ref{sec:operator} estimates the rows
jointly. We fix a compact set $\mathcal J$ as in \eqref{eq:biascompact}.
If $\gamma>0$ in \eqref{eq:array-growth}, we could choose
a sequence of arrays $V$ with $v\in\mathcal J$ and $k\to\infty$
such that
\[
 \A([0,N),x)\le k\quad\text{for every column }x,
 \qquad
 \frac{\log\|V\|}{k}\longrightarrow\gamma.
\]
Proposition~\ref{prop:concentration}, using Lemma~\ref{lem:record},
would give a subfamily of large norm and a common set of $O_\tau(k)$
steps. Outside this set each retained column has cost at most $\tau k$,
where $0<\tau<1/2$ can be arbitrarily small. In Sections~\ref{sec:add} and~\ref{sec:recover},
we add $m$ sequences. For each column $x_i$, choose
$s_i\in\{0,\ldots,N-1\}$ and $\epsilon_i\in\{-1,1\}$.
Define
\[
 f_i(t)=
 \begin{cases}
 \epsilon_i\beta^{t-s_i}x_i,
     &s_i\le t<s_i+N,\\
 0, &\text{otherwise}.
 \end{cases}
\]
At each $t$, we compute
\[
 \sum_{i=1}^m f_i(t).
\]
We cut $[0,2N)$ at the points $s_i$ and $s_i+N$. On each
resulting interval, $\sum_{i=1}^m f_i(t)=c\beta^t$ for a constant
$c$ depending on the interval. Let $\Gamma$ be the set in Proposition~\ref{prop:concentration}.
As in Section~\ref{sec:add}, we enlarge $\Gamma$ to $A$ and use
\[
 s_i+A=\{s_i+j:j\in A\}\qquad(1\le i\le m).
\]
Suppose $t\in s_i+A$ for exactly one $i$.
For the interval $I$ containing $t$, \eqref{eq:summederrors} gives
\[
 e'_{i,t-s_i}
 =\sum_{h=0}^d u_h\bigl(B_{I,t+h}-\mathfrak c_{I,t+h}\bigr)
  -\sum_{\substack{1\le k\le m,\ k\ne i\\s_k\le t<s_k+N}}
   e'_{k,t-s_k}.
\]
The length estimate on each interval and the count in
Section~\ref{sec:recover} together rule out $\gamma>0$.
Section~\ref{sec:fair} extends \eqref{eq:vector} to $v=1/2$,
where $1-v+v e(y)=0$ for $y\in\tfrac12+\Z$.

\lead{All finite orders and the example.}
Suppose that $h_1(v)>\chi$. If $h_r(v)=\chi$ for some
$1<r<\infty$, the concavity of $s\mapsto(s-1)(h_s(v)-\chi)$
gives $h_s(v)<\chi$ for every $r<s<\infty$.
By monotonicity, we then have $h_\infty(v)<\chi$.
Thus $h_\infty(v)\ge\chi$ implies $h_r(v)>\chi$ for all
$1<r<\infty$. This proves sufficiency in Corollary~\ref{cor:C}
without a uniform bound on the $L^r$ norms.

Finally, for $\beta=\sqrt\theta$, splitting a word of length $2n$
into even and odd powers gives $S_{2n}^\beta=A+\beta B$,
where $A,B\in\Q(\theta)$ are independent and each has law
$p_n^\theta$. Since $\beta\notin\Q(\theta)$, the total determines
both $A$ and $B$. Thus \eqref{eq:parity} gives the same entropy
rates at the two bases, while $\log\beta=\tfrac12\log\theta$.
Varying $v$ produces the endpoints in Theorem~\ref{thm:cutoffs}.

\lead{Locations of the proofs.}
Theorem~\ref{thm:A} is proved in Section~\ref{sec:proof-A}.
The proof of Theorem~\ref{thm:B} is in
Sections~\ref{sec:proof-B-low} ($1<r\le2$) and~\ref{sec:proof-B}
($r>2$). For Corollary~\ref{cor:C} and Theorem~\ref{thm:cutoffs}
see Sections~\ref{sec:proof-C} and~\ref{sec:proof-D}, respectively.

\section{The entropy of distinct values}\label{sec:split}

For Theorems~\ref{thm:A} and~\ref{thm:B}, we need to estimate
$h_r(v)$ from $H_r(p_{n,v})/n$. Splitting a word into two
independent blocks adds their entropies if we retain both block values.
Keeping only the total may lose information. We bound this loss in
terms of the length of the first block, uniformly in the length of the
second. This also gives continuity in the order and the bias.

For instance, at $\beta=\sqrt\theta$ the words $100000001$ and
$001010100$ give the same total. Cutting after two digits yields
two decompositions,
\[
       \beta^7\cdot\beta+1
       =\beta^7\cdot 0+(\beta^6+\beta^4+\beta^2).
\]
The point is to count pairs of values, even if many words represent
each member of a pair.

\subsection{The number of decompositions at a cut}\label{sub:split}

\phantomsection\label{idx:poly}For algebraic $\beta\in(1,2)$, let
$P(T)=\sum_{a=0}^d u_aT^a\in\Z[T]$ be irreducible over $\Q$ with
\[
 P(\beta)=0,\qquad \gcd(u_0,\ldots,u_d)=1,\qquad u_d>0.
\]
\phantomsection\label{idx:roots}Write $u_*$ for the number
of roots of $P$ on the unit circle.
For each nonreal root $\alpha$ with $|\alpha|=1$, we count
$\alpha$ and $\bar\alpha$ separately.
For fixed $\beta,v$ we abbreviate $p_n=p_{n,v}$ and $h_r=h_r(v)$
as in \eqref{eq:rates}. In particular $\V_n=\operatorname{supp}p_n$.

\begin{lemma}\label{lem:split}
Let $\beta\in(1,2)$ be algebraic. With $P$ as above, put
\[
 u_*=\#\{\alpha\in\mathbb C:P(\alpha)=0,\ |\alpha|=1\}.
\]
For integers $n,m\ge1$,
let $\V_j$ be the set of possible values of $S_j^\beta$ in
\eqref{eq:partial} for $j=n,m,n+m$. Each $y\in\V_{n+m}$ has at most
$B_n$ representations of the form
\[
             y=\beta^m a+b,\qquad
             a\in\V_n,\quad b\in\V_m,
\]
where $B_n=O_\beta(n^{u_*})$. More precisely,
\begin{enumerate}[label=\textup{(\roman*)}]
\item If there are no exact overlaps, we may take $B_n=1$.
\item If there is an exact overlap, $\beta$ is an algebraic unit and we may take
\[
 B_n=1+\left\lfloor n^{u_*}
        \prod_{\substack{P(\alpha)=0\\|\alpha|\ne1}}
              \big||\alpha|-1\big|^{-1}\right\rfloor .
\]
\end{enumerate}
The bound in \textup{(ii)} also holds in \textup{(i)}.
\end{lemma}

\begin{proof}
Two distinct representations give different words of equal value.
This proves \textup{(i)}.

For \textup{(ii)}, subtract the polynomials of two different words
of equal value. Remove the largest power of $T$ dividing the difference.
Up to sign the result is a monic polynomial in $\Z[T]$ with root
$\beta$ and constant term $\pm1$. Its reciprocal is also monic up
to sign. Hence $\beta$ is a unit.

Compare two representations $(a,b)$ and $(a',b')$ of the same
total. We write
\[
             z=a-a'=\beta^{-m}(b'-b)
\]
and let $z^\alpha$ be its image under the embedding
$\beta\mapsto\alpha$. In the first expression, the exponents
range from $0$ to $n-1$. In the second they range from $-m$ to $-1$.
All coefficients belong to $\{-1,0,1\}$. Hence
\[
 |z^\alpha|\le
 \begin{cases}
  (1-|\alpha|)^{-1} & |\alpha|<1,\\
  n                 & |\alpha|=1,\\
  (|\alpha|-1)^{-1} & |\alpha|>1 .
 \end{cases}
\]
If the representations differ then $z\ne0$. The norm of $z$,
the product of its images under the $d$ embeddings of $\Q(\beta)$,
is a nonzero integer. Bounding all factors except the original
one gives
\[
       |z|\ge n^{-u_*}
       \prod_{\substack{P(\alpha)=0,\ \alpha\ne\beta\\|\alpha|\ne1}}
                          \big||\alpha|-1\big|.
\]
The same comparison at $\alpha=\beta$ puts all possible first
entries in an interval of length $1/(\beta-1)$. Counting points
with the displayed separation gives $B_n$, since the first entry
determines the second.
\end{proof}

In particular, for $k$ successive blocks of length $n$, a total
comes from at most $B_n^{k-1}$ tuples of block values. At each
of the first $k-1$ stages we split off the first block of the
remaining word. Counting words instead of values at any one
stage could give many more possibilities.

\subsection{Estimating \texorpdfstring{$h_r(v)$}{hr(v)} from finite sums}

Let $A\sim p_n$ and $B\sim p_m$ be independent and put $T=\beta^m A+B$.
Then $H_r(p_n\otimes p_m)=H_r(p_n)+H_r(p_m)$ for $1\le r\le\infty$.
Passing from $(A,B)$ to $T$ can reduce the entropy by at most
$\log B_n$. Indeed, by Lemma~\ref{lem:split}, each value of $T$
corresponds to at most $B_n$ pairs $(A,B)$.
For $r=1$, the chain rule gives
\[
 H_1(p_n)+H_1(p_m)-H_1(p_{n+m})
 =\HH(A,B\mid T)\le\log B_n .
\]
For $1<r<\infty$ we apply
\[
 \left(\sum_{i=1}^b t_i\right)^r
     \le B_n^{r-1}\sum_{i=1}^b t_i^r
        \qquad (t_i\ge0,\ b\le B_n)
\]
to the probabilities $p_n(x)p_m(y)$ with $\beta^m x+y=z$,
for each $z\in\V_{n+m}$. For $r=\infty$, we use
\[
 \max_z p_{n+m}(z)
 \le B_n\bigl(\max_x p_n(x)\bigr)\bigl(\max_y p_m(y)\bigr).
\]
Thus
\[
 H_r(p_n)+H_r(p_m)-\log B_n
       \le H_r(p_{n+m})\le H_r(p_n)+H_r(p_m).
\]
By subadditivity, $H_r(p_n)/n$ converges to its infimum. Indeed,
for any fixed block length, division with remainder bounds the
upper limit by the entropy per digit of one block. To bound the
error, split off the \emph{first} $n$ digits repeatedly from $kn$
digits. At each of the $k-1$ cuts, replacing the pair of block values
by its total loses at most $\log B_n$ in entropy. Hence
\[
 H_r(p_{kn})\ge kH_r(p_n)-(k-1)\log B_n .
\]
Dividing by $k$ and passing to the limit proves
\begin{equation}\label{eq:split}
        n h_r\le H_r(p_n)\le n h_r+\log B_n
             \qquad (1\le r\le\infty),
\end{equation}
with $h_\infty$ defined by \eqref{eq:rates}. In particular,
\[
 H_r(p_n)<n\chi\ \Longrightarrow\ h_r<\chi,\qquad
 H_r(p_n)>n\chi+\log B_n\ \Longrightarrow\ h_r>\chi .
\]
Conversely, either strict inequality for $h_r$ implies its corresponding
finite test for all sufficiently large $n$, since $\log B_n=o(n)$.

For algebraic integers, Akiyama, Feng, Kempton and Persson
\cite[Theorem~1.1 and Lemmas~2.3--2.4]{AFKP} obtained a bound
of this form at $r=1$ by counting possible prefix differences.
For continuity of $h_1$ in the bias at an algebraic base, see
\cite[Corollary~3.4]{AFKP}. In \eqref{eq:split} the same
error bound applies to all $0<v<1$ and $1\le r\le\infty$.

For each $n$ the support is fixed as $v$ varies in $(0,1)$ and the
positive masses are polynomials in $v$. For finite $r>1$, $H_r(p_n)$ is jointly continuous in $(r,v)$.
This extends to $r=1$ by differentiating
$\log\sum_{z\in\V_n}p_n(z)^r$ in $r$ at one.
The error in approximating $h_r$ by $H_r(p_n)/n$ is bounded by
$\log B_n/n$, independently of $r$ and $v$. The rates are therefore
jointly continuous for finite $r$. In particular, $h_1>\chi$ implies
$h_r>\chi$ for $r$ sufficiently close to one.

For a law $p$ on a finite set $I$, the function $r\mapsto\log\sum_{z\in I}p(z)^r$
is convex by H\"older's inequality and vanishes at one. Its secant
slopes from one are nondecreasing. Thus $H_r(p)$ and hence $h_r$
are nonincreasing in $r$. If $M=\max_{z\in I} p(z)$, then
$M^r\le\sum_{z\in I}p(z)^r\le M^{r-1}$ for $1<r<\infty$. Applying this
to $p_n$ and passing to the rates gives
\begin{equation}\label{eq:minlimit}
     0\le h_r-h_\infty\le\frac{h_\infty}{r-1}
                           \le\frac{\log 2}{r-1}.
\end{equation}
The last inequality uses $|\operatorname{supp}p_n|\le 2^n$.
Thus
\[
 \lim_{r\to\infty}\sup_{0<v<1}
 |h_r(v)-h_\infty(v)|=0.
\]
This proves joint continuity also at $r=\infty$.

\begin{lemma}\label{lem:crossing}
Let $\beta\in(1,2)$ be algebraic and let $v\in(0,1)$.
Let $h_s=h_s(v)$ and $\chi=\log\beta$ be as in \eqref{eq:rates}.
Suppose that $h_1>\chi$.
Then there exists a finite $r>1$ such that $h_r=\chi$
if and only if $h_\infty<\chi$.
Moreover, such an $r$ is unique and
\[
 h_s>\chi\quad(1\le s<r),\qquad
 h_s<\chi\quad(r<s<\infty).
\]
\end{lemma}

\begin{proof}
For each $n$, H\"older's inequality implies that
\[
 F_n(s)=-\frac1n\log\sum_{z\in\V_n}p_n(z)^s-(s-1)\chi
 \qquad(s\ge1)
\]
is concave. By \eqref{eq:rates} and $F_n(1)=0$, its pointwise
limit
\[
 F(s)=(s-1)(h_s-\chi),\qquad s\ge1,
\]
is therefore concave.

Suppose that $h_r=\chi$ for some $r>1$.
By continuity at $1$, we choose $a\in(1,r)$ with $h_a>\chi$.
Since $F(a)>0$ and $F(r)=0$, concavity gives
\[
 F(s)>0\quad(a<s<r),\qquad
 F(s)<0\quad(s>r).
\]
For $1\le s\le a$, we have $h_s\ge h_a>\chi$.
Thus $r$ is unique and $h_\infty<\chi$.

Conversely, if $h_\infty<\chi$, the existence of $r$
follows from continuity and \eqref{eq:minlimit}.
\end{proof}

\subsection{\texorpdfstring{$u_d$ and the roots $\alpha\ne\beta$ with $|\alpha|>1$}{u\_d and the other roots of modulus greater than one}}

We separate the contribution of the original root $\beta$ by writing
\begin{equation}\label{eq:Lambda}
 \ex=\{\alpha\ne\beta:P(\alpha)=0,\ |\alpha|>1\},
 \qquad
 \Lambda=\log u_d+\sum_{\alpha\in\ex}\log|\alpha| .
\end{equation}
With $M(\beta)=u_d\prod_{P(\alpha)=0}\max\{1,|\alpha|\}$
denoting the Mahler measure, we have $\Lambda=\log M(\beta)-\chi$.
For a related support bound in the algebraic unit case, see
Breuillard and Varj\'u \cite[Lemma~16]{BVEntropy}.

For $1\le r\le\infty$, the inequality $h_r>\chi$ implies $\Lambda>0$. Indeed,
if $\Lambda=0$ then $\beta$ is an algebraic integer with all
other conjugates of modulus at most one. For distinct $x,y\in\V_n$,
$\Nm_{\Q(\beta)/\Q}(x-y)\in\Z\setminus\{0\}$. The bounds at the roots of modulus at most one
in Lemma~\ref{lem:split} apply to
these differences without any condition on a continuation.
Thus the values have separation at least $c_\beta n^{-u_*}$.
They lie in $[0,(\beta^n-1)/(\beta-1)]$, so
\[
 H_r(p_n)\le\log|\operatorname{supp}p_n|
         \le n\chi+O_\beta(\log(n+1)).
\]
In particular $h_1\le\chi$. Under the non-Salem assumption,
$\Lambda=0$ means precisely that $\beta$ is Pisot, that is, all
its other conjugates have modulus strictly less than one and
$\beta$ is an algebraic integer. The count alone gives no
conclusion about a density at equality.

\subsection{Examples of the two contributions to \texorpdfstring{$\Lambda$}{Lambda}}

\lead{$\beta=\sqrt\theta$ and $[\Q(\beta):\Q]=8$.}
Dividing the defining equation of $\theta$ by $\theta^2$ gives
$y^2-y-3=0$ for $y=\theta+\theta^{-1}$. Only the root
$(1+\sqrt{13})/2$ exceeds two. Since $t+t^{-1}$ increases for
$t>1$, there is just one such $\theta$, and substitution gives
\begin{equation}\label{eq:thetabounds}
                     1.722<\theta<1.723.
\end{equation}
We put $\beta=\sqrt\theta$ and $x=\beta+\beta^{-1}$. Then
$x^2=(5+\sqrt{13})/2$ has norm three in $\Q(\sqrt{13})$.
It cannot be a square in that field, since three is not a
rational square. Thus $x$ has degree four. The other value
$(5-\sqrt{13})/2$ of $x^2$ is positive and below four, so there
is a real embedding of $\Q(x)$ under which $x^2-4$ is negative.
The equation $T^2-xT+1=0$ is therefore irreducible over $\Q(x)$.
It follows that $\beta$ has degree eight, with minimal polynomial
\[
                   P(T)=T^8-T^6-T^4-T^2+1 .
\]
Four roots are $\pm\beta$ and $\pm\beta^{-1}$.
The other four satisfy
\[
 \alpha^2+\alpha^{-2}=\frac{1-\sqrt{13}}{2}\in(-2,2),
 \qquad |\alpha|=1.
\]
Here $\ex=\{-\beta\}$ and $\Lambda=\chi$.

We write $p_n^t$ and $h_r(t,v)$ to specify a base $t$.
At length $2n$ the even and odd powers in the sum give
$A+\beta B$, where $A,B$ are independent with law $p_n^\theta$.
Since $\theta=\beta^2$ has degree at most four and $\beta$ has
degree eight, the degree of $\theta$ is four and
$[\Q(\beta):\Q(\theta)]=2$. Thus the total determines
$A$ and $B$ separately, even when either value represents many words.
Consequently
\begin{equation}\label{eq:parity}
 H_r(p_{2n}^\beta)=2H_r(p_n^\theta),\qquad
 h_r(\beta,v)=h_r(\theta,v)\quad(1\le r\le\infty).
\end{equation}
For the separation of residue classes of powers, see Sidorov
and Solomyak \cite[proof of Theorem~2.1, Case~3]{SiSo11}.
Hare and Sidorov \cite[Proposition~2.5]{HS18} gave the corresponding
identity for fair digits and normalized Garsia entropy.
Here \eqref{eq:parity} holds for every bias and every order,
and the threshold is $\chi=\tfrac12\log\theta$.

For the quartic Salem base $\theta$, Feng
\cite[proof of Theorem~1.2 and Table~1]{F12} exhibited ten
words of length $15$ with the same value.
We use $S_n^\theta$ and $h_r(\theta,v)$ to study the density
at the base $\beta=\sqrt\theta$.

For instance, we condition in base $\theta$ on the odd powers.
Since $\theta^2>2$, the first differing even power in descending
order exceeds the sum of all smaller even powers. Thus the
remaining $\lceil n/2\rceil$ digits give distinct sums. For each choice of the fixed digits, let $p$ be the conditional
distribution of $S_n^\theta$. Then
\[
 \max_z p(z)=\max(v,1-v)^{\lceil n/2\rceil},\qquad
 \sum_z p(z)^2=((1-v)^2+v^2)^{\lceil n/2\rceil}.
\]
Let $p_i$ be the conditional distributions above, so that
\[
 p_n^\theta=\sum_i w_i p_i,\qquad
 w_i\geq 0,\quad \sum_i w_i=1.
\]
By convexity,
\[
\begin{aligned}
 \max_x p_n^\theta(x)
 &\leq \sum_i w_i\max_x p_i(x),\\
 \sum_x p_n^\theta(x)^2
 &\leq \sum_i w_i\sum_x p_i(x)^2.
\end{aligned}
\]
Using the two bounds above and taking negative logarithms, we get
\[
 H_r(p_n^\theta)\geq \lceil n/2\rceil H_r(1-v,v),
 \qquad r=2,\infty.
\]
Dividing by $n$, letting $n\to\infty$ and using \eqref{eq:parity},
we obtain
\begin{equation}\label{eq:evenpowers}
 h_\infty(\beta,1/2)\ge\tfrac12\log2>\chi,\qquad
 h_2(\beta,3/8)\ge\tfrac12\log(32/17)>\chi.
\end{equation}
Section~\ref{sec:examples} will use a larger set of positions
to treat all orders at $3/8$.

\begin{example}\label{ex:quartic}
We consider the root $\beta\in(1,2)$ of
\[
                  2T^4-2T^3-T^2-2T+2=0 .
\]
With $y=T+T^{-1}$ the equation becomes $2y^2-2y-5=0$. Its
roots $y_\pm=(1\pm\sqrt{11})/2$ satisfy $2<y_+<5/2$ and
$-2<y_-<2$. Since $y_+^2-4$ has a negative conjugate, it
cannot be a square in $\Q(y_+)$. Thus the polynomial is
irreducible and has roots $\beta,\beta^{-1}$ and two roots
on the unit circle. Here $\ex=\varnothing$, so $\Lambda=\log u_4=\log 2$.

Since $u_4=2$, $\beta$ is not an algebraic integer.
Lemma~\ref{lem:split} rules out exact overlaps for binary words. Yet
two words with digits in $\{-1,0,1\}$ can have the same value.
Indeed their difference can be the coefficient vector
\[
       (1,-1,0,-1,1)-(-1,1,1,1,-1)=(2,-2,-1,-2,2).
\]
For binary digits with $v=1/5$, we have
$h_r=H_r(4/5,1/5)$ for $1\le r\le\infty$. Thus
\[
           \exp h_2=25/17<\beta<125/81=\exp h_{3/2},
\]
where the two comparisons follow by substituting in $t+t^{-1}$
and comparing with $y_+$. Thus $h_2<\chi<h_{3/2}$, although the two distinct vectors
in $\{-1,0,1\}^5$ above give the same value at $\beta$,
\[
 \beta^4-\beta^3-\beta+1=-\beta^4+\beta^3+\beta^2+\beta-1.
\]
\end{example}

\section{Strict inequalities for \texorpdfstring{$h_r(v)$}{hr(v)}}\label{sec:necessity}

The bound $\log B_n$ in \eqref{eq:split} is $o(n)$.
Even if $H_r(p_n)>n\chi$ for every $n$, we may have $h_r=\chi$,
as the proof of Theorem~\ref{thm:cutoffs}\textup{(ii)} shows.
We prove strictness by finding two
blocks whose intervals overlap but whose values remain distinct
under every finite continuation. At order one this yields a fixed
conditional entropy at each cut. For $r>1$ we instead estimate the
density contributions of disjoint sets of digit sequences.

\subsection{Pure type and positivity}\label{sub:pure}

Throughout this section let $\mu=\mu_{\lambda,v}$ be the law in
\eqref{eq:series} and let $I=[0,L_*]$, where $L_*=(1-\lambda)^{-1}$.
For a binary word $a=(a_0,\ldots,a_{n-1})$ and a base $\alpha$, write
\[
 S_n^\alpha(a)=\sum_{j=0}^{n-1}\alpha^{n-1-j}a_j,\qquad
 \mathsf p(a)=\prod_{j=0}^{n-1}v^{a_j}(1-v)^{1-a_j}.
\]
\phantomsection\label{idx:bc}Define
\[
 F_a(y)=\sum_{j=0}^{n-1}\lambda^j a_j+\lambda^n y
       =\beta^{1-n} S_n^\beta(a)+\beta^{-n}y,\qquad I_a=F_a(I).
\]
For the empty word the sum is zero, the probability is one and
the map is the identity. Since $\lambda>1/2$, the intervals
$I_0=[0,\lambda L_*]$ and $I_1=[1,L_*]$ cover $I$ and overlap in
positive length. Both digits have positive probability, so
$\operatorname{supp}\mu=I$.

We recall the following standard result on the pure type
and positivity of self-similar measures.

\begin{lemma}[{\cite[Proposition~3.1]{PSS}}]
\label{lem:positivity}
Let $1/2<\lambda<1$ and $0<v<1$.
\begin{enumerate}[label=\textup{(\roman*)}]
\item \textup{(Pure type)}
The measure $\mu_{\lambda,v}$ is either singular or
absolutely continuous with respect to Lebesgue measure.

\item \textup{(Positivity)}
If $d\mu_{\lambda,v}=f\,dx$, then
\[
 f(x)>0\quad\text{for a.e. }x\in I.
\]
\end{enumerate}
\end{lemma}

Suppose that $d\mu=f\,dx$. We may take $f$ to be Borel measurable,
with $f\ge0$ on $\R$ and $f=0$ on $\R\setminus I$.
Conditional on $(X_0,\ldots,X_{n-1})=a$, the sum $S$ has density
$\beta^n f(F_a^{-1}(x))$. Multiplying this density by
$\mathsf p(a)$ and summing over all $a\in\{0,1\}^n$ gives
\begin{equation}\label{eq:refinement}
 f(x)=\sum_{a\in\{0,1\}^n}f_a(x)
 \quad\text{for a.e. }x\in\mathbb R,\qquad
 f_a(x)=\mathsf p(a)\beta^n f(F_a^{-1}(x)).
\end{equation}

\subsection{The Pisot case}\label{sub:pisot}

We recall Erd\H os's Fourier argument for the unbiased
Bernoulli convolution \cite[p.~975]{Erdos}.
The same argument applies to arbitrary $0<v<1$,
as observed in \cite[Remark~2 after Corollary~1.4]{PS}.

\phantomsection\label{idx:pisot}
Suppose that $\beta=\lambda^{-1}\in(1,2)$ is a Pisot number.
Let $\beta=\beta_1,\beta_2,\ldots,\beta_d$ be its conjugates.
Since
\[
 \sum_{k=1}^d\beta_k^j\in\Z
 \quad\text{and}\quad
 \max_{2\le k\le d}|\beta_k|<1,
\]
we have
\[
 \dist(\beta^j,\Z)
 \le\sum_{k=2}^d|\beta_k|^j
 \qquad(j\ge1).
\]
For $j<0$, we have $\dist(\beta^j,\Z)\le\beta^j$.
Consequently,
\[
 \sum_{j\in\Z}\dist(\beta^j,\Z)^2<\infty.
\]

Moreover, $\beta^j\notin\Z+1/2$ for every $j\in\Z$.
Indeed, if $\beta^j\in\mathbb Q$ for some $j\ne0$,
then $\beta^j=\beta_2^j$, contrary to $|\beta_2|<1<\beta$.

With $\widehat\mu(t)=\int_{\R}e^{-2\pi\ii tx}\,d\mu(x)$,
independence gives, for every $N\ge1$,
\[
 |\widehat\mu(\beta^N)|^2
 =\prod_{j=-\infty}^{N}
 \left(1-4v(1-v)\sin^2(\pi\beta^j)\right)
 \ge\prod_{j\in\Z}\cos^2(\pi\beta^j)>0.
\]
The last inequality follows from
\[
 \sum_{j\in\Z}\sin^2(\pi\beta^j)
 \le\pi^2\sum_{j\in\Z}\dist(\beta^j,\Z)^2<\infty.
\]
Thus $\widehat\mu(t)$ does not tend to zero as
$|t|\to\infty$. By the Riemann--Lebesgue lemma and
Lemma~\ref{lem:positivity}\textup{(i)}, $\mu$ is singular.
It follows from Section~\ref{sec:split} that
\[
 h_1\le\chi.
\]

\subsection{A necessary bound at a single cut}\label{sub:singlecut}

Let $1<r<\infty$ and suppose $d\mu=f\,dx$ with $f\in L^r(\R)$. Grouping equal
values in \eqref{eq:refinement} gives
\[
 f(x)=\sum_{z\in\V_n} p_n(z)\beta^n f\big(\beta^n(x-\beta^{1-n}z)\big)
                  \quad\text{a.e.}
\]
The $r$th power of this sum dominates the sum of the $r$th powers.
Integrating, changing variables and dividing by $\int_{\R} f(x)^r\,dx$ gives
\begin{equation}\label{eq:weakpower}
           \beta^{n(r-1)}\sum_{z\in\V_n} p_n(z)^r\le1,
           \qquad H_r(p_n)\ge n\chi.
\end{equation}
For every fixed $n$, \eqref{eq:weakpower} follows from
Peres and Solomyak \cite[Theorem~1.3(c)]{PS} applied to the
block system with contraction $\lambda^n$, distinct translations
$\beta^{1-n}z$ and weights $p_n(z)$, $z\in\V_n$.
See also Feng and Wang \cite[Lemma~2.1(b)]{FW} and, for fair
digits, \cite[Lemma~2.3(b)]{FW}.
Suppose that $f\in L^r(\R)$ for every $1<r<\infty$.
Taking $r$th roots in the first inequality of \eqref{eq:weakpower}
with $n=1$ and letting $r\to\infty$, we obtain
$\max\{v,1-v\}\le\lambda$.
See also Feng and Wang
\cite[Lemma~2.1(c)]{FW}.

For fixed $1<r<\infty$, the inequality at $n=1$ is strict
\cite[Section~3]{Rational}. By Lemma~\ref{lem:positivity}, for a.e.\ $x\in I_0\cap I_1$
we have $f_0(x)>0$ and $f_1(x)>0$, so
\[
 (f_0(x)+f_1(x))^r>f_0(x)^r+f_1(x)^r .
\]
Without exact overlaps we have
$h_r=H_r(1-v,v)$, so this proves $h_r>\chi$.

With exact overlaps, even strictness in \eqref{eq:weakpower} at
every fixed $n$ would leave open the possibility that
$H_r(p_n)/n\to\chi$. We need an argument that uses many cuts.

\subsection{Overlapping intervals with distinct finite continuations}\label{sub:pair}

In the presence of exact overlaps the base is an algebraic unit by Lemma~\ref{lem:split}. Section~\ref{sub:pisot} treats the Pisot case.
Salem numbers are excluded by hypothesis.
Thus $\Lambda>0$ by \eqref{eq:Lambda}.
As $u_d=1$, there is a conjugate $\gamma\ne\beta$ with
$|\gamma|>1$. It will play the role of $-\beta$ in the opening
example.

\begin{lemma}\label{lem:pair}
Let $\gamma\ne\beta$ be a conjugate of the algebraic number
$\beta\in(1,2)$ with $|\gamma|>1$. We put $R=1/(|\gamma|-1)$.
We use the word values $S_m^\alpha$ and intervals $I_a$ of
Section~\ref{sub:pure}, with $L_*=\beta/(\beta-1)$. There are binary words
$u,w$ of a common length $m$ satisfying
\begin{equation}\label{eq:pair}
\begin{aligned}
 z&=S_m^\beta(u)-S_m^\beta(w), & |\beta z|&<L_*,\\
 Z&=S_m^\gamma(u)-S_m^\gamma(w), & |Z|&>R .
\end{aligned}
\end{equation}
Thus $I_u\cap I_w$ has positive length, yet appending any two
words of the same length, including length zero, gives different
values in base $\beta$.
\end{lemma}
\begin{proof}
We give the binary construction of Akiyama and Komornik
\cite[Proposition~3.2(a), Steps 1 and 3, and Lemma~3.6(a)]{AK}.

\stage{Step 1. A digit series separating $\beta^{-1}$ and $\gamma^{-1}$}
We seek $e_0=-1$ and $e_j\in\{-1,0,1\}$ for $j\ge1$
such that
\begin{equation}\label{eq:twoseries}
       \sum_{j\ge0} e_j\beta^{-j}=0,\qquad
       \sum_{j\ge0} e_j\gamma^{-j}\ne0 .
\end{equation}
The covering $I=F_0(I)\cup F_1(I)$ gives
\[
 \left\{\sum_{j=1}^{\infty}b_j\beta^{-j}: b_j\in\{0,1\}
           \text{ for }j\ge1\right\}=[0,1/(\beta-1)].
\]
If $\gamma>1$ is real, then we choose such an expansion of one.
The function $t\mapsto\sum_{j=1}^{\infty}b_j t^{-j}$ decreases
strictly on $(1,\infty)$. Thus $e_j=b_j$ for $j\ge1$ gives
\eqref{eq:twoseries}.

In the remaining cases we choose a complex number $h$ satisfying
\[
       \Re h>0,\qquad
       \sum_{j=1}^k\Re(h\gamma^{-j})\le0\quad(k\ge1).
\]
For $\gamma<-1$ take $h=1-\gamma$, giving partial sums
$\gamma^{-k}-1$. For nonreal $\gamma$ choose the sign of
$z_0=\pm\ii(1-\gamma^{-1})$ so that $\Re z_0>0$.
The partial sums $s_j=\sum_{i=0}^j\Re(z_0\gamma^{-i})$ satisfy
$s_0>0$ and $s_j\to0$. We choose the least $n\ge0$ such that
$s_n=\max_{j\ge0}s_j$ and set $h=z_0\gamma^{-n}$.
With $s_{-1}=0$, we have $\Re h=s_n-s_{n-1}>0$ and
$\sum_{j=1}^k\Re(h\gamma^{-j})=s_{n+k}-s_n\le0$ for all $k\ge1$.

We take $A_0=\{j\ge1:\Re(h\gamma^{-j})\le0\}$ and put
$A=A_0\cup\{1,\ldots,k\}$ for the least $k\ge0$ such that
$\sum_{j\in A}\beta^{-j}\ge1$. Such a $k$ exists since the
full sum exceeds one. We choose $b_j\in\{0,1\}$ with
\[
 \sum_{j=1}^{\infty}b_j\beta^{-j}=\sum_{j\in A}\beta^{-j}-1,
 \qquad e_j=\ind_A(j)-b_j\quad(j\ge1).
\]
For $k>0$ the excess is less than $\beta^{-k}$ by minimality,
so $b_1=\cdots=b_k=0$. For $j>k$, $e_j\Re(h\gamma^{-j})\le0$.
Thus the first series in \eqref{eq:twoseries} vanishes, whereas
\[
 \Re\left(h\sum_{j=0}^{\infty}e_j\gamma^{-j}\right)
 \le -\Re h+\sum_{j=1}^k\Re(h\gamma^{-j})<0 .
\]

\stage{Step 2. Two finite words with overlapping intervals}
Now we choose the digits of $u,w$ with differences
$e_0,\ldots,e_{m-1}$. By \eqref{eq:twoseries},
$|Z|/|\gamma|^{m-1}$ tends to a positive limit, so $|Z|>R$
for all sufficiently large $m$. In the real coordinate,
\[
  |z|=\left|\sum_{j\ge m} e_j\beta^{m-1-j}\right|
                          \le\frac1{\beta-1}.
\]
Equality would force $e_j=c$ for all $j\ge m$, with $c=1$ or $c=-1$.
For $|T|<1$, we would then have
\[
 (1-T)\sum_{j\ge0}e_jT^j
   =(1-T)\sum_{j=0}^{m-1}e_jT^j+cT^m.
\]
The right-hand side is an integer polynomial that vanishes at
$\beta^{-1}$ by \eqref{eq:twoseries}. It must therefore vanish at
the conjugate $\gamma^{-1}$, contradicting the second condition
in \eqref{eq:twoseries}, since $1-\gamma^{-1}\ne0$.
Thus $|\beta z|<L_*$ and
$\beta^m|I_u\cap I_w|=L_*-|\beta z|>0$.

\stage{Step 3. Separation under all finite extensions}
Appending one digit to each word takes the conjugate difference
$D$ to $\gamma D+e$ with $|e|\le1$. If $|D|>R$, then
$|\gamma D+e|>|\gamma|R-1=R$. Since equality of the real
values implies equality of their conjugates, the two words
cannot acquire equal values by any such extensions.
\end{proof}

Without exact overlaps take $u=0$, $w=1$ and $m=1$.
The same two conclusions about intervals and extensions hold
directly. The next proof uses just those conclusions.

\subsection{Conditional entropy of a block}\label{sub:shannon}

We write $W_j=(X_0,\ldots,X_{j-1})$, $S_j^\beta=S_j^\beta(W_j)$
and $Y_j=\sum_{i\ge0}\lambda^i X_{j+i}$, so that
\[
             S=\beta^{1-j} S_j^\beta+\beta^{-j}Y_j .
\]
\phantomsection\label{idx:conditional}We use $\HH$ for Shannon entropy of a finite random variable.
Conditional entropy given a real observation is the average
entropy of the conditional probabilities of the finite variable.
For finite-valued random variables $B,C$ and an observation $Y$,
we apply the chain rule and the fact that conditioning reduces entropy
\cite[Theorems~2.2.1 and~2.6.5]{CT} to the conditional law of $(B,C)$
given $Y=y$ and average over $y$ to obtain
\[
 \HH(B,C\mid Y)=\HH(C\mid Y)+\HH(B\mid C,Y),\qquad
 \HH(B\mid C,Y)\le\HH(B\mid Y).
\]
For $B=W_m$, it follows from Feng and Hu
\cite[Definition~2.1 and Theorem~2.8]{FH} that
\[
 \HH(B)-\HH(B\mid S)=m\chi\,\dim_H\mu_{\lambda,v}.
\]
Indeed, the block maps have common ratio $\lambda^m$, and $B$
is independent of $Y_m$. We give a direct proof of the identity
needed when the law is absolutely continuous.

\begin{proposition}\label{prop:strictShannon}
Let $\beta,\lambda,v$ and $h_1(v)$ be as in Theorem~\ref{thm:A}.
If $\mu_{\lambda,v}$ is absolutely continuous, then $h_1(v)>\log\beta$.
\end{proposition}
\begin{proof}
Absolute continuity excludes the Pisot case by
Section~\ref{sub:pisot}. We can therefore take $u,w$ as in
Section~\ref{sub:pair}, using the single digits if there are no exact
overlaps. We put $B=W_m$.

\stage{Step 1. Conditional entropy given the infinite sum}
We first prove
\begin{equation}\label{eq:posterior}
                    \HH(B)-\HH(B\mid S)=m\chi .
\end{equation}
In \eqref{eq:refinement}, the ratio $f_b(x)/f(x)$ for
$f(x)>0$ gives the conditional probability of $B=b$ given
$S=x$. Evaluating this conditional probability at the sampled
word gives, almost surely,
\[
 \left.\Prob(B=b\mid S)\right|_{b=B}
         =\mathsf p(B)\beta^m\frac{f(Y_m)}{f(S)} .
\]
Both density values are positive and finite almost surely.
We put $U=\log f(Y_m)$ and $V=\log f(S)$. The negative logarithm of
the conditional probability has mean $\HH(B\mid S)\le\HH(B)<\infty$.
Hence $U-V$ is integrable. We need not assume that $U$ or $V$ is
integrable. Truncate $U$ and $V$ to $[-A,A]$, with $A>0$. The truncations
$U_A,V_A$ satisfy
\[
 \E[U_A-V_A]=0,\qquad |U_A-V_A|\le|U-V|.
\]
The equality follows from $Y_m$ and $S$ having the same law.
Dominated convergence gives $\E(U-V)=0$, proving \eqref{eq:posterior}.

\stage{Step 2. The entropy lost by identifying two words}
Let $C$ be the label of $B$ obtained by identifying just the words
$u,w$ and leaving all other words distinct. Then
\[
                         \delta=\HH(B\mid C,S)>0 .
\]
Indeed, let $c$ be the common label of $u,w$. By Lemma~\ref{lem:positivity},
$f_u(x)>0$ and $f_w(x)>0$ for a.e.\ $x\in I_u\cap I_w$. Thus
\[
 \Prob(C=c,\ S\in I_u\cap I_w)=\int_{I_u\cap I_w}(f_u+f_w)(x)\,dx>0.
\]
On this event the conditional probabilities of $u$ and $w$ given
$(C,S)$ are both positive almost surely.

For $j\ge m$, $(C,S_j^\beta)$ determines $B$ by the choice of $u,w$.
Given $S_j^\beta$, the only randomness left in $S$ comes from $Y_j$,
which is independent of $W_j$. Hence
\begin{align*}
 \HH(B\mid S_j^\beta)
   &=\HH(C\mid S_j^\beta)
     =\HH(C\mid S_j^\beta,S)\\
   &\le\HH(C\mid S)=\HH(B\mid S)-\delta .
\end{align*}
\stage{Step 3. Summing over the cuts}
Let $n=km$. Given $W_{im}$, subtract $\beta^{n-im}S_{im}^\beta$
from $S_n^\beta$, with $S_0^\beta=0$. The remainder has law
$p_{n-im}$ and is independent of $W_{im}$. Applying the chain
rule to the $k$ successive blocks gives
\[
 \HH(W_n\mid S_n^\beta)
      =\sum_{i=0}^{k-1}\HH(B\mid S_{n-im}^\beta)
      \le k\big(\HH(B\mid S)-\delta\big).
\]
As $S_n^\beta$ is determined by $W_n$, we obtain
\[
 H_1(p_n)=k\HH(B)-\HH(W_n\mid S_n^\beta)
                   \ge n\chi+k\delta .
\]
Dividing by $n=km$ and letting $k\to\infty$, we obtain
$h_1\ge\chi+\delta/m$.
\end{proof}

In particular $h_1\le\chi$ implies singularity by
Lemma~\ref{lem:positivity}. This proves the singularity part
of Theorem~\ref{thm:A} without any hypothesis on higher powers.

\subsection{A uniform entropy bound for a partition into boxes}\label{sub:boxes}

For the remaining power argument we may assume there are exact
overlaps and use $\gamma,u,w,m,z,Z,R$ from Lemma~\ref{lem:pair}.
We fix $1<r<\infty$. We will choose a grid so that the distributions
$P_k$ defined below satisfy
\[
 d\mu_{\lambda,v}=f\,dx,\quad f\in L^r(\R)
 \quad\Longrightarrow\quad
 \lim_{j\to\infty}\bigl(H_r(P_{jm})-jm\chi\bigr)=+\infty .
\]
When $P$ has roots on the unit circle, the bound $\log B_k$
in \eqref{eq:split} need not be uniform in $k$.
Put $x=S_k^\beta(W_k)$ and $y=S_k^\gamma(W_k)$.
For each $i$, fix $a_i\in\R$ and $h_i>0$.
Let $I_i(t)$ be the unique interval
\[
 [a_i+nh_i,a_i+(n+1)h_i),\qquad n\in\Z,
\]
that contains $t$.

To get a bounded error, record only
\[
 B=
 \begin{cases}
 I_1(x)\times I_2(y),
     & \gamma\in\R,\\[3pt]
 I_1(x)\times I_2(\Re y)\times I_3(\Im y),
     & \gamma\notin\R.
 \end{cases}
\]
\phantomsection\label{idx:boxes}Let $P_k$ be the law of $B$
and let $\cB_k=\operatorname{supp}P_k$.
This set is finite for every $k$.

\begin{lemma}\label{lem:boxes}
Let $\beta,\gamma$ be as in Lemma~\ref{lem:pair}. We fix a rectangular
grid as in Section~\ref{sub:boxes}, and let $P_k$ be the distribution
of the box containing $(S_k^\beta,S_k^\gamma)$ for independent digits
of bias $v\in(0,1)$. There is a constant $M_0$, depending only on
the grid and the two bases, such that
\[
 H_r(P_k)\le k h_r(v)+\log M_0\qquad(k\ge1,\ 1<r<\infty).
\]
\end{lemma}
\begin{proof}
The total $x=S_{k+\ell}^\beta$ determines $S_{k+\ell}^\gamma$
by conjugacy. For $\alpha\in\{\beta,\gamma\}$, the last $\ell$
digits give
\[
 \left|S_k^\alpha-\alpha^{-\ell}S_{k+\ell}^\alpha\right|
   \le\sum_{j=1}^{\ell}|\alpha|^{-j}\le\frac{1}{|\alpha|-1}.
\]
The resulting region meets at most $M_0$ boxes, uniformly in $x,k,\ell$.

For $B\in\cB_k$, let $E_B$ be the event that $W_k$ gives the box $B$.
The last $\ell$ digits are independent of $W_k$, so
\[
 \begin{aligned}
 Q_B(x)&:=\Prob(S_{k+\ell}^\beta=x\mid E_B)\\
 &=\sum_{z\in\V_k}\Prob(S_k^\beta=z\mid E_B)\,
       p_\ell(x-\beta^\ell z).
 \end{aligned}
\]
Here $p_\ell(y)=0$ for $y\notin\V_\ell$. By convexity,
\[
 \sum_{x\in\V_{k+\ell}} Q_B(x)^r\le\sum_{x\in\V_\ell}p_\ell(x)^r .
\]
At most $M_0$ terms contribute at any $x$ in the mixture over
boxes. Thus
\begin{align*}
 \sum_{x\in\V_{k+\ell}} p_{k+\ell}(x)^r
   &=\sum_{x\in\V_{k+\ell}}\left(\sum_{B\in\cB_k} P_k(B)Q_B(x)\right)^r\\
   &\le M_0^{r-1}
       \left(\sum_{B\in\cB_k} P_k(B)^r\right)\left(\sum_{x\in\V_\ell} p_\ell(x)^r\right).
\end{align*}
Consequently $H_r(p_{k+\ell})\ge H_r(P_k)+H_r(p_\ell)-\log M_0$.
Iterating this inequality $j-1$ times gives
\[
 H_r(p_{jk})\ge
 (j-1)\bigl(H_r(P_k)-\log M_0\bigr)+H_r(p_k).
\]
Dividing by $j$ and letting $j\to\infty$ gives
$H_r(P_k)\le k h_r(v)+\log M_0$.
\end{proof}

\subsection{Disjoint cylinders and the strict inequality for powers}

\begin{proposition}\label{prop:strictPower}
Let $\beta,\lambda,v$ and $h_r(v)$ be as in Theorem~\ref{thm:B}.
For $1<r<\infty$, if $\mu_{\lambda,v}$ has a density
$f\in L^r(\R)$, then $h_r(v)>\log\beta$.
\end{proposition}
\begin{proof}
Sections~\ref{sub:pisot} and~\ref{sub:singlecut} settle the Pisot
case and the case of distinct word values, respectively. For exact
overlaps in the remaining case use $u,w,m,z,Z,\gamma,R$ from
Lemma~\ref{lem:pair}. Put
\[
        t_0=\beta z,\qquad \rho_0=(L_*-|t_0|)/4>0,\qquad s=r-1.
\]
We choose the grid in Lemma~\ref{lem:boxes} so that each box
$B=B_\beta\times B_\gamma$ satisfies
\[
 \operatorname{diam} B_\beta<\frac{\rho_0}{\beta^{m+1}},
 \qquad
 \operatorname{diam} B_\gamma<
 \min\left\{R,\frac{|Z|-R}{|\gamma|^m}\right\}.
\]
The first bound will keep
the real intervals close and the second will keep different
choices of words disjoint.

\stage{Step 1. Definition of $D_k$}
\phantomsection\label{idx:disjoint}
For $k=m,2m,\ldots$, put
\[
 a=W_k=(X_0,\ldots,X_{k-1}),\qquad
 J_k=\ind_{\{(X_k,\ldots,X_{k+m-1})=u\}}.
\]
Let $B$ be the box containing
$(S_k^\beta(a),S_k^\gamma(a))$.
For $a'\in\{0,1\}^k$, write
\[
 a'\in B
 \quad\Longleftrightarrow\quad
 (S_k^\beta(a'),S_k^\gamma(a'))\in B.
\]
Define
\[
 D_k=J_k\sum_{a'\in B}f_{a'w}(S).
\]

Suppose $J_k=1$. Then $W_{k+m}=au$.
For every $a'\in B$,
\[
 \big|S_{k+m}^\gamma(au)-S_{k+m}^\gamma(a'w)\big|
 \ge |Z|-|\gamma|^m\big|S_k^\gamma(a)-S_k^\gamma(a')\big|>R .
\]
By Step~3 of Lemma~\ref{lem:pair}, for every $\ell\ge k+m$
and every $c\in\{0,1\}^{\ell-k-m}$,
\[
 \big|S_\ell^\gamma(W_\ell)-S_\ell^\gamma(a'wc)\big|>R.
\]
On the other hand, if $\ell=k+m,k+2m,\ldots$ and $J_\ell=1$,
then every $b'$ in the sum defining $D_\ell$ satisfies
\[
 \big|S_\ell^\gamma(W_\ell)-S_\ell^\gamma(b')\big|<R,
\]
since $\operatorname{diam}B_\gamma<R$ for every box.
Hence
\[
 (b'_0,\ldots,b'_{k+m-1})\ne a'w.
\]
\begin{center}
\begin{minipage}{\linewidth}
\centering
\begin{tikzpicture}[font=\small,>=Stealth,
 word/.style={draw=ink!65,rounded corners=2pt,inner sep=3pt,minimum width=14mm},
 next/.style={->,draw=ink!85},diff/.style={<->,draw=sea,thin}]
\node[anchor=east] at (-.95,0) {Sample};
\node[anchor=east] at (-.95,-1.3) {Alternative};
\node at (0,.67) {$k$};
\node at (4,.67) {$k+m$};
\node at (8,.67) {$\ell\ge k+m$};
\node[word] (a) at (0,0) {$a$};
\node[word] (b) at (0,-1.3) {$a'$};
\node[word] (au) at (4,0) {$au$};
\node[word,fill=sea!6] (bw) at (4,-1.3) {$a'w$};
\node[word] (A) at (8,0) {$W_\ell$};
\node[word,fill=sea!6] (B) at (8,-1.3) {$a'w c$};
\draw[next] (a)--node[above] {append $u$} (au);
\draw[next] (b)--node[below] {append $w$} (bw);
\draw[next] (au)--(A);
\draw[next] (bw)--node[below] {append $c$} (B);
\draw[diff] (a)--node[right,text=sea]{same box} (b);
\draw[diff] (au)--node[right,text=sea]{$>R$} (bw);
\draw[diff] (A)--node[right,text=sea]{$>R$} (B);
\end{tikzpicture}\par
{\small At every length $\ell\ge k+m$, the distance between the two $\gamma$-coordinates exceeds $R$.}
\end{minipage}
\end{center}

\stage{Step 2. Estimating $D_k$}
For $a'\in B$, applying $F_{a'w}^{-1}$ to $F_{au}(y)$ adds
the displacement
\[
 t_{a,a'}=t_0+\beta^{m+1}\big(S_k^\beta(a)-S_k^\beta(a')\big),
              \qquad |t_{a,a'}-t_0|<\rho_0.
\]
If $J_k=1$, then $S=F_{au}(Y_{k+m})$.
Since $D_k=0$ when $J_k=0$, \eqref{eq:refinement} gives
\begin{align*}
 D_k&=J_k\beta^{k+m}\mathsf p(w)P_k(B)\,G_a(Y_{k+m}),\\
 G_a(y)&=\sum_{a'\in B}\frac{\mathsf p(a')}{P_k(B)}f(y+t_{a,a'}).
\end{align*}
For every word $b$ (including the empty word) and $n\ge1$,
\eqref{eq:refinement} gives
\[
 f_b(x)=\sum_{c\in\{0,1\}^n}f_{bc}(x)\quad\text{for a.e. }x .
\]
There are only countably many such identities. Since $S$ has
a density, they hold simultaneously at $S$ almost surely.
Fix $n\ge1$ and put $N=(n+1)m$.
For $1\le j\le n$ with $J_{jm}=1$, write each term
in $D_{jm}$ as
\[
 f_{a'w}(S)=
 \sum_{c\in\{0,1\}^{(n-j)m}}f_{a'wc}(S).
\]
By Step~1, all the words $a'wc$ in these sums are distinct.
Hence
\[
 \sum_{j=1}^n D_{jm}
 \le\sum_{b\in\{0,1\}^N}f_b(S)
 =f(S)\quad\text{a.s.}
\]
Letting $n\to\infty$, we obtain
\[
 \sum_{j=1}^{\infty}D_{jm}\le f(S)\quad\text{a.s.}
\]
As $k\to\infty$ through multiples of $m$, $D_k\to0$ a.s. Since
\[
 0\le D_k^s\le f(S)^s\quad\text{a.s.},\qquad
 \E[f(S)^s]=\int_{\R}f(x)^r\,dx<\infty,
\]
dominated convergence gives
\begin{equation}\label{eq:vanishalternatives}
                            \E D_k^s\longrightarrow0 .
\end{equation}
This step works also for $0<s<1$, when summability of $D_k$
alone would give no summability of $D_k^s$.

\stage{Step 3. A lower bound independent of the prefix}
We trim length $\rho_0$ from each end of $I\cap(I-t_0)$ to obtain an
interval $J$ of length $2\rho_0$. For all shifts with $|t-t_0|\le \rho_0$
we have $J+t\subset I$. By Lemma~\ref{lem:positivity}, take
$c>0$ with
\[
                |\{y\in I:f(y)<c\}|<|J|/8.
\]
We consider any convex combination $G(y)$ of the allowed translations
$f(y+t)$. For each $y$ let $b(y)$ be the weight of the terms
with $f(y+t)<c$. Integrating over $J$ gives
$\int_J b(y)\,dy<|J|/8$ by the bound on each translation.
Hence $b(y)\le1/2$ outside a set of length at most $|J|/4$ in $J$.
Removing also the set where $f(y)<c$ leaves at least half of $J$
on which $G(y)\ge c/2$ and $f(y)\ge c$. In particular
\[
         \int_{\R} f(y)G_a(y)^s\,dy
               \ge \tfrac12|J|\,c(c/2)^s=:C_0>0
\]
for every prefix $a$.

\stage{Step 4. The entropy of the boxes}
We condition on $W_k=a$ and the next block. The independent tail
$Y_{k+m}$ has density $f$. For each box $B$ the sum over prefixes
gives $\sum_{a\in B}\mathsf p(a)P_k(B)^s=P_k(B)^r$. Hence
\begin{align*}
 \E D_k^s
   &\ge C_0\mathsf p(u)\beta^{ms}\mathsf p(w)^s
                  \beta^{ks}\sum_{B\in\cB_k} P_k(B)^r\\
   &= C_0\mathsf p(u)\beta^{ms}\mathsf p(w)^s
                 \exp\{-s(H_r(P_k)-k\chi)\}.
\end{align*}
By \eqref{eq:vanishalternatives}, $H_r(P_k)-k\chi$ tends to
infinity along the tested multiples. If $h_r\le\chi$, the same
difference would be bounded above by $\log M_0$ at every length
by Lemma~\ref{lem:boxes}. This proves strictness.
\end{proof}

This proves the necessity of the conditions in
Theorems~\ref{thm:A} and~\ref{thm:B}.
There is also a short deduction of the necessity in
Theorem~\ref{thm:A} from Proposition~\ref{prop:strictPower}.
Indeed, absolute continuity gives an $L^s$ density for some
$s>1$ by Kittle and Kogler \cite[Theorem~1.1]{KK}.
Hence $h_1(v)\ge h_s(v)>\chi$.
If $h_1(v)=\chi$, then $\mu_{\lambda,v}$ is singular.
If $h_r(v)=\chi$ for some $1<r<\infty$, then
$\mu_{\lambda,v}$ has no density in $L^r(\R)$.
For sufficiency we may therefore assume $h_r>\chi$ at the
order in question. Section~\ref{sec:split} then gives $\Lambda>0$.

\section{Fourier coefficients and rounded phases}\label{sec:paths}

Section~\ref{sec:necessity} gives the necessary entropy inequalities.
For sufficiency we first consider the exponent two. We shall group
frequencies according to the rounded values of their phases.
The estimates below relate the decay of a Fourier coefficient
to the errors in the recurrence for these integers.

We fix $T>L_*=(1-\lambda)^{-1}$ and regard $\mu_{\lambda,v}$ as a measure on $\R/T\Z$. Its support
fits in $[0,L_*]$, so passing to the circle identifies no two points
of the support. We use Haar probability $dm=dx/T$ and write
\begin{equation}\label{eq:coefficients}
 e(t)=\ee{t},\qquad \varphi_h(x)=e(hx/T),\qquad
 b_h(v)=\int_{[0,T)}\overline{\varphi_h(x)}\,d\mu_{\lambda,v}(x) \qquad(h\in\Z).
\end{equation}
Independence of the digits and dominated convergence give
\begin{equation}\label{eq:fourierproduct}
 |b_h(v)|^2=\prod_{j=0}^{\infty}\left(1-4v(1-v)\sin^2(\pi\lambda^j h/T)\right).
\end{equation}
In fact the $j$th factor is the squared modulus of
$1-v+v e(-\lambda^j h/T)$. We put
\begin{equation}\label{eq:phaseweight}
 C(h)=\sum_{j=0}^{\infty}\sin^2(\pi\lambda^j h/T),\qquad
 E_K=\{h\in\Z:C(h)\le K\}.
\end{equation}
The series for $C(h)$ has a geometric majorant for each $h$. We have
$$|b_h(v)|^2\le\exp(-4v(1-v)C(h)).$$ To use this decay in a sum
we need information about the frequencies of small $C(h)$.

The inequalities $2\dist(t,\Z)\le|\sin(\pi t)|\le\pi\dist(t,\Z)$ give
\[
 4\sum_{j=0}^{\infty}\dist(\lambda^j h/T,\Z)^2
 \le C(h)\le\pi^2\sum_{j=0}^{\infty}\dist(\lambda^j h/T,\Z)^2 .
\]
Varj\'u and Yu \cite[Theorem~1.5]{VY} use distances to the nearest
integer to bound the Fourier transform for a wider class of self-similar
measures.
Mosquera and Shmerkin \cite[Proposition~2.3]{MS} use the
Erd\H os--Kahane argument to cover the frequencies at which the
Fourier transform is large. Here we need a sum over the frequencies
in $E_K$, with a bound in terms of $K$.

For fair digits, Sahlsten \cite[Problem~2]{SahlstenIFS}
asks which algebraic non-Salem bases yield pointwise Fourier
decay faster than every negative power of $\log|\xi|$.
For rational contractions in $(1/2,1)$ and arbitrary bias,
see \cite[Remark~6.3]{Rational}.

\subsection{Rounding the phases}

We shall reverse the first $N$ phases $\lambda^j h/T$. We get a progression
$\beta^j x$ with $x=\beta^{1-N}h/T$. We group these progressions by the integers $a_j$ in \eqref{eq:rounding}, following the approach of Banthia at
$\lambda=2/3$ \cite[Section~2, (1)--(3)]{Banthia} and its use for
rational contractions in \cite[Sections~4--5]{Rational}. We allow any real $x$,
since later we must also examine a piece of a progression beginning
far from zero.

Let $d$ be the degree of $\beta$ and let $N\ge1$ be an integer.
The \emph{path} starting at $x$ is the sequence
$(a_j,z_j)_{0\le j<N+d}$ defined by
\begin{equation}\label{eq:rounding}
 a_j=\lfloor\beta^jx+1/2\rfloor,\qquad
 z_j=\beta^jx-a_j.
\end{equation}
At step $j$, $0\le j<N$, the recurrence involves the integers
$a_j,\ldots,a_{j+d}$. We therefore keep $d$ additional integers. For example,
if $\beta=3/2$ the real phases satisfy $2\beta^{j+1}x=3\beta^jx$.
Here
$e_j=2a_{j+1}-3a_j=3z_j-2z_{j+1}
\in\{-2,-1,0,1,2\}$.
If $e_j=0$,
$a_j$ must be even and $a_{j+1}$ is forced.

With the coefficients $u_a$ from Section~\ref{sub:split}, we put
\begin{equation}\label{eq:patherror}
 e_j=\sum_{a=0}^d u_a a_{j+a}=-\sum_{a=0}^d u_a z_{j+a}
                   \qquad(0\le j<N).
\end{equation}
\phantomsection\label{idx:depart}Put $J=\{0\le j<N:e_j\ne0\}$,
$E=\sum_{a=0}^d|u_a|$ and $Q=2E+1$. Each error lies in
$[-E,E]\cap\Z$ and thus has at most $Q$ possible values.
Given $a_0,\ldots,a_{d-1}$ and $e_0,\ldots,e_{N-1}$,
we recover the remaining integers $a_d,\ldots,a_{N+d-1}$ by
\begin{equation}\label{eq:recoverlabel}
          a_{j+d}=\frac{e_j-\sum_{a=0}^{d-1}u_a a_{j+a}}{u_d}.
\end{equation}
For the errors of a path the quotient is an integer, even if $u_d>1$.
For related uses of the minimal polynomial recurrence when
rounding errors are small, see Bufetov and Solomyak
\cite[proof of Proposition~5.5]{BS14} and Varj\'u and Yu
\cite[proof of Lemma~3.1]{VY}. In \eqref{eq:pathcost} we also
track the contribution of the roots on the unit circle.

We shall sum over paths of a common length $N$.
\phantomsection\label{idx:rows}A \emph{row} is a finite set of starting points $x\in\R$ with
a common $a_0$ and distinct values of $a_N$. A \emph{column}
specifies a start and its row. The same real start may occur in other
rows. Given $a_0$, the initial $d$ labels have a bounded number of
possibilities, since $|\beta^jx-\beta^ja_0|\le\beta^j/2$ for $j<d$.
Throughout, bounds of this kind may depend on $\beta$.

For $1/2\le u\le3/5$ and $y\in\R$, define
\begin{equation}\label{eq:threshold}
 [y]_u=\lfloor y+1-u\rfloor.
\end{equation}
For $a\in\Z$, $[y]_u=a$ if and only if
$a+u-1\le y<a+u$. For $\epsilon\in\{-1,1\}$ we set
$a'_j=[\epsilon\beta^jx]_u$, $z'_j=\epsilon\beta^jx-a'_j$ and use
\eqref{eq:patherror} with primes. Unless a sign is specified it is
positive. If $u=1/2$ and $\epsilon=1$, then
$a'_j=a_j$, $z'_j=z_j$ and $e'_j=e_j$.
The bounds $|e'_j|\le E$ and the recurrence \eqref{eq:recoverlabel}
remain valid since $|z'_j|\le3/5$.

\subsection{The coefficients
\texorpdfstring{$w_i(\alpha)$}{w\_i(alpha)}
and the cost \texorpdfstring{$\A(I,x)$}{A(I,x)}}

Starting with $a_i,\ldots,a_{i+d-1}$, iterate
\eqref{eq:recoverlabel} with $e_j=0$ for all $j\ge i$. We denote this
rational sequence by $q^{(i)}_t$, $t\ge0$, so $q^{(i)}_t=a_{i+t}$
for $0\le t<d$. This applies to every tuple in $\Z^d$,
including $(a'_i,\ldots,a'_{i+d-1})$.

The roots $\alpha$ of $P$ are distinct. For each root we put
\begin{equation}\label{eq:rootcoord}
 \frac{P(Y)}{Y-\alpha}=\sum_{a=0}^{d-1}q_a(\alpha)Y^a,\qquad
 U_i(\alpha)=\sum_{a=0}^{d-1}q_a(\alpha)a_{i+a},\qquad
 w_i(\alpha)=\frac{U_i(\alpha)}{P'(\alpha)} .
\end{equation}
We write $U_i=U_i(\beta)$. Evaluating the quotient at another root
gives zero, and evaluating it at $\alpha$ gives $P'(\alpha)$.
Thus
\[
(a_i,\ldots,a_{i+d-1})
=\sum_{P(\alpha)=0}w_i(\alpha)
(1,\alpha,\ldots,\alpha^{d-1}).
\]
For every root $\alpha$ of $P$ and $t\ge0$, we have
\[
\sum_{a=0}^d u_a\alpha^{t+a}=\alpha^t P(\alpha)=0.
\]
Consequently,
\begin{equation}\label{eq:pathupdate}
 q^{(i)}_t=\sum_{P(\alpha)=0} w_i(\alpha)\alpha^t,\qquad
 U_{i+1}(\alpha)=\alpha U_i(\alpha)+e_i .
\end{equation}
The second identity follows by multiplying the quotient by $Y-\alpha$
and applying the coefficients to the labels starting at $i$.

The tuple $(z_i,\ldots,z_{i+d-1})$ has coordinates
$\xi_i(\alpha)=\ind_{\{\alpha=\beta\}}\beta^i x-w_i(\alpha)$.
In particular, writing $A_i^\circ=\xi_i(\beta)$, we have
\[
 z_i=\sum_{P(\alpha)=0} \xi_i(\alpha),\qquad
 \xi_{i+1}(\alpha)=\alpha \xi_i(\alpha)-e_i/P'(\alpha).
\]
For every $0\le i\le N$, including the last tuple, we have
\begin{equation}\label{eq:coordbound}
 |\xi_i(\alpha)|\le B\max_{0\le a<d}|z_{i+a}|\le B,\qquad
 B=1+\max_{P(\alpha)=0}\frac{\sum_{a=0}^{d-1}|q_a(\alpha)|}{|P'(\alpha)|}.
\end{equation}
Indeed, $\xi_i(\alpha)=\frac{1}{P'(\alpha)}\sum_{a=0}^{d-1}q_a(\alpha)z_{i+a}$. The identities and bounds hold equally for the primed
path, using $\epsilon x$ in place of $x$.

While $e_i=0$, a coordinate with $|\alpha|<1$ decays
to the right. For $|\alpha|>1$ it decays to the left. If $e_i=0$ and $|\alpha|=1$, then
\[
 |\xi_{i+1}(\alpha)|
 =|\alpha\xi_i(\alpha)|
 =|\xi_i(\alpha)|.
\]
Thus $\lvert J\rvert$ alone need not bound $\sum_{j=0}^{N-1}\lvert z_j\rvert^2$.
For $I\subset\{0,\ldots,N-1\}$, use $a_j$ from
\eqref{eq:rounding} to define the \emph{cost} on $I$ by
\begin{equation}\label{eq:pathcost}
 \nu_i=\sum_{\substack{P(\alpha)=0\\|\alpha|=1}}|w_i(\alpha)|^2,\qquad
 \A(I,x)=\sum_{i\in I}\big(\ind_{\{e_i\ne0\}}+\nu_i\big).
\end{equation}
We also write $\A(I)$ when the start is clear. Here $\nu_{i+1}=\nu_i$
if $e_i=0$. Restricting to $[l,t)$ with the new start $\beta^l x$
gives exactly the same costs there, since we keep all sites through
$t+d-1$. All step intervals are half-open with integer endpoints.

\begin{lemma}[Local estimates]\label{lem:path}
For a path of length $N$ starting at $x\in\R$, let $a_i,z_i$
be as in \eqref{eq:rounding}, set $J=\{0\le j<N:e_j\ne0\}$
with errors \eqref{eq:patherror}, and take $\nu_i,\A$ as in
\eqref{eq:pathcost}. With $B$ from \eqref{eq:coordbound},
each step has cost at most $C_*=1+dB^2$. There are constants
$C,C_3\ge1$ and $0<\kappa_0<1$ depending only on $\beta$ with the
following properties for every $I=[l,t)\subset[0,N)$.
\begin{enumerate}[label=\textup{(\roman*)}]
\item For each $i\in I$,
\begin{equation}\label{eq:res}
 |z_i|^2\le C\left(\nu_i+\kappa_0^{i-l}+\kappa_0^{t-i}
                         +\sum_{j\in J\cap I}\kappa_0^{|i-j|}\right).
\end{equation}
\item We have
\begin{align}
 \sum_{i=l}^{t+d-1}|z_i|^2&\le C(1+\A(I,x)),\label{eq:summable}\\
 \A(I,x)&\le C_3\left(1+\sum_{i\in I}|z_i|^2\right).\label{eq:reverse}
\end{align}
\item For $\epsilon\in\{-1,1\}$ and $u\in[1/2,3/5]$, use the primed
quantities from \eqref{eq:threshold} and let $E=\sum_{a=0}^d|u_a|$.
Then
\begin{equation}\label{eq:shifts}
 a_i-\epsilon a'_i\in\{-1,0,1\},\quad |z'_i|\le\tfrac32|z_i|,
 \quad |e'_j|^2\le (3E/2)^2\sum_{a=0}^d|z_{j+a}|^2.
\end{equation}
The first two estimates apply at all sites and the last at all steps.
For the positive sign $a_i-a'_i\in\{0,1\}$.
\end{enumerate}
\end{lemma}
\begin{proof}
The bound for one step follows from \eqref{eq:coordbound}.

\textup{(i)} Choose $0<\kappa_0<1$ so that for every root
$\alpha$ of $P$,
\[
 |\alpha|<1\ \Longrightarrow\ |\alpha|\le\kappa_0,\qquad
 |\alpha|>1\ \Longrightarrow\ |\alpha|^{-1}\le\kappa_0.
\]
We iterate from $l$ in the first case and from $t$ in the second. Then
\[
 \xi_i(\alpha)=
 \begin{cases}
 \displaystyle\alpha^{i-l}\xi_l(\alpha)-
       \sum_{j=l}^{i-1}\alpha^{i-1-j}e_j/P'(\alpha),&|\alpha|<1,\\[4pt]
 \displaystyle\alpha^{i-t}\xi_t(\alpha)+
       \sum_{j=i}^{t-1}\alpha^{i-1-j}e_j/P'(\alpha),&|\alpha|>1 .
 \end{cases}
\]
By the endpoint bounds and $|e_j|\le E$, these moduli are bounded by
a constant times the geometric terms in \eqref{eq:res}. Their squares
satisfy the same estimate after multiplication by $B$. If $|\alpha|=1$, then $\alpha\ne\beta$, so
$\xi_i(\alpha)=-w_i(\alpha)$. Use
$|z_i|^2\le d\sum_{P(\alpha)=0}|\xi_i(\alpha)|^2$ to get \eqref{eq:res}.

\textup{(ii)} We sum \eqref{eq:res} over $i\in I$. Each $j\in J\cap I$
contributes at most $C(1+\kappa_0)/(1-\kappa_0)$. The two endpoint
terms have bounded sums. Since $\sum_{i=t}^{t+d-1}\lvert z_i\rvert^2\le d/4$, we obtain \eqref{eq:summable}.

Conversely, since $e_i\in\Z$, we have $\ind_{\{e_i\ne0\}}\le |e_i|^2$.
By \eqref{eq:patherror} and \eqref{eq:coordbound},
$\ind_{\{e_i\ne0\}}+\nu_i
\le C\sum_{a=0}^d |z_{i+a}|^2$. Each site occurs
at most $d+1$ times. The $d$ sites beyond $I$ add a bounded amount,
giving \eqref{eq:reverse} even for $|I|<d$.

\textup{(iii)} Since $a_i-\epsilon a'_i=\epsilon z'_i-z_i$,
\[
 |a_i-\epsilon a'_i|\le |z'_i|+|z_i|\le3/5+1/2<2.
\]
The difference is integral. For $\epsilon=1$ it is nonnegative by
monotonicity in $u$. If it vanishes, $|z'_i|=|z_i|$. Otherwise
$|z_i|\ge1-|z'_i|\ge2/5$, so $|z'_i|\le 3|z_i|/2$.
This also covers ties. By \eqref{eq:patherror},
\[
 |e'_j|\le E\max_{0\le a\le d}|z'_{j+a}|
       \le (3E/2)\Big(\sum_{a=0}^d|z_{j+a}|^2\Big)^{1/2}.
\]
\end{proof}

\subsection{Returning to the frequencies}

We write $\rho(y)=\dist(y,\Z)$ and put
\begin{equation}\label{eq:phasePhi}
 \Phi_N(x)=\sum_{j=0}^{N-1}\rho(\beta^jx)^2=\sum_{j=0}^{N-1}|z_j|^2 .
\end{equation}
The following choice of length will work for both our Fourier estimates.

\begin{lemma}\label{lem:frequencies}
Let $\cH$ be a finite subset of $\Z$. We fix $T>L_*$ and take $C(h)$
from \eqref{eq:phaseweight}, $\Phi_N$ from \eqref{eq:phasePhi}
and $\A,C_3$ from Lemma~\ref{lem:path}. We take any $N$ large enough that
$x_h=\beta^{1-N}h/T$ satisfies $|x_h|<1/2$ for every $h\in\cH$.
The starts $x_h$ split into at most $\lceil T/\beta\rceil$ rows
by residues of $h$ modulo $\lceil T/\beta\rceil$. They satisfy
\begin{align}
 4\Phi_N(x_h)&\le C(h)
       \le\pi^2\left(\Phi_N(x_h)+\frac{\lambda^2}{4(1-\lambda^2)}\right),
          \label{eq:pathenergy}\\
 \A([0,N),x_h)&\le C_3(1+C(h)/4).\label{eq:frequencycost}
\end{align}
In particular $N$ can be chosen in any prescribed unbounded set of
positive integers.
\end{lemma}
\begin{proof}
All starts have $a_0=0$. We put $M=\lceil T/\beta\rceil$. For distinct
$h,h'\in\cH$ in the same residue class modulo $M$,
\[
 |\beta^Nx_h-\beta^Nx_{h'}|=\beta |h-h'|/T\ge\beta M/T\ge1.
\]
Thus $a_N(x_h)\ne a_N(x_{h'})$, even at ties and for negative
frequencies.

Since $2t/\pi\le\sin t\le t$ for $0\le t\le\pi/2$ and
$|\sin(\pi y)|=\sin(\pi\rho(y))$, we have
$4\rho(y)^2\le\sin^2(\pi y)\le\pi^2\rho(y)^2$. For the first $N$
terms use $\beta^j x_h=\lambda^{N-1-j}h/T$. For the tail use
\[
 \sum_{a=1}^{\infty}\sin^2(\pi\lambda^a x_h)
 \le\pi^2 x_h^2\sum_{a=1}^{\infty}\lambda^{2a}
 \le\frac{\pi^2\lambda^2}{4(1-\lambda^2)}.
\]
This proves \eqref{eq:pathenergy}. We apply \eqref{eq:reverse} to obtain
\eqref{eq:frequencycost}.
\end{proof}

\subsection{The contribution of roots
\texorpdfstring{$\alpha$ with $|\alpha|=1$}{of modulus one}}

We consider again $\beta=\sqrt\theta$ from Section~\ref{sec:split}.
Here $P(Y)=Y^8-Y^6-Y^4-Y^2+1$. Even if $e_0=\cdots=e_{N-1}=0$, a root $\alpha$
with $|\alpha|=1$ may satisfy
$|w_j(\alpha)|=|w_0(\alpha)|>0$
for all $0\le j<N$.

\begin{proposition}\label{prop:bad}
Let $\beta=\sqrt\theta$ with $\theta$ as in \eqref{eq:quartic}.
For every sufficiently large $N$ and every $0<h\le1/10$ there
is an integer $x$ for which the errors \eqref{eq:patherror} vanish
for $0\le j<N$ and the numbers $z_j$ in \eqref{eq:rounding} satisfy
\[
 \max_{0\le j<N+8}|z_j|\le 1.1h,\qquad
 \sum_{j=0}^{N-1}|z_j|\asymp Nh,\qquad \sum_{j=0}^{N-1}|z_j|^2\asymp Nh^2 .
\]
The comparison constants are independent of $h$ and $N$.
\end{proposition}
\begin{proof}
Let $\zeta$ be a conjugate of $\beta$ with $|\zeta|=1$.
For $j\ge0$, we put
\[
 g_j=h\Im(\zeta^j).
\]
We first approximate $g_1,\ldots,g_7$ modulo one.
For $\mathbf n\in\Z^7\setminus\{0\}$, the number
$\omega=\sum_{j=1}^7 n_j\beta^j$ is irrational since $\beta$ has degree eight.
The geometric sum gives
\[
 \frac1M\sum_{x=1}^M e(x\omega)
   =\frac{e(\omega)(1-e(M\omega))}{M(1-e(\omega))}\longrightarrow0 .
\]
By Weyl's criterion, the sequence
\[
 (x\beta,\ldots,x\beta^7),\qquad x=1,2,\ldots,
\]
is uniformly distributed in $(\R/\Z)^7$ and hence dense there.

We choose $x$ and integers $a_0,\ldots,a_7$ with $a_0=x$ and
$|\beta^jx-a_j-g_j|<h4^{-N}/10$ for $0\le j<8$. For $0\le j<N$, set
\[
 a_{j+8}=a_{j+6}+a_{j+4}+a_{j+2}-a_j.
\]
The differences
$d_j=\beta^jx-a_j-g_j$ satisfy
\[
 d_{j+8}=d_{j+6}+d_{j+4}+d_{j+2}-d_j,\qquad
 |d_{j+8}|\le4\max_{0\le t<8}|d_{j+t}|\qquad(0\le j<N).
\]
Thus $|d_j|<h/10$ for $0\le j<N+8$. Since
$|\beta^jx-a_j|\le1.1h<2/5$, we have
\[
 a_j=[\beta^j x]_u \qquad (1/2\le u\le 3/5).
\]

Since $\zeta^2\ne1$, summing the geometric progression of powers of
$\zeta^2$ gives $\sum_{j=0}^{N-1}\Im(\zeta^j)^2=N/2+O(1)$.
The sum of the absolute values of these imaginary parts is at least
as large. Allowing $h/10$ error per site gives the lower bound on
$\sum_{j=0}^{N-1}|z_j|$, hence that on $\sum_{j=0}^{N-1}|z_j|^2$ by Cauchy--Schwarz.
The upper bounds follow from the maximum.
\end{proof}

For fixed $h$ this rules out \eqref{eq:summable} if we replace $\A(I,x)$ by $\lvert J\cap I\rvert$. For $h=1/(10\sqrt N)$ the cost stays bounded by
\eqref{eq:reverse}, while the absolute sum grows like $\sqrt N$.
This distinction will matter when we add several paths.

\section{A bound for a row in terms of its length}\label{sec:dimension}

To sum the Fourier products in Section~\ref{sec:paths}, we first fix
the initial integer and sum a supremum over each possible final integer.
The estimate in Proposition~\ref{prop:row} depends on the length $h$.
In Section~\ref{sec:det} we shall replace this dependence by one on
the cost \eqref{eq:pathcost}. We follow the row argument in
\cite[Section~5]{Rational}. Here the digits of the auxiliary
law can give equal sums, even when the original binary digits
cannot. Example~\ref{ex:quartic} illustrates this distinction.

\subsection{The dimension of a self-similar measure}
For a probability measure $\nu$ of bounded support on the line let
$\mathcal D_j$ be the partition into half-open intervals of length $2^{-j}$
with endpoints in $2^{-j}\Z$. Set
\begin{equation}\label{eq:dimensiondef}
 \tau_\nu(q)=\liminf_{j\to\infty}
       \frac{-\log\sum_{I\in\mathcal D_j}\nu(I)^q}{j\log2},
 \qquad D_q(\nu)=\frac{\tau_\nu(q)}{q-1}\quad(1<q<\infty).
\end{equation}
When $D_q(\nu)=1$, we use the bound
$2^{j(q-1)}\sum_{I\in\mathcal D_j}\nu(I)^q\le 2^{o(j)}$
as $j\to\infty$. The left-hand side may still grow with $j$.

We use the following formula at arbitrarily large finite orders
for an auxiliary difference law in the proof of
Proposition~\ref{prop:row}, and at a fixed order $s$ for
$\mu_{\lambda,v}$ in the proof of Lemma~\ref{lem:operator}(iv).

\begin{theorem}[Shmerkin {\cite[Corollary~17]{Sh}}]\label{thm:dimension}
Let $0<a<1$ be algebraic and let $\mathsf B_0,\mathsf B_1,\ldots$ be independent
copies of a random variable of finite support in the real algebraic numbers.
We write $\nu$ and $\nu_m$ for the laws of $\sum_{j=0}^{\infty}a^j \mathsf B_j$ and
$\sum_{j=0}^{m-1}a^j \mathsf B_j$, respectively. With $D_q$ as in \eqref{eq:dimensiondef}, for $1<q<\infty$,
\[
 D_q(\nu)=\min\left\{1,\
 \lim_{m\to\infty}
 \frac{-\log\sum_{z\in\operatorname{supp}\nu_m}\nu_m\{z\}^q}{(q-1)m\log(1/a)}\right\}.
\]
Each distinct atom of $\nu_m$ occurs once, with its full mass.
\end{theorem}

We explain why the second entry in the minimum being at least one
implies $D_q(\nu)=1$, even if several words give the same value.
In particular, we specify the mesh needed in
\cite[Proposition~12]{Sh}. The maps are $x\mapsto ax+b$,
where $a$ is fixed and $b\in\operatorname{supp}\nu_1$.
The probabilities $\nu_1\{b\}$ need not be algebraic.
Choose $T(x)=cx+t$ with $c,t\in\Q$ and $c\ne0$ so that
$T(b/(1-a))\in(0,1)$ for each $b\in\operatorname{supp}\nu_1$.
Then $T(\operatorname{supp}\nu)\subset[0,1)$ and the maps
$x\mapsto ax+cb+(1-a)t$ send $[0,1)$ into itself. For $I\in\mathcal D_j$,
\[
 |T(I)|=|c|2^{-j},\qquad
 |T^{-1}(I)|=|c|^{-1}2^{-j}.
\]
Each of these intervals meets at most
$M=2+\max\{|c|,|c|^{-1}\}$ intervals in $\mathcal D_j$.
Hence, by H\"older's inequality,
\[
 \left|
 \log\sum_{I\in\mathcal D_j}\nu(T^{-1}(I))^q
 -
 \log\sum_{I\in\mathcal D_j}\nu(I)^q
 \right|
 \le (q-1)\log M .
\]

After $m$ steps, the map $x\mapsto a^m x+z$ becomes
\[
 T(a^m T^{-1}(x)+z)
 =a^m x+cz+(1-a^m)t.
\]
Thus the level-$m$ law of the conjugated system is
$(T_m)_\#\nu_m$, where $T_m(z)=cz+(1-a^m)t$.
Since $T_m$ is injective, it preserves all atom masses.
Its slope is $c$ for every $m$, so the same interval comparison gives
\[
 \left|\log\sum_{I\in\mathcal D_j}\nu_m(T_m^{-1}(I))^q
        -\log\sum_{I\in\mathcal D_j}\nu_m(I)^q\right|
 \le (q-1)\log M
\]
uniformly in $m$ and $j$. After division by $m\log(1/a)$ this
error tends to zero. We can therefore apply the proposition to
the conjugated system and use its limiting identity for the original laws.

For some $C>0$ and every $m\ge1$, distinct
$z,z'\in\operatorname{supp}\nu_m$ satisfy $|z-z'|\ge e^{-Cm}$. Indeed in a common number field choose a positive integer $D$
so that $Da$ and all $Db$ with $b\in\operatorname{supp}\nu_1$ are algebraic integers. Multiplication by
$D^m$ makes the difference integral, and every conjugate of this
product is at most exponential in $m$. Its norm is a nonzero integer, so bounding all the other conjugates
from above gives the claimed lower bound.
Thus if $n(m)=\lceil m\log_2(1/a)\rceil$, a sufficiently large
\emph{fixed} integer $R$ makes $2^{-R n(m)}<e^{-C m}$ for all $m$.

The limit of the finite entropies per step exists by subadditivity.
By H\"older's inequality, $\tau_\nu(q)$ and
\[
 \lim_{m\to\infty}\frac{-1}{m\log(1/a)}
   \log\sum_{z\in\operatorname{supp}\nu_m}\nu_m\{z\}^q
\]
are finite concave functions of $q>1$. Suppose the second entry of the minimum is at least one
but $\tau_\nu(q)<q-1$. By continuity there is a nearby differentiability
point $t$ of $\tau_\nu$ where $\tau_\nu(t)<t-1$ and the displayed
limit at $t$ is still strictly larger than
$\tau_\nu(t)$. By \cite[Proposition~12]{Sh},
\[
 \tau_\nu(t)=\lim_{m\to\infty}
 \frac{-\log\sum_{I\in\mathcal D_{R n(m)}}\nu_m(I)^t}
      {m\log(1/a)} .
\]
Since $2^{-R n(m)}<e^{-Cm}$, each such interval contains at most
one point of $\operatorname{supp}\nu_m$. Hence
\[
 \sum_{I\in\mathcal D_{R n(m)}}\nu_m(I)^t
 =\sum_{z\in\operatorname{supp}\nu_m}\nu_m\{z\}^t ,
\]
contrary to the strict inequality above. In particular the only algebraicity
used here concerns the ratio and translations.

\subsection{\texorpdfstring{$g_i(y)=\eta+(1-\eta)G_i(y)\ge\eta>0$}{A lower bound for gi}}
We next describe the weights to be summed. For the first application we can take a single label $i$ and set
\[
 P_i(z)=\mathsf p(z)=\prod_{t=0}^{b-1}v^{z_t}(1-v)^{1-z_t}
 \qquad(z\in\{0,1\}^b).
\]
Allowing a choice of laws now will let us use the same proof after
conditioning in Section~\ref{sec:conditional}.

\phantomsection\label{idx:block}We fix a positive integer $b$.
Let $\mathcal I$ be a finite set of labels.
In Section~\ref{sec:paths}, we use the integers $a_j$ as labels.
Here each $i\in\mathcal I$ specifies a probability distribution
$P_i$ on $\{0,1\}^b$. Let $m_i$ be the distribution of
$\sum_{t=0}^{b-1}\lambda^t z_t$ when $z$ has law $P_i$. We write
$m_i^0=\sum_{z\in\operatorname{supp}m_i} m_i\{z\}^2$. This is the probability that two independent
words have the same \emph{value}. We fix $0<\eta<1$ and put
\begin{align}
 G_i(y)&=\left|\sum_{z\in\{0,1\}^b}P_i(z)e(z\cdot y)\right|^2,
 &g_i(y)&=\eta+(1-\eta)G_i(y),\qquad y\in\R^b,\label{eq:positive}\\
 A_i&=B_b\beta^b\big(\eta+(1-\eta)m_i^0\big).
 \label{eq:factor}
\end{align}
The number $B_b$ bounds the number of ways to split a value at $b$
as in Lemma~\ref{lem:split}. Since $g_i\ge\eta>0$, we can take
logarithms even at a zero of the Fourier factor $G_i$.

Let $\ell\ge1$ be an integer, set $L=b\ell$ and give
$w=(w_0,\ldots,w_{\ell-1})\in\mathcal I^\ell$ a fixed law $\varpi$.
In Proposition~\ref{prop:row} we assume
\begin{equation}\label{eq:admissible}
                 \E_\varpi A_w\le1,\qquad A_w=\prod_{j=0}^{\ell-1} A_{w_j}.
\end{equation}
The labels within the group need not be independent.
For $y=(y_0,\ldots,y_{L-1})$ we put
\[
 g_w(y)=\prod_{j=0}^{\ell-1}g_{w_j}\big((y_{bj+b-1-t})_{0\le t<b}\big),
 \qquad F(y)=-\log\E_\varpi g_w(y).
\]
The reversal inside each block comes from reading a contracting
sum in the expanding direction. The function $F$ is nonnegative,
smooth and periodic in each variable, with $F(0)=0$ and $F(-y)=F(y)$.
For $h=mL$, let
\begin{equation}\label{eq:groupcost}
 S_h(x)=\sum_{j=0}^{m-1}F((\beta^{jL+t}x)_{0\le t<L}).
\end{equation}
The quantity $S_h(x)$ is the negative logarithm of the product of the
averaged factors. It differs from the cost $\A([0,h),x)$.
The partial sum $S_h^\beta$ in \eqref{eq:partial} is a different quantity.

\begin{proposition}\label{prop:row}
Let $L=b\ell$ and suppose that the laws $P_i,\varpi$ satisfy
\eqref{eq:admissible} with $A_i$ defined by \eqref{eq:factor}.
For $u\in[1/2,3/5]$, put
\[
 I_j^u=[j+u-1,j+u),\qquad j\in\Z.
\]
Then for every $\xi>0$ and every positive multiple $h$ of $L$,
the function $S_h$ defined by \eqref{eq:groupcost} satisfies
\begin{equation}\label{eq:row}
 \sup_{a\in\Z}\sum_{l\in\Z}
 \sup_{x\in I_a^u\cap\beta^{-h}I_l^u}
 e^{-S_h(x)}\le C_{\xi,L}e^{\xi h}.
\end{equation}
We take the inner supremum to be zero if
$I_a^u\cap\beta^{-h}I_l^u=\varnothing$.
The constant $C_{\xi,L}$ is independent of $u$ and $h$
and may depend on $(P_i)_{i\in\mathcal I}$ and $\varpi$.
\end{proposition}

\begin{proof}
Write $h=mL$ with $m\ge1$.
We first express $e^{-S_h}$ in terms of a characteristic
function. We then estimate the mass of intervals of length
$\lambda^h$ and integrate against a Gaussian.

\stage{Step 1. A difference of two block sums}

Let $w$ have law $\varpi$. Given $w$, we choose a pair of words
in each block, independently across blocks. In a block with label
$i$, we take both words to be the zero word with probability $\eta$.
With probability $1-\eta$, we draw the two words independently
from $P_i$.

In each block we take the coordinatewise difference of the two
words and reverse the order of the coordinates. The resulting
vector $D=(D_0,\ldots,D_{L-1})$ satisfies
\[
 D\in\{-1,0,1\}^L,\qquad
 \E e(D\cdot y)=e^{-F(y)}.
\]
The probability $\eta$ that both words are set equal to zero
gives the first term of $g_i$ in \eqref{eq:positive}.

Put
\[
 \mathsf B=\sum_{t=0}^{L-1}\lambda^{L-1-t}D_t.
\]
Let $(\mathsf B_j)_{j\ge0}$ be independent copies of
$\mathsf B$ and define
\[
 Y_m=\sum_{j=0}^{m-1}\lambda^{Lj}\mathsf B_j,
 \qquad
 Y_\infty=\sum_{j=0}^{\infty}\lambda^{Lj}\mathsf B_j.
\]
Reversing the order of the $m$ groups gives
\begin{equation}\label{eq:char}
 e^{-S_h(\beta^{-h}y)}=\E e(\lambda yY_m).
\end{equation}
The factor $\lambda$ comes from the last phase
$\beta^{-1}y=\lambda y$.

\stage{Step 2. Bounding $\max_{a\in\R}\Prob(Y_m=a)$}

Condition on the labels and on the choices of the blocks
in which both words are set equal to zero.
Put $k=m\ell$. The two unsigned sums are conditionally
independent and have the same law $Q_0$.
Each sum consists of $k$ independent block values.

Let $i_j$ be the label of block $j$, $0\le j<k$.
Call a block active if its two words are chosen independently
with law $P_{i_j}$. The remaining blocks have value zero.

Within a group, the digit at position $t$ of the original word
in block $j$ has weight
\[
 \lambda^{L-1-(bj+b-1-t)}=\lambda^{b(\ell-1-j)+t}
 \qquad(0\le j<\ell,\ 0\le t<b).
\]
Thus the blocks occur in reverse order within each group, but the
digits within each block retain their original order. Concatenate
the unsigned words in increasing order of their powers of $\lambda$
to obtain a word $z$ of length $h=kb$. Its value is
\[
 \sum_{t=0}^{h-1}\lambda^t z_t=\beta^{1-h}S_h^\beta(z).
\]
Applying Lemma~\ref{lem:split} successively at the first $k-1$
block boundaries gives at most $B_b^{k-1}$ representations
of each sum as a tuple of block values.

Write $Q_0(z)=Q_0(\{z\})$.
For every $a\in\R$, the conditional probability that the
difference equals $a$ is bounded by
\[
 \sum_{z\in\operatorname{supp}Q_0}Q_0(z)Q_0(z-a)
 \le\sum_{z\in\operatorname{supp}Q_0}Q_0(z)^2
 \le B_b^{k-1}
 \prod_{\substack{0\le j<k\\j\ \mathrm{active}}}
 m_{i_j}^0.
\]
Both inequalities follow from the Cauchy--Schwarz inequality.
For the second inequality, apply the Cauchy--Schwarz inequality to the
tuples of block values giving the same sum.

Averaging first over the choices of the active blocks and
then over the independent group labels gives
\[
 \max_{a\in\R}\Prob(Y_m=a)
 \le B_b^{-1}\lambda^{mL}
 \left(
 \sum_{w\in\mathcal I^\ell}\varpi(\{w\})A_w
 \right)^m
 \le\lambda^{mL}.
\]
The last inequality follows from \eqref{eq:admissible}.

\stage{Step 3. The mass of a short interval}

Let $\nu_m$ be the law of $Y_m$.
For every $1<q<\infty$, Step~2 gives
\[
 \sum_{z\in\operatorname{supp}\nu_m}\nu_m(\{z\})^q
 \le
 \left(
 \max_{z\in\operatorname{supp}\nu_m}\nu_m(\{z\})
 \right)^{q-1}
 \le\lambda^{mL(q-1)}.
\]
The maps $x\mapsto\lambda^Lx+\mathsf B$ have algebraic
coefficients and the same contraction ratio.
By Theorem~\ref{thm:dimension},
\[
 D_q(\operatorname{law}(Y_\infty))=1.
\]
Consequently,
\[
 \sum_{J\in\mathcal D_j}\Prob(Y_\infty\in J)^q
 \le 2^{-j(q-1)+o(j)}.
\]

For a related use of the dimension formula for symmetrized
blocks, see Kittle and Kogler \cite[Section~3.3]{KKEntropy}.
We now pass from large finite orders to interval masses as
in \cite[Lemma~1.7]{Shmerkin}.
Fix $q$ with $\chi/q<\xi/2$ and put
$j=\lfloor h\log_2\beta\rfloor$. Then
\[
 \max_{J\in\mathcal D_j}\Prob(Y_\infty\in J)
 \le 2^{-j(1-1/q)+o(j)}
 =\lambda^h\exp(h\chi/q+o(h)).
\]
Since
\[
 |Y_\infty-Y_m|\le\frac{\lambda^h}{1-\lambda},
\]
we have, for every $y\in\R$,
\[
 \Prob(Y_m\in[y,y+\lambda^h])
 \le
 \Prob\left(
 Y_\infty\in
 \left[y-\frac{\lambda^h}{1-\lambda},
 y+\lambda^h+\frac{\lambda^h}{1-\lambda}\right]
 \right).
\]
The interval on the right meets at most $C_\lambda$
intervals in $\mathcal D_j$. Hence
\begin{equation}\label{eq:mass}
 \sup_{y\in\R}\Prob(Y_m\in[y,y+\lambda^h])
 \le C_{\xi,L}\lambda^h e^{\xi h}.
\end{equation}

\stage{Step 4. Integration against a Gaussian}

With $y=\beta^h x$, we have
\[
 \left|\frac{d}{dy}S_h(\beta^{-h}y)\right|
 \le\|\nabla F\|_\infty
 \sum_{t=0}^{h-1}\beta^{t-h}
 \le\frac{\|\nabla F\|_\infty}{\beta-1},
\]
where $\|\nabla F\|_\infty$ is the maximum of the
supremum norms of the partial derivatives of $F$.
Since $|I_l^u|=1$, it follows that
\[
 \sup_{y\in I_l^u}e^{-S_h(\beta^{-h}y)}
 \le C_L\int_{I_l^u}e^{-S_h(\beta^{-h}y)}\,dy.
\]

For $a\in\Z$, put
\[
 \gamma_a(y)=
 \exp\left(-\pi\left(\frac{y-\beta^ha}{\beta^h}\right)^2\right).
\]
If $I_l^u\cap\beta^h I_a^u\ne\varnothing$, then
\[
 |y-\beta^ha|\le2\beta^h,\qquad
 \gamma_a(y)\ge e^{-4\pi}
 \quad(y\in I_l^u).
\]
Since the intervals $I_l^u$, $l\in\Z$, are pairwise disjoint,
\[
 \sum_{l\in\Z}
 \sup_{x\in I_a^u\cap\beta^{-h}I_l^u}e^{-S_h(x)}
 \le C_L e^{4\pi}
 \int_{\R}\gamma_a(y)e^{-S_h(\beta^{-h}y)}\,dy.
\]
By \eqref{eq:char} and the Fourier transform of a Gaussian,
\[
 \int_{\R}\gamma_a(y)e^{-S_h(\beta^{-h}y)}\,dy
 =\beta^h\E\big[
 e(\lambda\beta^haY_m)
 \exp(-\pi\lambda^2\beta^{2h}Y_m^2)
 \big].
\]
Since $|e(\lambda\beta^haY_m)|=1$, we obtain
\[
 \int_{\R}\gamma_a(y)e^{-S_h(\beta^{-h}y)}\,dy
 \le\beta^h\E\exp(-\pi\lambda^2\beta^{2h}Y_m^2).
\]
Applying \eqref{eq:mass} to the intervals
$[j\lambda^h,(j+1)\lambda^h)$, $j\in\Z$, gives
\[
 \beta^h\E\exp(-\pi\lambda^2\beta^{2h}Y_m^2)
 \le C_{\xi,L}e^{\xi h}
 \sum_{j\in\Z}
 \exp\big(-\pi\lambda^2\dist(0,[j,j+1])^2\big)
 \le C'_{\xi,L}e^{\xi h}.
\]
The bound is independent of $a$ and $u$.
Taking the supremum over $a\in\Z$ proves \eqref{eq:row}.
\end{proof}

\begin{corollary}\label{cor:word}
Let $u,h,L,\xi,S_h$ satisfy the hypotheses of Proposition~\ref{prop:row}.
If $X$ is a finitely supported real random variable and its rounded
value $\rr X$ in \eqref{eq:threshold} is constant, then
\begin{equation}\label{eq:word}
 \HH((\rr{\beta^j X})_{0\le j\le h})\le\E S_h(X)+\xi h+C_{\xi,L}.
\end{equation}
\end{corollary}
\begin{proof}
For the fixed initial integer $a=\rr X$ we put
\[
 p_l=\Prob(\rr{\beta^h X}=l),\qquad
 w_l=\sup_{\substack{x\in I_a^u\\\beta^h x\in I_l^u}}e^{-S_h(x)},
 \qquad I=\{l\in\Z:p_l>0\}.
\]
Since $w_l>0$ on $I$, Jensen's inequality gives
\[
 -\sum_{l\in I}p_l\log p_l\le-\sum_{l\in I}p_l\log w_l+\log\sum_{l\in I}w_l
                  \le\E S_h(X)+\xi h/2+O_{\xi,L}(1),
\]
using \eqref{eq:row} with $\xi/2$. Fix $l\in I$.
As $X$ increases in $\beta^{-h}I_l^u$,
each $[\beta^jX]_u$ with $0\le j<h$ changes at most once. This leaves at most $h+1$
different words. Their conditional entropy is at most
$\log(h+1)\le \xi h/2+O_\xi(1)$, which gives \eqref{eq:word}.
\end{proof}

For paths of cost $k$ the Fourier estimate in Section~\ref{sec:square}
will supply a factor $e^{-ck}$ with $c>0$. The factor $e^{\xi h}$
in \eqref{eq:row} can outweigh this decay if $h/k$ is large.
Replacing it by $e^{\xi k}$ would suffice for every $\xi<c$.

\section{The number of consecutive zeros in
\texorpdfstring{$(e_j)$}{(e\_j)}}
\label{sec:depth}

Our aim is to replace the term $\xi h$ in \eqref{eq:word}
by an estimate in terms of $\A([0,h),x)$ defined in
\eqref{eq:pathcost}. Write
\[
 J=\{0\le j<N:e_j\ne0\}=\{j_1<\cdots<j_{|J|}\}.
\]
We need to determine $J$ without recording
$j_{a+1}-j_a-1$ for each $1\le a<|J|$. Given $(a_i,\ldots,a_{i+d-1})$ and $N-i$, we define
an integer $D_i$ and prove that
\[
 e_i=e_{i+1}=\cdots=e_{i+\ell-1}=0
 \quad\Longrightarrow\quad
 \ell\le D_i,\qquad 1\le\ell\le N-i.
\]

In the proofs of sufficiency from here through
Section~\ref{sec:fair} we assume $\Lambda>0$. As seen in
Section~\ref{sec:split}, every strict entropy inequality in those
proofs implies this condition. With
$\Lambda$ and $\ex$ as in \eqref{eq:Lambda}, we fix an integer $H\ge2$
so large that
\begin{equation}\label{eq:H}
                         (H-1)\Lambda>\chi .
\end{equation}
We work with one path at any threshold $1/2\le u\le3/5$ and any
real start $x$. For this arithmetic argument we suppress primes, so
$a_i=[\beta^i x]_u$, $z_i=\beta^i x-a_i$, and $J=\{0\le i<N:e_i\ne0\}$ for this $u$. We always compute $\A$ in \eqref{eq:pathcost} with $u=1/2$.

\subsection{Definition and properties of
\texorpdfstring{$D_i$}{D\_i}}

When $\beta=p/q$ in lowest terms, the next $D$ errors can vanish
only if $q^D$ divides $a_i$. Indeed, since $\gcd(p,q)=1$,
\[
 q^{(i)}_D=\frac{p^Da_i}{q^D}\in\Z
 \quad\Longleftrightarrow\quad q^D\mid a_i
 \quad\Longrightarrow\quad
 q^{(i)}_t=\frac{p^ta_i}{q^t}\in\Z\quad(0\le t\le D).
\]
If $e_i=0$, then $a_{i+1}=pa_i/q$,
so the number of further divisions allowed decreases by one.
We cap this number at $N-i$, which also covers $a_i=0$.

For $d>1$, we must check that
\[
 (q^{(i)}_D,\ldots,q^{(i)}_{D+d-1})\in\Z^d.
\]
The polynomial $P$ may also have roots $\alpha\ne\beta$ with $|\alpha|>1$. Setting $e_j=0$ for all $j\ge i$
amplifies the coordinate at each such root by \eqref{eq:pathupdate},
yet the actual coordinate stays bounded by \eqref{eq:coordbound}.
We use both restrictions as follows.

\begin{definition}\label{def:depth}
For the tuple $a_i,\ldots,a_{i+d-1}$, $0\le i\le N$, use the continuation
$q^{(i)}$ and coefficients $w_i$ from \eqref{eq:pathupdate}
and \eqref{eq:rootcoord}. Let $B$ and $\ex$ be given by
\eqref{eq:coordbound} and \eqref{eq:Lambda}. Let $D_i$ be the largest integer $0\le D\le N-i$ satisfying
\begin{align}
 q^{(i)}_t&\in\Z &&(0\le t\le D+d-1),\label{eq:integers}\\
 |\alpha|^D|w_i(\alpha)|&\le B &&(\alpha\in\ex).\label{eq:arch}
\end{align}
\end{definition}

Zero qualifies, and the second condition is vacuous if $\ex$ is empty.
Thus $D_i$ depends only on the current tuple and the number $N-i$
of remaining steps. No subsequent error enters its definition.

\begin{lemma}\label{lem:countdown}
Let $D_i$ be as in Definition~\ref{def:depth}. If
$0\le i<N$ and the error $e_i$ in \eqref{eq:patherror} vanishes,
then $D_i\ge1$ and $D_{i+1}=D_i-1$.
\end{lemma}
\begin{proof}
Since $e_i=0$, we have $a_{i+d}=q^{(i)}_d$. Hence
\[
 q^{(i+1)}_t=q^{(i)}_{t+1}\quad(t\ge0),\qquad
 w_{i+1}(\alpha)=\alpha w_i(\alpha)\quad(P(\alpha)=0).
\]
The next tuple is integral and satisfies the coordinate bounds,
so $D_i\ge1$. For $1\le D\le N-i$, the identities above show that
$D$ satisfies \eqref{eq:integers} and \eqref{eq:arch} at $i$
if and only if $D-1$ satisfies them at $i+1$.
Hence $D_{i+1}=D_i-1$.
\end{proof}

Since the initial tuple is integral, it suffices to check
\eqref{eq:integers} for the final tuple
$(q^{(i)}_D,\ldots,q^{(i)}_{D+d-1})$.
Indeed, put
\[
 F(Y)=\sum_{t=0}^{D+d-1}q^{(i)}_tY^t.
\]
By the recurrence, the coefficients of $Y^dP(1/Y)F(Y)$
of degrees $d,\ldots,D+d-1$ vanish.
The remaining coefficients are integers since
$q^{(i)}_a,q^{(i)}_{D+a}\in\Z$ for $0\le a<d$. Since $Y^dP(1/Y)$ is
primitive, Gauss's lemma gives $F\in\Z[Y]$.

\subsection{\texorpdfstring{$u_d$}{u\_d} and the field norm}\label{sub:fieldnorm}

If $\beta=p/q$ and $\gcd(p,q)=1$, then
$q^{(i)}_D=p^Da_i/q^D\in\Z$ implies $q^D\mid a_i$. Lemma~\ref{lem:local} gives a corresponding
lower bound for a field norm in terms of $u_d^D$ in arbitrary degree.

We write $K_\beta=\Q(\beta)$ and $\mathcal O$ for its ring of algebraic
integers. We denote the set of all places of $K_\beta$ by $M_{K_\beta}$.
We normalize $|\cdot|_\nu$ as in \cite[Section~2.2]{Bilu}. For $\nu\mid\infty$, choose an embedding
$\sigma_\nu:K_\beta\hookrightarrow\mathbb C$ representing $\nu$.
For $Z\in K_\beta$, set
\[
 |Z|_\nu=
 \begin{cases}
  |\sigma_\nu(Z)|^{1/d}, & \sigma_\nu(\beta)\in\R,\\
  |\sigma_\nu(Z)|^{2/d}, & \sigma_\nu(\beta)\notin\R.
 \end{cases}
\]
For a prime $p$ and $\nu\mid p$, put
$d_\nu=[K_{\beta,\nu}:\Q_p]$ and set $|p|_\nu=p^{-d_\nu/d}$. Thus
\[
 \prod_{\nu\in M_{K_\beta}}|Z|_\nu=1,\qquad
 \prod_{\nu\mid\infty}|Z|_\nu=|\Nm_{K_\beta/\Q} Z|^{1/d}
                        \qquad (0\ne Z\in K_\beta).
\]
Here $\Nm_{K_\beta/\Q} Z$ is the product over all $d$ embeddings
into $\mathbb C$. For $Z\in K_\beta$,
\[
 Z\in\mathcal O
 \quad\Longleftrightarrow\quad
 |Z|_\nu\le1\quad\text{for every }\nu\nmid\infty.
\]
Indeed, suppose $Z^n+\sum_{j=0}^{n-1}c_jZ^j=0$ with $c_j\in\Z$.
If $|Z|_\nu>1$ for some $\nu\nmid\infty$, then
\[
 |Z|_\nu^n\le\max_{0\le j<n}|c_jZ^j|_\nu
 \le |Z|_\nu^{n-1}<|Z|_\nu^n,
\]
a contradiction.
Conversely, if $|Z|_\nu\le1$ for all $\nu\nmid\infty$, then
\[
 |\tau(Z)|_p\le1
 \qquad(p\text{ prime},\ \tau:K_\beta\hookrightarrow\overline{\Q}_p).
\]
Hence each coefficient $c\in\Q$ of the monic minimal polynomial
of $Z$ satisfies $|c|_p\le1$ for every prime $p$, so $c\in\Z$.

\begin{lemma}\label{lem:local}
Let $\mathcal O$ be the ring of integers of $K_\beta=\Q(\beta)$.
As in Section~\ref{sub:split}, write
\[
 P(T)=\sum_{a=0}^d u_a T^a,\qquad u_d>0.
\]
\begin{enumerate}[label=\textup{(\roman*)}]
\item For every integer $d$-tuple the value
$U_i=U_i(\beta)$ in \eqref{eq:rootcoord} belongs to $\mathcal O$.
For a path we also have $\beta^tU_i\in\mathcal O$ for
$0\le t\le D_i$, where $D_i$ is given by Definition~\ref{def:depth}.
\item For $\mathcal F=\{\nu\in M_{K_\beta}:\nu\nmid\infty,\ |\beta|_\nu>1\}$,
\begin{equation}\label{eq:fp}
                 \prod_{\nu\in\mathcal F}|\beta|_\nu=u_d^{1/d}.
\end{equation}
\item If $0\ne Z\in\mathcal O$ and $\beta^sZ\in\mathcal O$
for an integer $s\ge0$, then $|\Nm_{K_\beta/\Q} Z|\ge u_d^s$.
\end{enumerate}
\end{lemma}
\begin{proof}
\textup{(i)} The two formulas
\[
 q_a(\beta)=\sum_{\ell=a+1}^du_\ell\beta^{\ell-a-1}
           =-\sum_{\ell=0}^au_\ell\beta^{\ell-a-1}
\]
follow by polynomial division and $P(\beta)=0$. If $\nu\nmid\infty$ and $|\beta|_\nu\le1$, use the first sum,
where $\ell-a-1\ge0$. If $\nu\nmid\infty$ and $|\beta|_\nu>1$, use the second sum,
where $\ell-a-1<0$. In each case $|q_a(\beta)|_\nu\le1$.
Thus the linear functional defining $U_i$ maps $\Z^d$ into
$\mathcal O$. For $0\le t\le D_i$, the tuple
$(q^{(i)}_t,\ldots,q^{(i)}_{t+d-1})$ belongs to $\Z^d$
by \eqref{eq:integers}. By \eqref{eq:pathupdate}, the value
of the functional on this tuple is $\beta^t U_i$.

\textup{(ii)} Fix a prime $p$. Let $L=\Q_p(\alpha:P(\alpha)=0)$
and extend $|\cdot|_p$ to $L$, with $|p|_p=p^{-1}$. The largest
coefficient modulus of $P$ is one by primitivity. This maximum is
multiplicative for polynomials. To see this, scale the two factors $F,G$ so that the largest
coefficient modulus of each is $1$. Their reductions modulo
$\mathfrak m_L=\{x\in L:|x|_p<1\}$ are nonzero, so
$\overline{FG}=\overline F\,\overline G\ne0$. Factoring $P$ into linear
factors now gives
\[
  1=|u_d|_p\prod_{\tau:K_\beta\hookrightarrow\overline{\Q}_p}
                         \max(1,|\tau(\beta)|_p).
\]
The factor of $P$ over $\Q_p$ defining the place $\nu$ is irreducible
of degree $d_\nu$ and has distinct roots. Thus $\nu$ occurs $d_\nu$
times in the product. Taking $d$th roots and multiplying over all
primes gives \eqref{eq:fp}.

\textup{(iii)} Since $Z,\beta^sZ\in\mathcal O$, for $\nu\nmid\infty$ we have
\[
 |Z|_\nu\le
 \begin{cases}
  |\beta|_\nu^{-s}, & \nu\in\mathcal F,\\
  1, & \nu\notin\mathcal F.
 \end{cases}
\]
Since $\prod_{\nu\in M_{K_\beta}}|Z|_\nu=1$,
\[
 |\Nm_{K_\beta/\Q} Z|^{1/d}
 =\prod_{\nu\nmid\infty}|Z|_\nu^{-1}
 \ge\prod_{\nu\in\mathcal F}|\beta|_\nu^s=u_d^{s/d}.
\]
\end{proof}

When $\ex$ is empty, the factor $u_d$ in Lemma~\ref{lem:local}
accounts for all of $\Lambda=\log u_d$.
In general, $\beta^D U_i\in\mathcal O$
does not imply $D\le D_i$. At $\beta=3/2$, $a_i=1$ and $D=1$, one has
$U_i=2$ and $\beta U_i=3$, but the next prediction is $3/2$.

\subsection{The differences
\texorpdfstring{$a_{i+t}-q^{(i)}_t$}{a\_(i+t) - q\_t(i)}}

The integers $a_{i+t}-q^{(i)}_t$, $0\le t<D_i+d$, satisfy
\[
 \sum_{a=0}^d u_a
 (a_{i+t+a}-q^{(i)}_{t+a})=e_{i+t}
 \qquad(0\le t<D_i).
\]
They approximate a
geometric progression whose initial value is bounded independently
of $x$. We need this value to be bounded away from zero for certain $i\in J$. In sums over $\alpha\ne\beta$, the index runs through
all roots of $P$ other than $\beta$. We choose $\eta_0>0$ so small that
\begin{equation}\label{eq:eta}
 \eta_0\left(d-1+\sum_{\alpha\ne\beta}|\alpha|^d\right)
                              \le \tfrac15(1-\beta^{-1}).
\end{equation}
Define
\begin{equation}\label{eq:Gsteps}
 \act=\{0\le i<N:|w_i(\alpha)|\le\eta_0
             \text{ for every root }\alpha\ne\beta\text{ of }P\}.
\end{equation}
The current tuple determines whether $i\in\act$ before we know $e_i$.

\begin{lemma}\label{lem:translate}
For $0\le i<N$ take $D_i,q^{(i)},B$ as in Definition~\ref{def:depth}
and $A_i^\circ=\beta^ix-w_i(\beta)$. The integers
$a_{i+t}-q^{(i)}_t$, $0\le t\le D_i+d-1$,
have errors $e_{i+t}$ for $0\le t<D_i$ and satisfy
\begin{equation}\label{eq:trans}
 |a_{i+t}-q^{(i)}_t-A_i^\circ\beta^t|\le M_*,
 \qquad M_*:=1+B\sum_{\alpha\ne\beta}\max(1,|\alpha|^{d-1}).
\end{equation}
If $i\in\act$ as in \eqref{eq:Gsteps}, $e_i\ne0$ and $D_i\ge1$, then
\[
                    c_\beta:=1/(5\beta^d)<|A_i^\circ|\le B .
\]
\end{lemma}
\begin{proof}
We have $q^{(i)}_t\in\Z$ for $0\le t<D_i+d$
and $\sum_{a=0}^d u_a q^{(i)}_{t+a}=0$
for $0\le t<D_i$. By linearity, the sequence $a_{i+t}-q^{(i)}_t$
therefore has the original errors $e_{i+t}$.
By \eqref{eq:pathupdate},
\[
 a_{i+t}-q^{(i)}_t-A_i^\circ\beta^t
   =-z_{i+t}-\sum_{\alpha\ne\beta}w_i(\alpha)\alpha^t.
\]
For $|\alpha|\le1$, \eqref{eq:coordbound} gives
\[
 |w_i(\alpha)\alpha^t|
 \le |w_i(\alpha)|
 =|\xi_i(\alpha)|
 \le B
 \qquad(t\ge0).
\]
For $\alpha\in\ex$, \eqref{eq:arch} gives
\[
 |w_i(\alpha)\alpha^t|
 \le B|\alpha|^{t-D_i}\le B|\alpha|^{d-1}
 \qquad(0\le t\le D_i+d-1).
\]

If $D_i\ge1$, then $q^{(i)}_d\in\Z$. Set
\begin{equation}\label{eq:forecastresidual}
 R_i:=\beta^{i+d}x-q^{(i)}_d
     =e_i/u_d+z_{i+d}
     =\beta^d A_i^\circ-\sum_{\alpha\ne\beta} w_i(\alpha)\alpha^d .
\end{equation}
Since $e_i\ne0$, we have $a_{i+d}\ne q^{(i)}_d$, so
$R_i\notin[u-1,u)$ and $|R_i|\ge2/5$. By $i\in\act$ and
\eqref{eq:eta} the final sum has modulus less than $1/5$.
This gives the lower bound. The upper bound is \eqref{eq:coordbound}.
\end{proof}

\subsection{Errors on a distant interval}

We next prove that a geometric progression with a multiplier in a
fixed compact range away from zero must accumulate many errors on a
distant interval. The initial multiplier is allowed to change with
the interval. This uniformity will let us apply the result both to
\eqref{eq:trans} and to differences of ordinary paths.

Compare the proof of Proposition~2.1 in \cite{KKEntropy},
where a bound on the sum of squared distances to the nearest
integer yields a recurrence with few exceptions. Here we count
the exceptions directly for any integer approximations with
a fixed error bound.

\begin{theorem}\label{thm:annulus}
Suppose $\Lambda>0$ in \eqref{eq:Lambda}, and fix $H$ satisfying
\eqref{eq:H}. Let $P(Y)=\sum_{a=0}^d u_aY^a$ be as in Section~\ref{sub:split}. For $0<c<C$, $0\le M_0<\infty$
and a positive integer $A$ there is
an integer $m_{\rm ann}(c,C,M_0,A)$ with the following property.
For every integer $m$ at least this large, if $c\le |y|\le C$ for
a real $y$ and integers $a_j$ satisfy
\[
             |a_j-y\beta^j|\le M_0\qquad(m\le j\le Hm+d-1),
\]
then
\[
 \#\bigg\{j\in\Z:m\le j<Hm,\ \sum_{a=0}^d u_a a_{j+a}\ne0\bigg\}\ge A .
\]
\end{theorem}

Let $K$ be a number field and $S$ a finite set of places of $K$
with $\nu\in S$ for every $\nu\mid\infty$.
Suppose $x_1,\ldots,x_r\in K^\times$ satisfy
\[
 |x_i|_\nu=1\quad(1\le i\le r,\ \nu\notin S),\qquad
 \sum_{i\in I}x_i\ne0\quad(\varnothing\ne I\subseteq\{1,\ldots,r\}).
\]
For estimates on $\sum_{i=1}^r x_i$, see Evertse
\cite[Theorem~2]{Evertse} and Bugeaud and Evertse
\cite[Proposition~2.1]{BE}.
Here the exponents depend on the indices $j$ with $e_j\ne0$.

We recall the form of Schlickewei's Subspace Theorem we need
\cite[Theorem~2.5]{Bilu}. Let $\mathcal S\subseteq M_{K_\beta}$ be finite, with
$\nu\in\mathcal S$ for every $\nu\mid\infty$.
We use $|\cdot|_\nu$ as in Section~\ref{sub:fieldnorm}.
We take an integer $n\ge2$. At each $\nu\in\mathcal S$ fix $n$
linearly independent linear forms
$L_{j,\nu}$ in $n$ variables over $K_\beta$. For a vector
$\mathbf x=(x_1,\ldots,x_n)$ we put
\[
 \operatorname{ht}(\mathbf x)=\prod_{\nu\in M_{K_\beta}}
                              \max_{1\le j\le n}|x_j|_\nu .
\]
For any $\varepsilon>0$, the nonzero vectors $\mathbf x\in K_\beta^n$
satisfying
\[
 |x_j|_\nu\le1\qquad(1\le j\le n,\ \nu\notin\mathcal S)
\]
and
\begin{equation}\label{eq:subspace}
 \prod_{\nu\in\mathcal S}\prod_{j=1}^n |L_{j,\nu}(\mathbf x)|_\nu
                       \le\operatorname{ht}(\mathbf x)^{-\varepsilon}
\end{equation}
lie in a finite union $\bigcup_{k=1}^m V_k$, where each $V_k$
is a subspace of $K_\beta^n$ over $K_\beta$ with $\dim_{K_\beta}V_k<n$.

\begin{proof}[Proof of Theorem~\ref{thm:annulus}]
Suppose the assertion fails along a sequence $m\to\infty$.
Then $e_j\ne0$ for fewer than $A$ indices $j\in[m,Hm)$.
We first express their contribution as a sum of separated powers of
$\beta$. If this sum has no terms, the norm bound suffices. Otherwise
we apply the Subspace Theorem.

\stage{Step 1. Grouping the indices with $e_j\ne0$}
We put $l=(H-1)m$. We apply the linear functionals $U_j(\alpha)$ from
\eqref{eq:rootcoord} to the given integer tuples. At both endpoints
$j=m,Hm$,
\[
 U_j=P'(\beta)y\beta^j+O(1),\qquad U_j(\alpha)=O(1)\quad(\alpha\ne\beta).
\]
Indeed each functional applied to the exact progression vanishes
except at $\beta$, and the perturbation is bounded by a constant
times $M_0$. In particular $|U_m|\asymp\beta^m$ uniformly in $y$.
The errors have modulus at most $EM_0$ by $P(\beta)=0$, and the
update in \eqref{eq:pathupdate} gives
\begin{equation}\label{eq:annsum}
 U_m+\sum_{t=0}^{l-1}e_{m+t}\beta^{-t-1}=\beta^{-l}U_{Hm}.
\end{equation}

For each $m$, write
\[
 \{m\le j<Hm:e_j\ne0\}=\{j_1<\cdots<j_s\}.
\]
Since $s<A$ and
\[
 e_{j_a}\in\Z,\qquad 0<|e_{j_a}|\le EM_0
 \qquad(1\le a\le s),
\]
we may pass to a subsequence on which $s$ and
$(e_{j_1},\ldots,e_{j_s})$ are independent of $m$.
Choose $m_1<m_2<\cdots$ from these values of $m$
so that for each $1\le a<s$,
\[
 j_{a+1}(m_n)-j_a(m_n)
\]
is constant in $n$ or tends to infinity as $n\to\infty$. We group successive terms separated by
constant differences and factor out the first power in each group.
The coefficients left over are fixed elements of $K_\beta$.
If a coefficient vanishes in $K_\beta$, the corresponding group
contributes zero at every place. We omit these groups and write
the error sum in \eqref{eq:annsum} as
\[
          \sum_{j=1}^q c_j\beta^{-r_j},\qquad
          1\le r_1<\cdots<r_q\le l,
\]
where the $c_j$ are fixed and nonzero, and
$r_{j+1}-r_j\to\infty$ for $1\le j<q$.
The sum may be empty.

\stage{Step 2. The case $q=0$}
In this case $\beta^lU_m=U_{Hm}$. Both elements $U_m,U_{Hm}$
are integral by Lemma~\ref{lem:local}, and $U_m\ne0$ for large $m$.
At each $\alpha\in\ex$ the equality gives
$|U_m(\alpha)|\ll|\alpha|^{-l}$. The other images besides $\beta$
are bounded. Hence
\[
 u_d^l\le|\Nm_{K_\beta/\Q}U_m|
            \ll\beta^m\prod_{\alpha\in\ex}|\alpha|^{-l},
\]
or $1\ll\exp(m\chi-l\Lambda)$, contrary to \eqref{eq:H}.

\stage{Step 3. The linear forms for $q>0$}
Set
\[
 \mathcal S=\{\nu\in M_{K_\beta}:\nu\mid\infty
                  \text{ or }|\beta|_\nu\ne1\}.
\]
For a prime $p$ and $\nu\mid p$, the equations for $\beta$ and
$\beta^{-1}$ give
\[
 |\beta|_\nu\ne1\quad\Longrightarrow\quad p\mid u_0u_d.
\]
Hence $\mathcal S$ is finite. Set
\[
 \mathbf x=(x_0,\ldots,x_q)=(U_m,\beta^{-r_1},\ldots,\beta^{-r_q}).
\]
For every $\nu\notin\mathcal S$,
\[
 |x_0|_\nu=|U_m|_\nu\le1,\qquad
 |x_j|_\nu=|\beta|_\nu^{-r_j}=1\quad(1\le j\le q).
\]
Number the coordinates from zero.
For each $\nu\in\mathcal S$, start with $L_{j,\nu}(X)=X_j$
for $0\le j\le q$. If $\nu\in\mathcal F$ or if $\nu\mid\infty$ and $\sigma_\nu(\beta)\in\ex$,
replace $L_{0,\nu}(X)$ by
\[
                      X_0+\sum_{j=1}^q c_j X_j .
\]
All systems are fixed with determinant one. The complex conjugate
embeddings of a pair use the same system at their common place.

For $1\le j\le q$, we have $|x_j|_\nu=1$ for $\nu\notin\mathcal S$, so
\[
 \prod_{\nu\in\mathcal S}|x_j|_\nu
 =\prod_{\nu\in M_{K_\beta}}|x_j|_\nu=1.
\]
At a changed place the
first form evaluates to $\beta^{-l}U_{Hm}$ by \eqref{eq:annsum}.
By Lemma~\ref{lem:local}(i), $U_{Hm}\in\mathcal O$, so
$|U_{Hm}|_\nu\le1$ for $\nu\in\mathcal F$.
For $\alpha\in\ex$, Step~1 gives $U_{Hm}(\alpha)=O(1)$. At unchanged places $U_m$ is bounded except at
the real embedding $\beta$. Thus \eqref{eq:fp} and the powers $1/d$
and $2/d$ at infinity give
\[
 \prod_{\nu\in\mathcal S}\prod_{j=0}^q |L_{j,\nu}(\mathbf x)|_\nu
 \ll\left(\beta^m u_d^{-l}\prod_{\alpha\in\ex}|\alpha|^{-l}\right)^{1/d}
 =\exp\big((m\chi-l\Lambda)/d\big).
\]
Also $\operatorname{ht}(\mathbf x)\le\exp(C_1m)$ for a fixed $C_1>0$.
Outside $\mathcal S$ the local maxima equal one. For $\nu\in\mathcal S$, use $r_j\le l$.
If $\nu\nmid\infty$, then $|U_m|_\nu\le1$.
If $\nu\mid\infty$, use the bounds in Step~1.

\stage{Step 4. Excluding a linear relation}
We choose $0<\varepsilon<((H-1)\Lambda-\chi)/(dC_1)$.
Then \eqref{eq:subspace} holds for all large $m$. By the Subspace
Theorem a subsequence lies in one proper subspace. On this subsequence,
\[
 b_0U_m+\sum_{j=1}^q b_j\beta^{-r_j}=0,\qquad
 (b_0,\ldots,b_q)\in K_\beta^{q+1}\setminus\{0\},
\]
with fixed coefficients. At the embedding $\beta$, we have
$|U_m|\asymp\beta^m$ and $\beta^{-r_j}\le1$. Hence $b_0=0$.
Let $j_0$ be the least index with $b_{j_0}\ne0$. Then
\[
  b_{j_0}=-\sum_{j=j_0+1}^q b_j\beta^{-(r_j-r_{j_0})}\longrightarrow0 ,
\]
since $r_j-r_{j_0}\to\infty$ for every $j>j_0$.
\end{proof}

\section{The set
\texorpdfstring{$J=\{0\le j<N:e_j\ne0\}$}{J}
and its size}
\label{sec:list}

With $a_j=\lfloor\beta^jx+1/2\rfloor$, $\A([0,N),x)=k$ implies $\lvert J\rvert\le k$. Listing the elements of $J$ separately may require $k\log N$ units of information.
Section~\ref{sec:depth} gives us a way to avoid this dependence on $N$.
We number certain steps using only the preceding errors and the initial
tuple. For each $i\in J$ without a rank, we give $D_i$.
We bound the information needed to specify all these values of $D_i$.

\subsection{Numbering the steps}\label{sub:ranks}

We keep the conventions of Section~\ref{sec:depth}, including the
choice of $H$. For an integer $R\ge1$, let $I_R$ be the set of indices
$0\le i<N$ such that
\begin{equation}\label{eq:rankrule}
 D_i\le R\quad\text{or}\quad i\notin\act .
\end{equation}
The rank of $i\in I_R$ is $1+\#\{j\in I_R:j<i\}$.
Every $i\notin\act$ receives a rank, even if $D_i>R$.
We decide whether to assign a rank before seeing $e_i$, using the
initial $d$ labels and all errors strictly before $i$.

\begin{lemma}\label{lem:rank}
Suppose $\A([0,N),x)\le k$ in \eqref{eq:pathcost}. For the path
starting at either $x$ or $-x$ with threshold $u\in[1/2,3/5]$,
assign ranks by \eqref{eq:rankrule} with an integer $R\ge1$.
Then
\[
 |J|\le B_{\rm rank}(k+1),\qquad
 |I_R|\le B_{\rm rank}(R+1)(k+1).
\]
The integer $B_{\rm rank}$
depends only on $\beta$.
\end{lemma}
\begin{proof}
We use primes for the chosen path as in Section~\ref{sec:paths}.
By integrality and \eqref{eq:coordbound}, respectively,
\[
 e'_i\ne0\ \Longrightarrow\ \max_{0\le a\le d}|z'_{i+a}|\ge1/E,
 \qquad
 i\notin\act\ \Longrightarrow\ \max_{0\le a<d}|z'_{i+a}|>\eta_0/B.
\]
Each site occurs at most $d+1$ times. By \eqref{eq:shifts} and
\eqref{eq:summable},
\[
 |J|+\#\{0\le i<N:i\notin\act\}
 \le C\sum_{j=0}^{N+d-1}|z'_j|^2\le C'(k+1).
\]

Write
\[
 \{t_0<t_1<\cdots<t_s\}
 =\{0,N\}\cup\{i+1:i\in J\}.
\]
Then $t_0=0$, $t_s=N$ and $s\le |J|+1$.
For $1\le r\le s$, we have
\[
 e'_i=0\qquad(t_{r-1}\le i<t_r-1).
\]
By Lemma~\ref{lem:countdown},
\[
 D_i=D_{t_{r-1}}-(i-t_{r-1})
 \qquad(t_{r-1}\le i<t_r).
\]
Hence
\[
 \#\{t_{r-1}\le i<t_r:D_i\le R\}\le R+1.
\]
Summing over $r$ gives
\[
 \#\{0\le i<N:D_i\le R\}
 \le s(R+1)\le(|J|+1)(R+1).
\]
By \eqref{eq:rankrule},
\begin{align*}
 &\#\{0\le i<N:D_i\le R\text{ or }i\notin\act\}\\
 &\qquad\le (|J|+1)(R+1)
       +\#\{0\le i<N:i\notin\act\}\\
 &\qquad\le B_{\rm rank}(R+1)(k+1).
\end{align*}

\end{proof}

\subsection{Separation of indices \texorpdfstring{$i\in J$ with large $D_i$}{i in J with large Di}}

We again suppress primes and work with the chosen path alone.
We first give a lower bound for $|J\cap[i+m,i+Hm)|$
when $i\in\act\cap J$ and $D_i\ge Hm$.
We then give a lower bound for $|i-j|$
when $i,j\in\act\cap J$, $i\ne j$ and
$\min(D_i,D_j)\ge r$.

Indeed, for an integer $A\ge1$, take
$m_0(A)=m_{\rm ann}(c_\beta,B+1,M_*,A)$ from
Theorem~\ref{thm:annulus}. For every integer $m\ge m_0(A)$,
\begin{equation}\label{eq:later}
 i\in\act\cap J,\quad Hm\le D_i
 \quad\Longrightarrow\quad |J\cap[i+m,i+Hm)|\ge A .
\end{equation}
We apply the theorem to the integers $a_{i+t}-q_t^{(i)}$
in Lemma~\ref{lem:translate}
with multiplier $A_i^\circ$. They are available through $Hm+d-1$
after step $i$ and have the original errors. The count on the right includes indices in $J\setminus\act$.

\begin{lemma}\label{lem:pack}
Let $H$ satisfy \eqref{eq:H}, let $J=\{0\le i<N:e_i\ne0\}$,
and take $\act$ and $D_i$ from \eqref{eq:Gsteps} and
Definition~\ref{def:depth}. For every sufficiently large integer $r$,
an interval of length
$r/(2H)$ contains at most one $i\in\act\cap J$ with $D_i\ge r$.
\end{lemma}
\begin{proof}
Suppose $i<j$ are two such steps and put $h=j-i$. We consider the
difference between the actual and predicted values of the functional
$U$ at $j$,
\[
 V=U_j-\beta^h U_i=\sum_{a=0}^{h-1} e_{i+a}\beta^{h-1-a}.
\]
Both $V$ and $\beta^{r-h}V=\beta^{r-h}U_j-\beta^r U_i$ belong to
$\mathcal O$ by Lemma~\ref{lem:local}, since $h\le r/(2H)$ and $\min(D_i,D_j)\ge r$.

\lead{Case 1. $V\ne0$.}
At the embedding $\beta$ we have
$|V|=|P'(\beta)|\,|\beta^h A_i^\circ-A_j^\circ|\ll\beta^h$.
For $|\alpha|\le1$, \eqref{eq:rootcoord} and
\eqref{eq:coordbound} give
\[
 |U_j(\alpha)-\alpha^h U_i(\alpha)|
 \le B(1+|\alpha|^h)|P'(\alpha)|
 \le 2B|P'(\alpha)|.
\]
For $\alpha\in\ex$, applying \eqref{eq:arch}
at $i$ and $j$ gives
\[
 |U_j(\alpha)-\alpha^h U_i(\alpha)|
 \le 2B|P'(\alpha)|\,|\alpha|^{h-r}.
\]
Lemma~\ref{lem:local}\textup{(iii)} gives
\[
 u_d^{r-h}\le|\Nm_{K_\beta/\Q}(V)|
                 \ll\beta^h\prod_{\alpha\in\ex}|\alpha|^{h-r}.
\]
Consequently
\[
 1\ll\exp\{h(\chi+\Lambda)-r\Lambda\}\le\exp(-r\Lambda/2)
\]
by \eqref{eq:H} and $h\le r/(2H)$. This fails for large $r$.

\lead{Case 2. $V=0$.}
The polynomial $\sum_{a=0}^{h-1}e_{i+a}Y^{h-1-a}$ has degree $h-1$
because $e_i\ne0$. Minimality of $P$ implies $h\ge d+1$. Also
$A_j^\circ=\beta^h A_i^\circ$. We set $a=\beta^{d-h}\le1/\beta$.
Since $A_j^\circ=z_j+\sum_{\alpha\ne\beta}w_j(\alpha)$, \eqref{eq:forecastresidual} gives
\[
 R_i=a z_j+a\sum_{\alpha\ne\beta}w_j(\alpha)
                 -\sum_{\alpha\ne\beta}w_i(\alpha)\alpha^d .
\]
Since $i,j\in\act$, \eqref{eq:eta} shows that the difference
from $a z_j$ is at most $(1-\beta^{-1})/5$ in modulus.
But $z_j\in[u-1,u)$, so $a z_j$ lies inside this cell at distance
at least $(2/5)(1-\beta^{-1})$ from each endpoint. Therefore $R_i$
is in the interior, contradicting $e_i\ne0$.
\end{proof}

\subsection{A bound for
\texorpdfstring{$\sum_{i\in\act\cap J,\,D_i>R}\log(2+D_i)$}
{a sum of logarithms}}

We can write $D_i$ using $O(\log(2+D_i))$ digits.
We claim that
\begin{equation}\label{eq:tail}
 T_R:=\sup_{\substack{N\ge1,\ x\in\R\\1/2\le u\le3/5}}
 \frac{\displaystyle\sum_{\substack{i\in\act\cap J\\D_i>R}}\log(2+D_i)}
      {1+|J|}\ \longrightarrow\ 0\qquad(R\to\infty).
\end{equation}
Fix an integer $A\ge1$.
At each scale $r$, we use the following sums to count
the indices $i\in\act\cap J$ with $D_i\ge r$.

We regard  $J$ as a finite subset of $\Z$. At an integer scale $r\ge1$ we put
\[
 f_r(a)=\min(A,|J\cap[a,a+r)|),\qquad
 L_r=\frac1r\sum_{a\in\Z} f_r(a)\le |J|.
\]
Each $i\in J$ belongs to $r$ windows. Joining two adjacent windows
gives
\[
  2r(L_r-L_{2r})=\sum_{a\in\Z}
  \big(f_r(a-r)+f_r(a)-f_{2r}(a-r)\big).
\]
Each summand is nonnegative and equals $A$ whenever both halves have
at least $A$ elements of $J$.

We increase $m_0(A)$ so that Lemma~\ref{lem:pack} applies for
$r=2H^2m$ whenever $m\ge m_0(A)$. For each $i\in\act\cap J$
with $D_i\ge r$, we consider all $Hm$ integer cuts
$i+Hm\le a<i+2Hm$. Applying \eqref{eq:later} at scales $m$ and $2Hm$, we find
that each of the intervals $[i+m,i+Hm)$ and $[i+2Hm,i+2H^2m)$
contains at least $A$ elements of $J$. The first lies in $[a-r,a)$
and the second in $[a,a+r)$.
For fixed $a$ all the possible indices $i$ lie in $(a-2Hm,a-Hm]$,
of length $r/(2H)$. By separation the cut is counted at most once.
It follows that
\[
 |\{i\in\act\cap J:D_i\ge r\}|
               \le\frac{4H}{A}(L_r-L_{2r}).
\]
We take $r_0=2H^2m_0(A)\ge2$ and sum over $r=2^j r_0$, $j\ge0$.
The right side telescopes to at most $4H|J|/A$. An index
$i\in\act\cap J$ with $D_i\ge r_0^2$ contributes at least
\[
       \frac{\log(D_i/r_0)}{\log2}\ge
       \frac{\log(2+D_i)}{4\log2}
\]
to the sum of the counts. Therefore $T_R\le16H\log 2/A$ for every
$R\ge r_0^2$. Taking $A$ large first proves \eqref{eq:tail}.
In particular, we can choose $R$ before choosing $u$ or the path.

\subsection{Reconstruction from ranks and the values of
\texorpdfstring{$D_i$}{D\_i}}

The rank in \eqref{eq:rankrule} counts selected steps,
including those with $e_i=0$. Write
\[
 J=\{0\le i<N:e_i\ne0\}
  =\{j_1<\cdots<j_{|J|}\}.
\]
Choose $M\ge|J|$ and
\phantomsection\label{idx:list}let $\mathcal U_R$ be the list with entries
\[
 \mathcal U_R(a)=
 \begin{cases}
  (D_{j_a},e_{j_a}), &1\le a\le |J|\text{ and }j_a\text{ has no rank},\\
  \text{blank}, &1\le a\le |J|\text{ and }j_a\text{ has a rank},\\
  \text{blank}, & |J|<a\le M .
 \end{cases}
\]
We record $(e_i)_{i\in I_R}$ separately, in increasing order of $i$.
If $e_i=0$, we still record $0$.

For example, take $\beta=3/2$, $x=192/25$, $N=4$, $R=1$, $u=1/2$ and $\epsilon=1$. Here $\act=\{0,1,2,3\}$. The labels are
$8,12,17,26,39$. Here a dash means that the corresponding counter
does not advance.
\[
\begin{array}{c|rrrr}
 i&0&1&2&3\\ \hline
 D_i &3&2&0&1\\
 e_i &0&-2&1&0\\
 \text{rank}&-&-&1&2\\
 a\ \text{such that }j_a=i&-&1&2&-
\end{array}
\]
The first entry of $\mathcal U_R$ is $(2,-2)$ and the second
is blank. Since $2<D_0=3$, we set $e_0=0$
and keep $(2,-2)$ for the next step.
At $i=1$, we have $D_1=2$, so $(2,-2)$ gives $e_1=-2$. Here $I_R=\{2,3\}$ and $(e_2,e_3)=(1,0)$.

\begin{lemma}\label{lem:list}
For each $i\in J$, in increasing order, put $(D_i,e_i)$
in $\mathcal U_R$ if $D_i>R$ and $i\in\act$, and leave
a blank otherwise.
Pad the list to length $M\ge|J|$.
Let $T_R$ be as in \eqref{eq:tail}. We set $E=\sum_{a=0}^d|u_a|$ and put
\begin{equation}\label{eq:list}
        \sigma_R=2T_R+\log\big(1+2E/(R+2)\big)\longrightarrow0 .
\end{equation}
For every sufficiently large integer $R$ the following hold.
\begin{enumerate}[label=\textup{(\roman*)}]
\item There are at most $\exp(\sigma_R(M+1))$ possible lists of length
$M$, jointly over all $x\in\R$, $N\ge1$ and $u\in[1/2,3/5]$.
\item Given $N$, the first $d$ labels and $e_0,\ldots,e_{i-1}$
determine whether $i\in I_R$. If $i\notin I_R$, these data
and $\mathcal U_R$ determine $e_i$.
\item Let $k\ge0$ be an integer and suppose
$\A([0,N),x)\le k$.
For $u\in[1/2,3/5]$ and $\epsilon\in\{-1,1\}$,
Lemma~\ref{lem:rank} allows us to take
$M=B_{\rm rank}(k+1)$.
There are at most $\exp(C\sigma_R(k+1))$ possible lists. Every row
whose columns have cost at most $k$ contains at most $\exp(C(k+1))$ columns.
\end{enumerate}
\end{lemma}
\begin{proof}
\textup{(i)} We give a blank weight one and $(D,e)$ weight $(2+D)^{-2}$. The sum
of the weights per slot is at most
\[
   1+2E\sum_{D=R+1}^{\infty}(2+D)^{-2}\le 1+2E/(R+2).
\]
Let $w(z)$ be the weight of an entry $z$.
By \eqref{eq:tail}, each possible list satisfies
\[
 \prod_{a=1}^M w(\mathcal U_R(a))
 =\prod_{\substack{i\in\act\cap J\\D_i>R}}(2+D_i)^{-2}
 \ge e^{-2T_R(M+1)}.
\]
Let $n_M$ be the number of possible lists. Then
\[
 n_M e^{-2T_R(M+1)}
 \le \sum_{\mathcal U_R}\prod_{a=1}^M w(\mathcal U_R(a))
 \le \left(1+\frac{2E}{R+2}\right)^M.
\]
Thus $n_M\le e^{\sigma_R(M+1)}$ by \eqref{eq:list}.

\textup{(ii)} We use \eqref{eq:recoverlabel} to find the tuple at the current step.
It determines $D_i$ and whether $i\in\act$. If $i\in I_R$, set $r=1+\#\{j\in I_R:j<i\}$ and take $e_i$
to be the $r$th entry of $(e_j)_{j\in I_R}$, even if it is zero.
If $i\notin I_R$, put $a=1+|J\cap[0,i)|$. We treat $\mathcal U_R(a)$
as blank if $a>M$. Then
\[
 e_i=\begin{cases}
 e,&\mathcal U_R(a)=(D_i,e),\\
 0,&\text{otherwise}.
 \end{cases}
\]
Indeed, if $e_i\ne0$, then $\mathcal U_R(a)=(D_i,e_i)$.
If $e_i=0$ and $J\cap[i,N)\ne\varnothing$, let
$j=\min(J\cap[i,N))$. Then $j>i$ and all errors on $[i,j)$
vanish. By Lemma~\ref{lem:countdown}, $D_j=D_i-(j-i)<D_i$,
so the slot is either blank or contains $(D_j,e_j)$ with $D_j\ne D_i$.
If $J\cap[i,N)=\varnothing$, then $a=|J|+1$.
The slot is blank by padding if $a\le M$ and is treated
as blank by convention if $a>M$.

Whether or not $i$ has a rank, with $a=1+|J\cap[0,i)|$ we have
\[
 1+|J\cap[0,i+1)|=
 \begin{cases}
 a+1,& e_i\ne0,\\
 a,& e_i=0.
 \end{cases}
\]
If we reconstruct the path on successive
intervals, both counts continue across each cut. The upper bound
in Definition~\ref{def:depth} remains $N-i$.

\textup{(iii)} By Lemma~\ref{lem:rank}, we may take
$M=B_{\rm rank}(k+1)$ for
\[
 a'_j=[\epsilon\beta^j x]_u,\qquad
 \epsilon\in\{-1,1\},\quad 1/2\le u\le3/5.
\]
To bound the size of a row, take $u=1/2$ and $\epsilon=1$.
Fix a sufficiently large $R$. Given $a_0$ there are boundedly many initial
tuples. The sequence $(e_i)_{i\in I_R}$ has at most
$B_{\rm rank}(R+1)(k+1)$ entries. Each lies in $[-E,E]\cap\Z$,
a set of size $Q$. We may append zeros to reach this length. Together with the list this gives at most
$\exp(C(k+1))$ choices. The reconstruction determines the terminal,
and the terminals in one row are distinct.
\end{proof}

\subsection{Conditional entropy at steps with
\texorpdfstring{$i\in\act$ and $D_i>R$}{i in G and Di > R}}

Fix $u\in[1/2,3/5]$ and let $(X,\epsilon)$ be a finitely
supported random variable with values in $\R\times\{-1,1\}$.
As in Section~\ref{sec:paths}, put
\[
 a'_j=[\epsilon\beta^jX]_u,\qquad
 z'_j=\epsilon\beta^jX-a'_j,\qquad
 e'_i=\sum_{a=0}^d u_a a'_{i+a}.
\]
Let
\begin{equation}\label{eq:pastentropy}
 \Pi_i=(\epsilon,a'_0,\ldots,a'_{d-1},e'_0,\ldots,e'_{i-1}),
 \qquad
 H'=\HH\big((e'_i)_{0\le i<N}\mid\Pi_0\big).
\end{equation}

\begin{lemma}\label{lem:listentropy}
For a finitely supported pair $(X,\epsilon)\in\R\times\{-1,1\}$,
take $u\in[1/2,3/5]$ and let $\Pi_i,H'$ be defined by
\eqref{eq:pastentropy}. For each $\pi$ with $\Prob(\Pi_i=\pi)>0$, let
\[
 \mathfrak h_i(\pi)=\HH(e'_i\mid\Pi_i=\pi).
\]
If $\A([0,N),X)\le k$ almost surely, then for all sufficiently large
integers $R$, with $\sigma_R$ from \eqref{eq:list},
\begin{equation}\label{eq:predict}
 \sum_{i=0}^{N-1}\E\!\left[\ind_{\{i\notin I_R\}}\mathfrak h_i(\Pi_i)\right]
       \le C\sigma_R(k+1),\qquad H'\le C(k+1).
\end{equation}
Ranks are assigned by \eqref{eq:rankrule} to the path starting at
$\epsilon X$ with threshold $u$. The constants do not depend on $R,u,N$ or on the distribution
of $(X,\epsilon)$.
\end{lemma}
\begin{proof}
We use the list of Lemma~\ref{lem:list} with the common length supplied
by $\lceil k\rceil$. Its entropy is at most $C\sigma_R(k+1)$.
For fixed $\Pi_i=\pi$, conditioning further on $\mathcal U_R$
decreases the entropy of $e'_i$ by a nonnegative amount, namely
\[
 \mathfrak h_i(\pi)-\HH(e'_i\mid\mathcal U_R,\Pi_i=\pi).
\]
If $\Pi_i=\pi$ implies $i\notin I_R$, the second term is zero.
Averaging over $\Pi_i$ and summing over $i$ gives
\[
 H'-\HH\big((e'_i)_{0\le i<N}\mid\Pi_0,\mathcal U_R\big)
             \le \HH(\mathcal U_R)
\]
by the chain rule. This proves the first estimate. For the second, fix $R$ large enough that $\sigma_R\le1$.
For $i\in I_R$ we have $\mathfrak h_i(\Pi_i)\le\log Q$.
Lemma~\ref{lem:rank} gives $|I_R|\le B_{\rm rank}(R+1)(k+1)$. Since $H'$ itself is
independent of the cutoff, this proves the uniform bound.
\end{proof}

\subsection{Rounded sequences with fixed
\texorpdfstring{$a_t$}{a\_t}}

For $i\in\act$ with $D_i>R$, the error $e'_i$ is determined
by $\Pi_i$ and $\mathcal U_R$. For fixed $a_t=\lfloor\beta^t x+1/2\rfloor$, we bound the number
of distinct sequences $(a'_l,\ldots,a'_{t+d-1})$.

\begin{lemma}\label{lem:terminal}
Let $d$ be the degree of the minimal polynomial of $\beta$.
Fix integers $0\le l<t\le N$ and $a_t\in\Z$.
Let $\epsilon\in\{-1,1\}$, $u\in[1/2,3/5]$ and $q\ge0$.

For each $x\in\R$ satisfying
\[
 \lfloor\beta^t x+1/2\rfloor=a_t,\qquad
 \A([l,t),x)\le q,
\]
where $\A$ is defined by \eqref{eq:pathcost}, put
\[
 a'_j=[\epsilon\beta^j x]_u
 =\lfloor\epsilon\beta^j x+1-u\rfloor
 \qquad(l\le j<t+d).
\]
Then the number of distinct integer sequences
\[
 (a'_l,\ldots,a'_{t+d-1})
\]
is at most $C_\beta(q+1)$.

This includes the case $\epsilon=1$ and $u=1/2$. No restriction is imposed on
$a_l=\lfloor\beta^l x+1/2\rfloor$.
\end{lemma}

\begin{proof}
Write
\[
 \beta^t x=a_t+z,\qquad -\frac12\le z<\frac12.
\]
Then
\[
 a'_j=[\epsilon\beta^{j-t}(a_t+z)]_u
 \qquad(l\le j<t+d).
\]
For each $j$, the integer $a'_j$ is a monotone function
of $z$. It changes at most once for $j\le t$ and at most
$\lceil\beta^{j-t}\rceil$ times for $t<j<t+d$.

Choose a positive integer $b_0$ such that
$\beta^{-b_0}<1/5$.
If no $x$ satisfies the hypotheses, there is nothing to prove.
Otherwise, fix one such $x_0$ and put
\[
 z_j^{(0)}=\beta^j x_0-\lfloor\beta^j x_0+1/2\rfloor.
\]
For every $x$ satisfying the hypotheses and every
$l\le j\le t-b_0$, we have
\[
 |\epsilon\beta^j x-\epsilon\beta^j x_0|
 =\beta^{j-t}|\beta^t x-\beta^t x_0|
 <\beta^{-b_0}<\frac15.
\]
Hence, if $a'_j$ takes more than one value, then
\[
 \dist(\epsilon\beta^j x_0,u+\Z)<\frac15.
\]
Since $1/2\le u\le3/5$, it follows that
\[
 |z_j^{(0)}|
 =\dist(\epsilon\beta^j x_0,\Z)
 \ge\frac25-\frac15=\frac15.
\]
By \eqref{eq:summable},
\[
 \#\{l\le j\le t-b_0:|z_j^{(0)}|\ge1/5\}
 \le25\sum_{j=l}^{t-1}|z_j^{(0)}|^2
 \le C_\beta(q+1).
\]

By monotonicity, the number of distinct sequences is at most
one plus the total number of changes of the individual
coordinates. It is therefore bounded by
\[
 1+C_\beta(q+1)+b_0+
 \sum_{a=1}^{d-1}\lceil\beta^a\rceil
 \le C'_\beta(q+1).
\]
This proves the lemma.
\end{proof}

\section{From the length of a path to its cost}\label{sec:det}

The term $\xi h$ in \eqref{eq:word} can dominate the estimate
when the cost \eqref{eq:pathcost} is small compared with $h$. We add the phases of
several independent paths after shifting their indices randomly.
Between consecutive cuts the sum is again a geometric progression,
so the term $\xi h$ occurs only once. The entropy bounds in
Section~\ref{sec:list} will control the information lost in the addition.

Kittle and Kogler \cite[Lemma~4.1]{KKEntropy} also use random
shifts and signs, retaining scale increments covered by exactly
one translate. Here we retain times at which exactly one path
receives a rank.

\begin{theorem}\label{thm:entropy}
Assume $\Lambda>0$ in \eqref{eq:Lambda}. We fix $(P_i)_{i\in\mathcal I}$ and $\varpi$ as in
Section~\ref{sec:dimension}, with $L=b\ell$, and assume
\eqref{eq:admissible}. Let $X$ be
a finitely supported real random variable with a fixed ordinary
starting integer $a_0=\lfloor X+1/2\rfloor$. Let $\A$ and $S_h$
be given by \eqref{eq:pathcost} and \eqref{eq:groupcost}.
Suppose $L\mid h$ and $\A([0,h),X)<t+1$ almost
surely for an integer $t\ge0$. Let $E_h=(e_j)_{0\le j<h}$, with $a_j=\lfloor\beta^jX+1/2\rfloor$
and $e_j$ as in \eqref{eq:patherror}. For every $\epsilon>0$,
\begin{equation}\label{eq:det}
 \HH(E_h)\le \E S_h(X)+\epsilon t+C_{\epsilon,L}.
\end{equation}
The constant is independent of the starting integer, $h$, $t$
and the distribution of $X$ subject to these conditions.
\end{theorem}

We estimate the entropy of the sum of the errors in two ways.
For the lower bound we retain only times when exactly one path
receives a rank. For the upper bound we round the sum of the
phases. Rounding need not commute with addition, so we first bound
the difference between the two integers. We shall need this estimate
again in Section~\ref{sec:add}.

\begin{center}
\begin{tikzpicture}[box/.style={draw=ink!55,rounded corners=2pt,inner sep=5pt,
 align=center,font=\small,text width=5.9cm},
 arr/.style={-{Stealth[length=2mm]},color=ink!80}]
\node[box] (a) at (-3.52,0)
{Lower bound\\ Condition on signs, initial labels\\and past errors.\\
Retain times with exactly one rank.};
\node[box] (b) at (3.52,0)
 {Upper bound\\
 For fixed $\mathcal P_l$ and $(c_s)_{l\le s<r}$,\\
 apply \eqref{eq:word} to $y_l=\sum_i y_{il}$.};
\node[box,text width=9.8cm,fill=sea!5] (c) at (0,-1.96)
 {Compare the two bounds for the same entropy.\\ For $m$ paths the error $\xi h$ contributes $\xi h/m$ per path.};
\draw[arr](a.south)--(a.south|-c.north);
\draw[arr](b.south)--(b.south|-c.north);
\end{tikzpicture}
\end{center}

\subsection{Rounding before and after addition}
\begin{lemma}\label{lem:carry}
Let $a_1,\ldots,a_m$ be independent real random variables with
$|a_i|\le1/2$, and suppose $V_*=\sum_{i=1}^m\E a_i^2\le1$. Take $\epsilon_1,\ldots,\epsilon_m$ and $\vartheta$ with
\[
 \Prob(\epsilon_i=1)=\Prob(\epsilon_i=-1)=\tfrac12
 \quad(1\le i\le m),\qquad
 \vartheta\sim\operatorname{Unif}[1/2,3/5].
\]
Assume that $a_1,\ldots,a_m,\epsilon_1,\ldots,\epsilon_m,\vartheta$
are mutually independent.
Let $Y_i=\epsilon_i a_i$. With $[y]_\vartheta$ as in
\eqref{eq:threshold}, put
\[
 c=\left[\sum_{i=1}^m Y_i\right]_\vartheta
   -\sum_{i=1}^m[Y_i]_\vartheta.
\]
Then $\E|c|\le C V_*^{3/2}$ for an absolute constant $C$.
\end{lemma}

\begin{proof}
Fix the values of $a_1,\ldots,a_m$ and let
\[
 h=\min\left\{1\le i\le m:
 |a_i|=\max_{1\le j\le m}|a_j|\right\}.
\]
We first compare
\[
 \left[\sum_{i=1}^mY_i\right]_\vartheta
 \quad\text{and}\quad
 [Y_h]_\vartheta
\]
by estimating the expected absolute difference between them.
Put
\[
 T_i=\sum_{\substack{1\le j\le m\\ j\ne i}}Y_j,\qquad
 S_i=\sum_{\substack{1\le j\le m\\ j\ne i}}a_j^2\qquad(1\le i\le m).
\]

\lead{Case 1. $|a_h|\le1/5$.}
Here $[Y_i]_\vartheta=0$ for all $i$, so $c=[Y_h+T_h]_\vartheta$.
If $c\ne0$, then $|Y_h+T_h|\ge2/5$, so $|T_h|\ge1/5$ and
\[
 |c|\le |T_h|+4/5\le625|T_h|^4.
\]
Now
\[
  \E_\epsilon T_h^4=\sum_{\substack{1\le j\le m\\ j\ne h}}a_j^4+
        6\sum_{\substack{1\le i<j\le m\\ i,j\ne h}}a_i^2a_j^2
   \le6\sum_{1\le i<j\le m}a_i^2a_j^2 ,
\]
because $a_j^4\le a_h^2a_j^2$. Averaging over the independent $a_i$ bounds this contribution by $CV_*^2$.

\lead{Case 2. $|a_h|>1/5$.}
For this integration extend the floor rule to $0\le w\le1$.
The difference of the two roundings has constant sign as $w$ varies.
Since $\int_0^1[y]_w\,dw=y$,
\[
 \E_\vartheta|[Y_h+T_h]_\vartheta-[Y_h]_\vartheta|
 \le 10\left|\int_0^1([Y_h+T_h]_w-[Y_h]_w)\,dw\right|=10|T_h|.
\]
Since $1/2\le\vartheta\le3/5$ and $|Y_j|\le1/2$,
\[
 |[Y_j]_\vartheta|
 \le \ind_{\{|a_j|\ge2/5\}}
 \le \frac{25}{4}a_j^2
 \qquad(j\ne h).
\]
Averaging over signs and
then bounding by a sum over possible largest indices gives
\[
 \ind_{\{|a_h|>1/5\}}\E_{\vartheta,\epsilon}|c|
 \le\sum_{i=1}^m\ind_{\{|a_i|>1/5\}}\big(10\sqrt{S_i}+(25/4)S_i\big).
\]
For each $i$, $\ind_{\{|a_i|>1/5\}}$ is independent of $S_i$.
Using $\Prob(|a_i|>1/5)\le25\E a_i^2$ and
$\E\sqrt{S_i}\le\sqrt{\E S_i}\le\sqrt{V_*}$ bounds the expectation
by $25V_*(10\sqrt{V_*}+(25/4)V_*)$. Since $V_*\le1$, the two cases
give $\E|c|\le CV_*^{3/2}$.
\end{proof}

\subsection{The entropy of the sum}
\begin{proof}[Proof of Theorem~\ref{thm:entropy}]
We can suppose $h>0$. We use the comparison of entropies in
\cite[Section~8]{Rational}, allowing the additional sites needed
for a recurrence of degree $d$.

\stage{Step 1. Using $a'_j=[\varepsilon\beta^jX]_u$}
Let $\varepsilon$ be independent of $X$, with
$\Prob(\varepsilon=1)=\Prob(\varepsilon=-1)=1/2$.
Round $\varepsilon X$ and its successive phases at threshold $u$.
Define $\Pi_j$ and $H'$ by \eqref{eq:pastentropy}, with
$\epsilon=\varepsilon$ and $N=h$.

Given the sign, there are only boundedly many initial tuples.
By \eqref{eq:recoverlabel},
$(a'_0,\ldots,a'_{d-1})$ and $(e'_j)_{0\le j<h}$
determine $a'_h$. Since $|a_h-\varepsilon a'_h|\le1$ by \eqref{eq:shifts},
the pair $(\varepsilon,a'_h)$ leaves at most three choices for $a_h$.
For each choice, Lemma~\ref{lem:terminal} gives at most $C(t+1)$
ordinary words. Each word determines its errors. Consequently
\begin{equation}\label{eq:convert}
 \HH(E_h)=\HH(E_h\mid\varepsilon)\le H'+O(1+\log(t+1)).
\end{equation}
Every bound in this paragraph holds for each $u$. We shall choose
one threshold for the whole distribution.

\stage{Step 2. Independent offsets and the entropy of the sum}
We fix $0<\delta<1/2$. If $t+1>\delta h$, use \eqref{eq:word}
with $u=1/2$. Given $a_h$, the labels
$a_{h+1},\ldots,a_{h+d-1}$ have only boundedly many possibilities.
Thus $\HH(E_h)-\E S_h(X)$ is at most
$\xi(t+1)/\delta+C_{\xi,L}$.
Otherwise we  take
\[
        m=\lfloor\delta h/(t+1)\rfloor,\qquad
          \delta/2\le m(t+1)/h\le\delta .
\]
For each $1\le i\le m$, we take two copies of $(X,\varepsilon)$
and choose $U_i$ with
\[
 \Prob(U_i=jL)=\frac{L}{h},\qquad j=0,\ldots,h/L-1.
\]
All $2m$ copies and the $m$ offsets are mutually independent.
The $2m$ copies need not have distinct values of $a_h$.
For $0\le s<h$, let $j_i(s)=(s+U_i)\bmod h$.
At time $s$, we write $(X_i,\varepsilon_i)$ for the first copy
in the $i$th pair if $s<h-U_i$ and for the second otherwise.
With $j=j_i(s)$, we set
\[
 y_{is}=\varepsilon_i\beta^j X_i,\qquad
 e_{is}=\sum_{a=0}^d u_a
 [\varepsilon_i\beta^{j+a}X_i]_u.
\]
We use the same copy for all $0\le a\le d$ and do not
reduce $j+a$ modulo $h$.

Let $\mathcal J$ denote the partition of $[0,h)$ at the points
$h-U_i$, $1\le i\le m$. The endpoints of its at most $m+1$
intervals are multiples of $L$. Given the offsets, fix $[l,r)\in\mathcal J$.
For each $i$, use the same $(X_i,\varepsilon_i)$ throughout $[l,r)$
and define $\Pi_j^{(i)}$ by \eqref{eq:pastentropy} for this pair.
Put
\[
 \mathcal P_l=\bigl(\Pi_{j_i(l)}^{(i)}\bigr)_{i=1}^m.
\]
Each $\Pi_{j_i(l)}^{(i)}$ includes all errors $e'_k$ for
$0\le k<j_i(l)$, even those not used earlier.
For $B_s=\sum_{i=1}^m e_{is}$ we consider
\[
 \mathcal H=\E_U\sum_{[l,r)\in\mathcal J}
     \HH_U((B_s)_{l\le s<r-d}\mid\mathcal P_l).
\]
Here $\HH_U$ is entropy for fixed $U=(U_1,\ldots,U_m)$, and $\E_U$
averages over $U$. Empty words have entropy zero. The restriction
$s<r-d$ ensures that all $d+1$ labels used at time $s$ lie in $[l,r)$.

\stage{Step 3. A lower bound from times with exactly one rank}
We fix a sufficiently large $R$ in Lemma~\ref{lem:listentropy}.
Fix the offsets. For $l\le s<r-d$, put
\[
 \Pi(s)=(\Pi_{j_a(s)}^{(a)})_{a=1}^m .
\]
In the chain rule, we may condition further on $\Pi(s)$,
which determines $\mathcal P_l$ and $B_l,\ldots,B_{s-1}$.
Given $\Pi(s)=\pi=(\pi_1,\ldots,\pi_m)$ with positive probability,
the errors $e_{1s},\ldots,e_{ms}$ are independent, since
each history depends only on its own copy. Thus for each $i$,
\[
\begin{aligned}
 \HH_U(B_s\mid\Pi(s)=\pi)
 &\ge \HH_U(B_s\mid\Pi(s)=\pi,(e_{as})_{a\ne i})\\
 &=\HH_U(e_{is}\mid\Pi(s)=\pi)
 =\mathfrak h_{j_i(s)}(\pi_i).
\end{aligned}
\]
If exactly one path receives a rank at $s$, we keep its
contribution. The choice depends only on $\Pi(s)$.

We first count all times $0\le s<h$, postponing the exclusion of
the final $d$ steps of each interval. Before selection each pair
contributes $H'$ in expectation. Indeed each local index occurs once,
and the two copies have identical laws. For each $i$, let $I_R^{(1)}$ and $I_R^{(2)}$ be the sets
defined by \eqref{eq:rankrule} for the two independent
samples of $(X,\varepsilon)$ in pair $i$.
By \eqref{eq:predict}, restricting the sum over $s$ to
\[
 \{0\le s<h-U_i:j_i(s)\notin I_R^{(1)}\}
 \cup
 \{h-U_i\le s<h:j_i(s)\notin I_R^{(2)}\}
\]
gives an upper bound of $C\sigma_R(t+1)$ for each $i$.

For fixed $s$, the index $j_i(s)$ is uniform over one residue class
modulo $L$ in $[0,h)$. For each fixed value of $U_i$, we have
\[
 (X_i,\varepsilon_i)\overset{\mathrm{law}}{=}(X,\varepsilon).
\]
By Lemma~\ref{lem:rank},
the probability of a rank at time $s$, averaged over offsets, is at
most $C(R+1)L(t+1)/h$. For $1\le a\le m$, let $A_a(s)$ be the event that $j_a(s)\in I_R$
for the copy used in pair $a$ at time $s$. Then
\[
 \Prob\!\left(\bigcup_{a\ne i}A_a(s)\right)
 \le \sum_{a\ne i}\Prob(A_a(s))
 \le C(R+1)L\,\frac{m(t+1)}h
 \le C(R+1)L\delta.
\]
Since $\bigcup_{a\ne i}A_a(s)$ is independent of pair $i$,
excluding these times reduces its expected contribution by at most
$C(R+1)L\delta H'$. Each cut interval loses at most $d$ selected
terms, each at most $\log Q$, even for short intervals. It follows
from the second bound of \eqref{eq:predict} that
\begin{equation}\label{eq:low}
 \mathcal H\ge mH'-Cm(t+1)\big(\sigma_R+(R+1)L\delta\big)
                        -d(m+1)\log Q .
\end{equation}

\stage{Step 4. An upper bound from the rounded sum}
We put 
\[
 y_s=\sum_{i=1}^m y_{is},\qquad Z_s=\rr{y_s},\qquad
 c_s=Z_s-\sum_{i=1}^m\rr{y_{is}}.
\]
The tuple $\mathcal P_l$ determines $[y_{il}]_u$ for $1\le i\le m$.
Given $c_l$, we can therefore compute
\[
 Z_l=c_l+\sum_{i=1}^m [y_{il}]_u.
\]
For $l\le s<r-d$,
\[
 B_s=\sum_{a=0}^d u_a(Z_{s+a}-c_{s+a}).
\]
On this interval $y_s=\beta^{s-l}y_l$.
We apply \eqref{eq:word} to the conditional distribution of $y_l$
given $\mathcal P_l$ and $(c_s)_{l\le s<r}$.
The estimate includes $[\beta^{r-l}y_l]_u$.
The formula for $B_s$ uses only indices below $r$.
For fixed $U$, we average over $\mathcal P_l$ and $(c_s)_{l\le s<r}$. We use
\[
 \HH_U\bigl((c_s)_{l\le s<r}\mid\mathcal P_l\bigr)
 \le \HH_U\bigl((c_s)_{l\le s<r}\bigr)
 \le \sum_{s=l}^{r-1}\HH_U(c_s).
\]
With $\mathbf y_j$
the vector of summed phases on the $j$th global $L$-group,
\begin{equation}\label{eq:up}
 \mathcal H\le\sum_{s=0}^{h-1}\HH(c_s)+\sum_{j=0}^{h/L-1}\E F(\mathbf y_j)
                          +\xi h+C_{\xi,L}(m+1).
\end{equation}
Every entropy on the right includes the randomness of the offsets.
Indeed, for $0\le s<h$,
\[
 \E_U\HH_U(c_s)=\HH(c_s\mid U)\le\HH(c_s).
\]
The paths need not be independent given $(c_s)_{l\le s<r}$.

\stage{Step 5. Symmetry of $Y_{is}$}
Put $p_{is}=\beta^{j_i(s)}X_i$ and write
\[
 Y_{is}=\varepsilon_i(p_{is}-[p_{is}]_{1/2}),\qquad
 y_{is}=\varepsilon_i[p_{is}]_{1/2}+Y_{is}.
\]
This preserves symmetry even at half-integers. Since $y_{is}-Y_{is}\in\Z$, replacing $y_{is}$ by $Y_{is}$
leaves $c_s$ and $F(\mathbf y_j)$ unchanged. Indeed,
\[
 [y+n]_u=[y]_u+n\quad(n\in\Z),\qquad
 F(\mathbf y+\mathbf z)=F(\mathbf y)\quad(\mathbf z\in\Z^L).
\]
The sign is common to the whole active group.

\stage{Step 6. An upper bound for $\sum_{j=0}^{h/L-1}\E F(\mathbf y_j)$}
We work under the unconditional law, including the offsets. At a fixed
time the $Y_{is}$ are independent and symmetric over $i$. For each group $[jL,(j+1)L)$, $0\le j<h/L$, the vectors
\[
 \mathbf Y_{ij}=(Y_{is})_{jL\le s<(j+1)L},\qquad 1\le i\le m,
\]
are independent and satisfy
$\mathbf Y_{ij}\overset{\mathrm{law}}{=}-\mathbf Y_{ij}$.
Since $L\mid h$ and $L\mid U_i$, we use the same
$(X_i,\varepsilon_i)$ for all $jL\le s<(j+1)L$. Moreover,
\[
 \Prob\bigl(j_i(jL)=qL\bigr)=\frac{L}{h}
 \qquad(q=0,\ldots,h/L-1).
\]
Hence by \eqref{eq:summable}
\begin{equation}\label{eq:small}
 V_s=\sum_{i=1}^m\E Y_{is}^2\le\sum_{i=1}^m\E\|\mathbf Y_{ij}\|^2
             =\frac{mL}h\E\Phi_h(X)\le C L\delta
\end{equation}
for $s$ in that group. The laws may vary with $s$ modulo $L$.

If $f$ is even, $f(0)=0$, and its third derivative is Lipschitz
with constant $M_f$ in operator norm, put
\[
 D(x,y)=\tfrac12(f(x+y)+f(x-y))-f(x)-f(y).
\]
We have $D(0,y)=0$ and $D_x(0,y)=0$. Since $\nabla^3 f$ is Lipschitz,
\[
 \|D_{xx}(x,y)\|
 =\tfrac12\|\nabla^2 f(x+y)+\nabla^2 f(x-y)-2\nabla^2 f(x)\|
 \le \tfrac12 M_f\|y\|^2 .
\]
Integrating twice along $t\mapsto tx$ gives
$|D(x,y)|\le M_f\|x\|^2\|y\|^2/4$. Let $Y_1,\ldots,Y_m$ be independent bounded random vectors
with $Y_i\overset{\mathrm{law}}{=}-Y_i$ for each $i$.
Put $V=\sum_{i=1}^m\E\|Y_i\|^2$. Then
\[
 \left|\E f\Big(\sum_{i=1}^m Y_i\Big)-\sum_{i=1}^m\E f(Y_i)\right|\le M_f V^2/8 .
\]
For $1\le j\le m$, put $x=\sum_{i<j}Y_i$ and $y=Y_j$.
Since $y$ is independent of $x$ and has a symmetric law,
\[
 \E f(x+y)-\E f(x)-\E f(y)=\E D(x,y).
\]
The differences $\E f(x+y)-\E f(x)$ telescope as we sum over $j$.
Using the bound on $D$, independence and
$\E\|x\|^2=\sum_{i<j}\E\|Y_i\|^2$, we obtain
\[
 \left|\sum_{j=1}^m \E D\Big(\sum_{i<j}Y_i,Y_j\Big)\right|
 \le \frac{M_f}{4}\sum_{1\le i<j\le m}
 \E\|Y_i\|^2\,\E\|Y_j\|^2\le\frac{M_f V^2}{8}.
\]

By \eqref{eq:positive}, $F(-y)=F(y)$. Its fourth derivatives are
bounded for fixed $L$. For each $i$, the map $j\mapsto j_i(jL)/L$ permutes
$\{0,\ldots,h/L-1\}$. At each time $jL$,
$(X_i,\varepsilon_i)\overset{\mathrm{law}}{=}(X,\varepsilon)$. Using \eqref{eq:small}, we get
\begin{equation}\label{eq:mixed}
 \sum_{j=0}^{h/L-1}\E F(\mathbf y_j)\le m\E S_h(X)+C_Lh\delta^2 .
\end{equation}
The cancellation only requires symmetry of a whole vector. The
digits of a conditional block can be dependent.

\stage{Step 7. Choosing a single $u$ for $0\le s<h$}
The integer parts in the signed phases cancel. Hence
\[
 c_s=\Big[\sum_{i=1}^mY_{is}\Big]_u-\sum_{i=1}^m[Y_{is}]_u.
\]
For $\delta$ sufficiently small in terms of $L$, \eqref{eq:small}
gives $V_s\le1$. Lemma~\ref{lem:carry} applies at each time
before conditioning on the sum. Indeed, $(\varepsilon_i)_{i=1}^m$ is independent of $(p_{is}-[p_{is}]_{1/2})_{i=1}^m$. We write $c_s(u)$
to indicate the threshold. Lemma~\ref{lem:carry} gives
\[
 10\int_{1/2}^{3/5}\sum_{s=0}^{h-1}\E|c_s(u)|\,du
 \le C\sum_{s=0}^{h-1}V_s^{3/2}\le C_Lh\delta^{3/2}.
\]
We choose a single $u$ with $\sum_{s=0}^{h-1}\E|c_s(u)|\le C_Lh\delta^{3/2}$
before observing the paths or offsets. For $a\in\Z$, put
\[
 p(a)=\frac{1-\delta^{3/2}}{1+\delta^{3/2}}\delta^{3|a|/2}.
\]
For $0\le s<h$, the log-sum inequality gives
\[
 \HH(c_s)\le -\E\log p(c_s)
 =\log\frac{1+\delta^{3/2}}{1-\delta^{3/2}}
   +\frac32\,\E|c_s|\log(1/\delta).
\]
Summing over $s$ and using the choice of $u$, we obtain
\[
 \sum_{s=0}^{h-1}\HH(c_s)\le C_L h\delta^{3/2}(1+\log(1/\delta)).
\]

\stage{Step 8. Comparing the entropy bounds}
For this choice of $u$, we apply the preceding estimate to the
first sum in \eqref{eq:up} and \eqref{eq:mixed} to the second.
To bound $H'-\E S_h(X)$ from above, we compare the resulting
upper bound for $\mathcal H$ with the lower bound in
\eqref{eq:low} and divide by $m$.
Applying \eqref{eq:convert} and using $h/m\le 2(t+1)/\delta$,
we obtain
\[
\begin{aligned}
 \HH(E_h)-\E S_h(X)
 &\le C_L(t+1)\Bigl(\sigma_R+(R+1)\delta
      +\sqrt{\delta}\bigl(1+\log(1/\delta)\bigr)+\xi/\delta\Bigr)\\
 &\quad +O_{\xi,L}\bigl(1+\log(t+1)\bigr).
\end{aligned}
\]
Since we may take $C_L\ge 1$, the estimate in Step~2 implies
the displayed bound for $t+1>\delta h$ as well.

Given $\epsilon>0$, we choose $R$ large, then $\delta$ small
and finally $\xi$ small so that the coefficient of $t+1$ is
at most $\epsilon/2$. Since $\log(t+1)=o(t)$ as $t\to\infty$,
the last term is bounded by $(\epsilon/2)t+C_{\epsilon,L}$.
This proves \eqref{eq:det}.
\end{proof}

\section{The weighted square estimate}\label{sec:square}

The entropy estimate of Theorem~\ref{thm:entropy} gives a bound
for the sum of the Fourier weights over a row in terms of its cost.
We use this bound to prove Theorem~\ref{thm:B} at $r=2$.
The exponential weight in \eqref{eq:weighted} will also allow us
to increase the exponent in Section~\ref{sec:rest}.

\begin{theorem}\label{thm:square}
Let $\lambda,\beta,v,\mu_{\lambda,v}$ be as in Theorem~\ref{thm:A}.
We fix $T>L_*=(1-\lambda)^{-1}$ and use $b_h(v)$ and $C(h)$ from
\eqref{eq:coefficients} and \eqref{eq:phaseweight}.
If $h_2(v)>\chi=\log\beta$, there is a $\sigma>0$ such that
\begin{equation}\label{eq:weighted}
 M_\sigma^2=\sum_{h\in\Z}e^{2\sigma C(h)}|b_h(v)|^2<\infty .
\end{equation}
In particular $\mu_{\lambda,v}$ has a density in $L^2(\R)$.
\end{theorem}

For comparison, let $\lambda=3^{-1/2}$ and $v^2+(1-v)^2<3^{-1/2}$.
For the \hyperref[idx:projection]{projection in the Introduction}, Jiang and Xi
\cite[Theorem~1.2 and Corollary~3.4]{JX} obtain, after rescaling,
\[
 \int_{\R}|\widehat{\mu}_{\lambda,v}(\xi)|^2
            \bigl(\log(2+|\xi|)\bigr)^A\,d\xi<\infty\qquad(A>0).
\]
The weight in \eqref{eq:weighted} depends on the phases through $C(h)$.
It allows us to invert the convolution operator of
Section~\ref{sec:rest} for small positive times.

\subsection{An upper bound for \texorpdfstring{$\HH(a_h)$}{H(ah)}}
Here is a consequence of Theorem~\ref{thm:entropy} that we will use
twice. Under its assumptions the ordinary terminal satisfies
\begin{equation}\label{eq:termH}
 \HH(a_h)\le \E S_h(X)+\epsilon t+C_{\epsilon,L}.
\end{equation}
Since $X\in[a_0-1/2,a_0+1/2)$, there are only $O_\beta(1)$
possible tuples $(a_0,\ldots,a_{d-1})$ for fixed $a_0$.
By \eqref{eq:recoverlabel}, this tuple and $E_h$ determine $a_h$. In particular \eqref{eq:termH} allows
several possible starts with the same terminal.

For a nonempty row $\mathcal X$ at length $N$ with $L\mid N$,
the ordinary terminals \emph{are} distinct. Suppose the cost of
each column is at most the integer $k$. We give $x$ probability
$e^{-S_N(x)}/Z$, where $Z=\sum_{x\in\mathcal X}e^{-S_N(x)}$.
For a point $X$ chosen with these probabilities,
\[
 \log Z=\HH(X)-\E S_N(X)=\HH(a_N)-\E S_N(X).
\]
Inserting \eqref{eq:termH} with $h=N$ and $t=k$ cancels
the term $\E S_N(X)$. Hence
\begin{equation}\label{eq:gibbs}
        \sum_{x\in\mathcal X}e^{-S_N(x)}
          \le C_{\epsilon,L}e^{\epsilon k}.
\end{equation}
Compare \eqref{eq:row}, which has $N$ in place of $k$.

\subsection{From rows to a sum over frequencies}
For Theorem~\ref{thm:square} we can take $|\mathcal I|=1$.
We allow several laws here because we shall use the same argument
after conditioning in Section~\ref{sec:conditional}.
Let $\omega=(\omega_j)_{j\ge0}$ be a sequence of independent labels
with a common law on $\mathcal I$.
For fixed $\omega$, we take independent random vectors
\[
 (U_{bj},\ldots,U_{bj+b-1})\sim P_{\omega_j},
 \qquad j=0,1,\ldots .
\]
We set
\[
 \nu_\omega=\operatorname{law}\left(
 \sum_{n=0}^{\infty}\lambda^n U_n
 \right).
\]
We write
\begin{equation}\label{eq:condcoef}
 b_h(\omega)=\int_{[0,T)}\overline{\varphi_h(x)}\,d\nu_\omega(x),
 \qquad h\in\Z .
\end{equation}
This coefficient depends on $\omega$, whereas $b_h(v)$ in
\eqref{eq:coefficients} refers to the original Bernoulli digits.

For $N$ divisible by $b$, let $\Omega$ consist of the first $N/b$
labels in reverse order. With $g_i$ as in \eqref{eq:positive}, we 
put
\begin{equation}\label{eq:W}
 W_\Omega(x)=\prod_{j=0}^{N/b-1}
 g_{\Omega_j}\big((\beta^{bj+b-1-t}x)_{0\le t<b}\big).
\end{equation}
The reversal inside each block restores the original order of its
digits. The remaining decay will come from independence at individual
digits. We prove this decay estimate without using the assumption
$\E_\varpi A_w\le1$ in \eqref{eq:admissible}.

\begin{lemma}\label{lem:reserve}
Take $T>(1-\lambda)^{-1}$ and $0<v<1$ as in Section~\ref{sec:paths}.
We fix $0<\eta<1$ in \eqref{eq:positive}. Suppose each $P_i$ is
obtained from a law on binary words of length $b$ by
independently replacing each digit with probability $\delta_0\in(0,1]$
by a fresh digit of bias $v$. For $h\in\Z$ and a positive multiple
$N$ of $b$, we put $x_h=\beta^{1-N}h/T$. With $\Phi_N,b_h(\omega)$
and $W_\Omega$ as in \eqref{eq:phasePhi}, \eqref{eq:condcoef}
and \eqref{eq:W}, respectively,
\[
 |b_h(\omega)|^2\le W_\Omega(x_h)e^{-a_1\Phi_N(x_h)},\qquad
 a_1=16\delta_0\eta v(1-v)/b .
\]
\end{lemma}
\begin{proof}
We condition on the word $z$ before replacement. The new digits are
independent, with parameters
\[
 w_t=(1-\delta_0)z_t+\delta_0v,\qquad
 w_t(1-w_t)\ge\delta_0v(1-v)\qquad(0\le t<b).
\]
The inequality follows by concavity. By convexity of the squared modulus,
\[
 G_i(y)\le\E_z\prod_{t=0}^{b-1}
       \big(1-4w_t(1-w_t)\sin^2(\pi y_t)\big).
\]
We keep only the factor for which $\rho(y_t)=\dist(y_t,\Z)$ is largest.
Since $\sin^2(\pi y_t)\ge4\rho(y_t)^2$, we get
\[
 1-G_i(y)\ge\frac{16\delta_0v(1-v)}{b}\sum_{t=0}^{b-1}\rho(y_t)^2 .
\]
Since $0<g_i\le1$, we have
\[
 1-G_i/g_i=\eta(1-G_i)/g_i\ge\eta(1-G_i).
\]
Thus $G_i\le g_i\exp(-\eta(1-G_i))$. Multiplying over the first
$N/b$ blocks and bounding the remaining Fourier factor by one
gives the assertion.
\end{proof}

\begin{lemma}\label{lem:circle}
Suppose the estimate of Lemma~\ref{lem:reserve} holds with $a_1>0$,
and take $C(h)$ from \eqref{eq:phaseweight}. Expectations below are
over the independent, identically distributed labels $\omega_j$.
Fix $0<p\le1$. For each $\zeta>0$ suppose there is an unbounded
set of multiples $N$ of $b$ on which every deterministic row
$\mathcal X$ with $\A([0,N),x)\le k$ for every $x\in\mathcal X$ satisfies
\begin{equation}\label{eq:rowinput}
 \E\left(\sum_{x\in\mathcal X}W_\Omega(x)\right)^p
                 \le C_\zeta e^{p\zeta k}
\end{equation}
for integer $k\ge0$, with one constant independent of the length,
row and $k$. Then for $0<2\sigma\pi^2\le a_1/2$,
\begin{equation}\label{eq:circle}
 \E\left(\sum_{h\in\Z} e^{2\sigma C(h)}|b_h(\omega)|^2\right)^p
    <\infty .
\end{equation}
\end{lemma}
\begin{proof}
We take $0<\zeta<a_1/(2C_3)$ with $C_3$ from \eqref{eq:reverse}.
We fix a nonempty finite set $\cH\subset\Z$. We choose an allowed length $N$ with
$\max_{h\in\cH}|x_h|<1/2$. We use the same reversed labels for every
$h\in\cH$. By Lemma~\ref{lem:frequencies},
$C(h)\le\pi^2\Phi_N(x_h)+O_\beta(1)$.
For $k=\lceil\A([0,N),x_h)\rceil$ we have
$k\le1+C_3(1+\Phi_N(x_h))$. Thus
\[
 e^{2\sigma C(h)}|b_h(\omega)|^2
 \le C e^{-a_1 k/(2C_3)}W_\Omega(x_h).
\]

We split the frequencies by $k$ and by residues modulo $\lceil T/\beta\rceil$.
For distinct $h,h'$ in the same part,
\[
 |\beta^N x_h-\beta^N x_{h'}|
 =\frac{\beta}{T}|h-h'|\ge1.
\]
Thus each part gives a row with $a_0=0$ and distinct values of $a_N$.
Since $(a+b)^p\le a^p+b^p$ for $a,b\ge0$ and $0<p\le1$,
we can apply \eqref{eq:rowinput} to each part. The moment for
$\cH$ is therefore at most a fixed constant times
\[
       \sum_{k=0}^{\infty}\exp\big(-p(a_1/(2C_3)-\zeta)k\big)<\infty .
\]
The bound is uniform in $\cH$, and the coefficients $b_h(\omega)$
do not depend on the auxiliary length $N$. Taking
$\cH=\{-M,\ldots,M\}$ and letting $M\to\infty$, we obtain
\eqref{eq:circle} by monotone convergence.
\end{proof}

\subsection{The case of a single law}
\begin{proof}[Proof of Theorem~\ref{thm:square}]
For $b$ original digits the contracting sum is $\beta^{1-b}S_b^\beta$.
Since $z\mapsto\beta^{1-b}z$ is injective,
$m_i^0=\sum_{z\in\V_b}p_{b,v}(z)^2$. By \eqref{eq:split},
\[
 B_b\beta^b\sum_{z\in\operatorname{supp}p_{b,v}} p_{b,v}(z)^2
 =B_b e^{b\chi-H_2(p_{b,v})}
 \le B_b e^{-b(h_2(v)-\chi)}\longrightarrow0 .
\]
Here $B_b$ grows at most polynomially and $h_2(v)>\chi$.
We choose $b$ so that the left side is less than one.
Next choose $\eta>0$ small enough that the single $A_i$ in
\eqref{eq:factor} is still below one. We take $L=b$ and a deterministic
label. Then \eqref{eq:admissible} holds, and $W_\Omega=e^{-S_N}$.
Replacing all $b$ digits by independent $\operatorname{Bernoulli}(v)$
variables preserves the distribution $P_i$ of the word.
Hence Lemma~\ref{lem:reserve} holds with $\delta_0=1$.
We use \eqref{eq:gibbs} in Lemma~\ref{lem:circle} with $p=1$ to get
\eqref{eq:weighted}.

Parseval's identity and completeness give an $L^2(m)$ function on the
circle with coefficients $b_h(v)$. By uniqueness of Fourier coefficients
of finite measures it is a density of $\mu_{\lambda,v}$ with respect to $m$.
We denote this density by $F$. Since $\operatorname{supp}\mu_{\lambda,v}
\subset[0,T)$ and $dm=dx/T$, we have
\[
 d\mu_{\lambda,v}=f\,dx,\qquad
 f(x)=T^{-1}F(x)\ind_{[0,T)}(x),\qquad f\in L^2(\R).
\]
\end{proof}

Together with Proposition~\ref{prop:strictPower}, this proves
Theorem~\ref{thm:B} for $r=2$. For smaller exponents the hypotheses
need not ensure convergence even of the unweighted square sum.

\section{The \texorpdfstring{$p$th moment of $\sum_{h\in\Z}|b_h(\omega)|^2$}{p-th moment of the conditional Fourier sum}}\label{sec:conditional}

The square estimate of Theorem~\ref{thm:square} requires $h_2(v)>\chi$.
This condition may fail even when $h_1(v)>\chi$. For instance, at
$\beta=\sqrt\theta$ in \eqref{eq:quartic} and $v=1/8$ we have
\[
 h_2(v)\le\log(32/25)<\log\sqrt\theta<h_1(v)
\]
by Section~\ref{sec:examples}. To treat $1<r\le2$, we condition on
the approximate probabilities of the values of successive blocks.
It suffices to prove
\[
 \E\left[\left(\sum_{h\in\Z}|b_h(\omega)|^2\right)^p\right]
 <\infty,\qquad p=1-1/r .
\]
We adapt the argument of \cite[Sections~10--15]{Rational}
by conditioning on the labels and changing the probabilities
of groups of labels.

\subsection{Averaging the measures \texorpdfstring{$\nu_\omega$}{nu(omega)}}

\begin{lemma}\label{lem:average}
Let $\lambda,v$ be as in Theorem~\ref{thm:A} and take
$T>L_*=(1-\lambda)^{-1}$. On $\R/T\Z$, suppose
$\mu_{\lambda,v}=\E\nu_\omega$ for a measurable family of probability
measures $\nu_\omega$. For $1<r\le2$ put $p=1-1/r$ and let
$b_h(\omega)$ be the Fourier coefficients of $\nu_\omega$
as in \eqref{eq:condcoef}. If
\[
 Z_\omega=\sum_{h\in\Z}|b_h(\omega)|^2
 \qquad\text{satisfies}\qquad \E Z_\omega^p<\infty ,
\]
then $\mu_{\lambda,v}$ has a density in $L^r(\R)$.
\end{lemma}
\begin{proof}
Let $dm=dx/T$ be the Haar probability measure on $\R/T\Z$.
For $n\ge1$, let
\[
 K_n(y)=\frac1n
 \left|\sum_{j=0}^{n-1}e^{2\pi\ii jy/T}\right|^2
\]
be the Fej\'er kernel. Recall that
\[
 K_n\ge0,\qquad
 \int_{[0,T)}K_n(y)\,dm(y)=1,\qquad
 \widehat K_n(h)=\left(1-\frac{|h|}{n}\right)_+.
\]
Put
\[
 f_{n,\omega}(x)
 =K_n*\nu_\omega(x)
 =\int_{[0,T)}K_n(x-y)\,d\nu_\omega(y).
\]
Since $\nu_\omega$ is a probability measure,
\[
 f_{n,\omega}\ge0,\qquad
 \|f_{n,\omega}\|_{L^1(m)}
 =\int_{[0,T)}f_{n,\omega}(x)\,dm(x)=1.
\]
Moreover, for every $h\in\Z$,
\[
 \widehat f_{n,\omega}(h)
 =\widehat K_n(h)b_h(\omega)
 =\left(1-\frac{|h|}{n}\right)_+b_h(\omega).
\]
These coefficients are measurable in $\omega$.
By Parseval's identity on $\R/T\Z$,
\[
 \|f_{n,\omega}\|_{L^2(m)}^2
 =\sum_{h\in\Z}|\widehat f_{n,\omega}(h)|^2
 =\sum_{\substack{h\in\Z\\|h|<n}}
 \left(1-\frac{|h|}{n}\right)^2|b_h(\omega)|^2
 \le Z_\omega.
\]

Since $p=1-1/r$, we have
\[
 \frac1r=\frac{1-2p}{1}+\frac{2p}{2}.
\]
Interpolation between $L^1(m)$ and $L^2(m)$ gives
\[
 \|f_{n,\omega}\|_{L^r(m)}
 \le\|f_{n,\omega}\|_{L^1(m)}^{1-2p}
     \|f_{n,\omega}\|_{L^2(m)}^{2p}
 \le Z_\omega^p.
\]
For $r=2$, the same bound follows directly from
Parseval's identity.

Since $\mu_{\lambda,v}=\E\nu_\omega$, Minkowski's
integral inequality yields
\[
 \|K_n*\mu_{\lambda,v}\|_{L^r(m)}
 =\|\E f_{n,\omega}\|_{L^r(m)}
 \le\E\|f_{n,\omega}\|_{L^r(m)}
 \le\E Z_\omega^p<\infty.
\]
The bound is independent of $n$.

Since $1<r\le2$, there exist a subsequence $(n_k)_{k\ge1}$
and a function $F\in L^r(m)$ such that
\[
 K_{n_k}*\mu_{\lambda,v}\rightharpoonup F
 \quad\text{in }L^r(m).
\]
For every $\phi\in C(\R/T\Z)$, the approximation property
of the Fej\'er kernels gives
\[
 \int_{[0,T)}\phi F\,dm
 =\lim_{k\to\infty}
 \int_{[0,T)}\phi(K_{n_k}*\mu_{\lambda,v})\,dm
 =\int_{[0,T)}\phi\,d\mu_{\lambda,v}.
\]
Thus $d\mu_{\lambda,v}=F\,dm$ on $\R/T\Z$.
By weak lower semicontinuity,
\[
 \|F\|_{L^r(m)}\le\E Z_\omega^p.
\]

Since $\operatorname{supp}\mu_{\lambda,v}
\subset[0,L_*]\subset[0,T)$, the density on $\R$ is
\[
 f(x)=
 \begin{cases}
 F(x)/T,&0\le x<T,\\
 0,&x\notin[0,T).
 \end{cases}
\]
Consequently,
\[
 \|f\|_{L^r(\R)}
 =T^{1/r-1}\|F\|_{L^r(m)}
 \le T^{1/r-1}\E Z_\omega^p<\infty.
\]
\end{proof}

\subsection{Grouping values of comparable probability}

Galicer, Saglietti, Shmerkin and Yavicoli
\cite[Lemma~6.6 and (55)]{GSSY} condition on the number of
occurrences of each symbol in a block. For two symbols see
Saglietti, Shmerkin and Solomyak \cite[Section~1.2]{SSS}.
In our setting two words with different numbers of ones can have
the same value. We first add the probabilities of all words with
that value. We then group values by the size of the resulting mass.

We fix a block length $b\ge1$. Let $p_b=p_{b,v}$ be the distribution of
$S_b^\beta$ in the Introduction. For $x\in\operatorname{supp}p_b$ put
\begin{equation}\label{eq:mass-label}
 i(x)=\lfloor-\log p_b(x)\rfloor,\qquad
 B(i)=\{x\in\operatorname{supp}p_b:i(x)=i\}.
\end{equation}
We write $\mathcal I_b$ for the indices $i$ with $B(i)\ne\varnothing$.
A word $z\in\{0,1\}^b$ has label $i$ if
$S_b^\beta(z)\in B(i)$. Let $\pi$ be the law of
$i(S_b^\beta)$. Then
\[
 \pi_i=\Prob(S_b^\beta\in B(i))
      =\sum_{x\in B(i)}p_b(x),\qquad i\in\mathcal I_b.
\]

Given $i\in\mathcal I_b$, we choose $z\in\{0,1\}^b$ with probability
\[
 \frac{\mathsf p(z)}{\pi_i}\ind_{\{S_b^\beta(z)\in B(i)\}} .
\]
For fair digits, Kittle and Kogler \cite[Section~3.2]{KKEntropy}
use the same mass label and redraw the entire block with small
probability. Here we independently replace each digit of $z$
with probability $\delta_0\in(0,1)$ by a fresh digit of bias $v$.
We write $P_i$ for the law of the resulting word.
The replacement allows us to use
Lemma~\ref{lem:reserve}. Before replacement, averaging over $i$ gives each word $z$
probability $\mathsf p(z)$. Replacing digits preserves these
probabilities, so
\[
 \sum_{i\in\mathcal I_b}\pi_i P_i(z)=\mathsf p(z)
 \qquad(z\in\{0,1\}^b).
\]
For independent labels $\omega_j\sim\pi$, the measures $\nu_\omega$
of Section~\ref{sec:square} therefore satisfy
$\E\nu_\omega=\mu_{\lambda,v}$.

\begin{lemma}\label{lem:bins}
We take $\beta,\lambda,v$ as in Theorem~\ref{thm:B}. Let $1<r\le2$ and
$p=1-1/r$. Suppose $h_r(v)>\chi=\log\beta$. For the labels in
\eqref{eq:mass-label} and the factors $A_i$ in \eqref{eq:factor}
formed from $P_i$, there exist an integer $b\ge1$ and
$\delta_0,\eta\in(0,1)$ such that
\begin{equation}\label{eq:c}
        c=\sum_{i\in\mathcal I_b}\pi_i A_i^p<1 .
\end{equation}
\end{lemma}
\begin{proof}
Let $N_i=|B(i)|$ and $J_b=|\mathcal I_b|$. Before replacement, let $Z,Z'$ be independent with
$\Prob(Z=x)=\Prob(Z'=x)=p_b(x)/\pi_i$ for $x\in B(i)$. Then
\[
 \bar m_i=\Prob(Z=Z')
 =\sum_{x\in B(i)}\left(\frac{p_b(x)}{\pi_i}\right)^2.
\]
Every word has probability at least $\min(v,1-v)^b$. Thus $J_b=O_v(1+b)$.
By \eqref{eq:mass-label}, the masses in $B(i)$ differ by a factor of at most $e$.
Hence
\[
 \bar m_i\le\max_{x\in B(i)}\frac{p_b(x)}{\pi_i}\le\frac e{N_i}.
\]
H\"older's inequality on $B(i)$ gives
\[
 \pi_i N_i^{-p}\le\left(\sum_{x\in B(i)}p_b(x)^r\right)^{1/r}.
\]
Applying H\"older's inequality to the sum over $i$ and using
\eqref{eq:split} gives
\[
 \sum_{i\in\mathcal I_b}\pi_i(B_b\beta^b\bar m_i)^p
 \le (e B_b J_b)^p e^{p(b\chi-H_r(p_b))}
 \le (e B_b J_b)^p e^{-p b(h_r(v)-\chi)}.
\]
The bound $B_b$ of Lemma~\ref{lem:split} grows at most polynomially.
Since $h_r(v)>\chi$, the last expression tends to zero. We fix $b$ so that it is
less than one. For this $b$,
\[
 \lim_{\delta_0,\eta\to0}\sum_{i\in\mathcal I_b}\pi_i A_i^p
 =\sum_{i\in\mathcal I_b}\pi_i(B_b\beta^b\bar m_i)^p<1.
\]
We choose $\delta_0,\eta>0$ small enough to obtain \eqref{eq:c}.
\end{proof}

\subsection{Changing the probabilities of groups of labels}

In \eqref{eq:rowinput} we need to bound
\[
 \E_\pi\left[\left(\sum_{x\in\mathcal X}W_\Omega(x)\right)^p\right].
\] 
By \eqref{eq:c}, we have $\E_\pi A_i^p<1$. To obtain
$\E_\varpi A_w\le1$ as required in \eqref{eq:admissible},
we reduce the weights of the words $w$ with $A_w>1$ and
then normalize.

More generally, take $0<p<1$ with $c$ as in \eqref{eq:c}, and put
$\kappa=-b^{-1}\log c$. We choose an integer $\ell\ge1$ with
$c^\ell\le1/2$. A group of length $L=b\ell$ has a word of labels
$w\in\mathcal I_b^\ell$. With $A_w$ as in \eqref{eq:admissible}, we put
\[
 \pi_w=\prod_{j=0}^{\ell-1}\pi_{w_j},\qquad
 R_w=\max(1,A_w).
\]
The new probability $\varpi$ on such words is given by
\begin{equation}\label{eq:group-law}
 q_w=\pi_w R_w^{p-1},\qquad U=\sum_{w\in\mathcal I_b^\ell} q_w,\qquad
 \varpi_w=q_w/U .
\end{equation}
For $y\in\R^L$ we use the product $g_w$ of Section~\ref{sec:dimension}
and write
\begin{equation}\label{eq:group-F}
 \bar F(y)=-\log\E_\pi g_w(y),\qquad F(y)=-\log\E_\varpi g_w(y),\qquad
 E(y)=\sum_{t=0}^{L-1}\dist(y_t,\Z)^2.
\end{equation}

\begin{lemma}\label{lem:tilt}
Let $0<p<1$ and $0<c<1$ satisfy \eqref{eq:c} and put
$\kappa=-b^{-1}\log c$. We take $L=b\ell$ with $c^\ell\le1/2$.
Let $\varpi$ be the law in \eqref{eq:group-law}.
\begin{enumerate}[label=\textup{(\roman*)}]
\item The law $\varpi$ satisfies \eqref{eq:admissible}.
\item Among independent groups of length $L$ with law $\pi^{\otimes\ell}$,
choose $s$ groups before observing the labels. Change their law to
$\varpi$, preserving independence between groups. We write
$\E_{\rm changed}$ for expectation under the resulting law.
For every nonnegative function $Y$ of the labels,
\begin{equation}\label{eq:tilt}
 \E_\pi Y^p\le\exp(s e^{-\kappa L})\big(\E_{\rm changed}Y\big)^p .
\end{equation}
\item There is a constant $C$ independent of $L$ such that for every
$y\in\R^L$ the functions in \eqref{eq:group-F} satisfy
\begin{equation}\label{eq:dist}
 0\le F,\bar F\le CE(y),\qquad
 F-\bar F\le e^{-\kappa L}\big(e^{CE(y)}-1\big).
\end{equation}
\end{enumerate}
\end{lemma}
\begin{proof}
\emph{(i)} Independence gives $\E_\pi A_w^p=c^\ell=e^{-\kappa L}$.
Since $q_w=\pi_w$ for $A_w\le1$ and $q_w\le\pi_w$ everywhere,
\[
 1-c^\ell\le1-\Prob_\pi(A_w>1)\le U\le1.
\]
Now $q_w A_w\le\pi_w A_w^p$. Thus
$\E_\varpi A_w\le c^\ell/U\le1$.

\emph{(ii)} In each of the $s$ chosen groups we use
\[
 \pi_w=q_w^p(\pi_w R_w^p)^{1-p},\qquad
 \sum_{w\in\mathcal I_b^\ell}\pi_w R_w^p\le1+c^\ell .
\]
We use the original probability in both factors in the other groups.
H\"older's inequality gives
\[
 \E_\pi Y^p\le U^{sp}\big(\E_{\rm changed}Y\big)^p
                   (1+c^\ell)^{s(1-p)}.
\]
Since $U\le1$ and $\log(1+c^\ell)\le e^{-\kappa L}$, this proves
\eqref{eq:tilt}.

\emph{(iii)} Each $-\log g_i$ has bounded second derivatives.
Its value and gradient vanish at integer vectors.
Taylor's formula on each block gives $e^{-CE(y)}\le g_w(y)\le1$.
This yields the first bound in \eqref{eq:dist}. For the second, we use
$\pi_w-q_w\ge0$ to obtain
\[
 \frac{\E_\pi g_w(y)}{\E_\varpi g_w(y)}
 =U+\frac{\sum_{w\in\mathcal I_b^\ell}(\pi_w-q_w)g_w(y)}
             {\E_\varpi g_w(y)}
 \le1+(1-U)(e^{CE(y)}-1).
\]
We take logarithms and use $1-U\le e^{-\kappa L}$ and $\log(1+x)\le x$ for $x\ge0$.
\end{proof}

\subsection{Groups on which the original law suffices}

For a group $I$ of $L$ steps let $F(I,x)$ and $\bar F(I,x)$ denote
the functions in \eqref{eq:group-F} evaluated at
$(\beta^j x)_{j\in I}$ in increasing order of $j$.
All partitions into equal intervals start at zero. For $0<\alpha<1/2$ and $L\mid W\mid N$,
a $W$-block $B$ is called \emph{dense} if
\begin{equation}\label{eq:dense}
                    \A(B,x)\ge\alpha W .
\end{equation}
Otherwise it is \emph{nondense}. We use \eqref{eq:pathcost} with $I=B$. If $\A([0,N),x)\le k$, at most
$k/(\alpha W)$ blocks are dense.

\begin{lemma}\label{lem:sparse}
We fix $(P_i)_{i\in\mathcal I_b}$ and the parameters $p,c,\kappa$
as in Lemma~\ref{lem:tilt}.
There exist $0<\alpha<1/2$ and constants $C_1,C_2$ independent of
the lengths with the following property. Let
$b\mid L_0\mid\cdots\mid L_J\mid N$, with $J\ge1$ and
$c^{L_0/b}\le1/2$. Suppose $\A([0,N),x)\le k$. For each adjacent
pair $L=L_j$, $W=L_{j+1}$, $0\le j<J$, let $B_{L,W}$ be the total
length of the $L$-groups $I$ with $\A(I,x)\ge2\alpha L$ in nondense
$W$-blocks.
\begin{enumerate}[label=\textup{(\roman*)}]
\item At least one pair satisfies $B_{L,W}\le k/(\alpha J)$.
\item For the first such pair, let $\mathcal U$ be any collection of
$L$-groups. Suppose each $I\in\mathcal U$ lies in a $W$-block $B$
with $\A(B,x)<\alpha W$. Then the functions in \eqref{eq:group-F} satisfy
\begin{equation}\label{eq:sparse}
 \sum_{I\in\mathcal U}\big(F(I,x)-\bar F(I,x)\big)
 \le C_1e^{-\kappa L/2}(k+1)+C_2 k/(\alpha J).
\end{equation}
\end{enumerate}
\end{lemma}
\begin{proof}
We choose $0<\alpha<1/2$ so that $2C_0 C\alpha<\kappa/2$, with $C_0$ the
constant in \eqref{eq:summable} and $C$ that in \eqref{eq:dist}.

\emph{(i)} For $0\le j\le J$ we put $p_j(t)=\A(I,x)/L_j$ at every step
$t$ of an $L_j$-group $I$. For $j<J$, the average of $p_j$ on each
$L_{j+1}$-block is $p_{j+1}$. Convexity of $g(u)=(u-\alpha)_+$ gives
\[
 \sum_{t\in B}g(p_j(t))\ge\sum_{t\in B}g(p_{j+1}(t))
 \qquad\text{for each }L_{j+1}\text{-block }B .
\]
If $\A(B,x)<\alpha L_{j+1}$, then for $t\in B$,
\[
 p_{j+1}(t)=\frac{\A(B,x)}{L_{j+1}}<\alpha,
 \qquad g(p_{j+1}(t))=0.
\]
On every group counted in
$B_{L_j,L_{j+1}}$, we have $g(p_j)\ge\alpha$. Summing over the blocks
and then over the scales gives
\[
 \alpha\sum_{j=0}^{J-1} B_{L_j,L_{j+1}}
 \le\sum_{t=0}^{N-1}\bigl(g(p_0(t))-g(p_J(t))\bigr)
 \le\A([0,N),x)\le k .
\]
Thus the first $j$ with $B_{L_j,L_{j+1}}\le k/(\alpha J)$ exists.
This $j$ depends only on the path, so we can choose it before
sampling $\Omega$ in \eqref{eq:W}.
\emph{(ii)} We fix this pair $(L,W)$. For each $L$-group $I$ put
$E_I=\sum_{j\in I}|z_j|^2$.
If $\A(I,x)<2\alpha L$, then $E_I\le C_0(1+2\alpha L)$ by
\eqref{eq:summable}. Thus \eqref{eq:dist} and $e^u-1\le ue^u$
for $u\ge0$ give
\[
     F(I,x)-\bar F(I,x)
         \le Ce^{C_0 C}e^{-\kappa L/2}E_I.
\]
For the other groups, $E_I\le L/4$ since $|z_j|\le1/2$.
By \eqref{eq:dist}, $F(I,x)-\bar F(I,x)\le CL/4$ there.
The total length of such groups in $\mathcal U$ is at most $B_{L,W}$.
Consequently
\[
 \sum_{I\in\mathcal U}(F(I,x)-\bar F(I,x))
       \le C_1 e^{-\kappa L/2}(k+1)+C_2 B_{L,W}.
\]
Here $\sum_{I\in\mathcal U} E_I\le C_0(k+1)$ by \eqref{eq:summable}
on $[0,N)$.
We use $B_{L,W}\le k/(\alpha J)$ from (i) to obtain \eqref{eq:sparse}.
\end{proof}

Lemma~\ref{lem:sparse} chooses lengths separately for each path. To
apply \eqref{eq:tilt} to a sum of weights, we need to change the law
on the same groups for many paths. The next section shows how to
choose intervals for this purpose.

\section{Selecting intervals and recovering \texorpdfstring{$a'_j$ and $a_{v_i}$}{the integers}}\label{sec:record}

Lemma~\ref{lem:terminal} bounds the number of rounded sequences
on a given interval when its terminal integer is fixed.
We now choose the intervals. If $\A([0,N),x)\le k$, at most $k/K$
disjoint intervals $I$ can satisfy $\A(I,x)\ge K$.
Yet a single block of length $W$ can occupy any of
$\lfloor N/W\rfloor$ positions on the grid of multiples of $W$.
We need a bound on the number of possible selections
independent of $N$.

We use the dyadic intervals of \cite[Sections~13--14]{Rational}.
For each block $B$ with $\A(B,x)\ge K$, we test successive
intervals to its right. If a test gives an interval $I$ with
$\A(I,x)<K$, Theorem~\ref{thm:annulus} helps us recover the
rounded integers near $B$. We select $B$ only if the next test
would extend beyond $N$.

\lead{Blocks and intervals.}
Assume $\Lambda>0$ in \eqref{eq:Lambda}.
Let $d$ be the degree of $\beta$ and fix $H$ as in \eqref{eq:H}.
Let $N,k,K,W$ be integers with
\[
 N\ge1,\qquad k\ge K>C_*,\qquad W\ge K,
\]
where $C_*$ is given by Lemma~\ref{lem:path}.
Consider a finite family of rows of length $N$ as in
Section~\ref{sec:paths}. Each column specifies a row and a
starting point $x$. We assume $\A([0,N),x)\le k$ for every
column, with $\A$ defined by ordinary rounding in \eqref{eq:pathcost}.

A \emph{full block} is an interval
\[
 B_a=[aW,(a+1)W)\subseteq[0,N),\qquad a\in\Z_{\ge0}.
\]
Let $\mathcal W$ be the set of full blocks. For each column $x$,
we call a block $B\in\mathcal W$ \emph{marked} if $\A(B,x)\ge K$
and denote the set of marked blocks by $\mathcal W_K(x)$.
For any selection $\mathcal S\subseteq\mathcal W_K(x)$, additivity
gives $K|\mathcal S|\le\A([0,N),x)\le k$.

\phantomsection\label{idx:cover}
For each selected block we include the $H$ preceding blocks.
We also include the last $(H+2)W$ steps. More precisely, put
\[
 \Gamma=[0,N)\cap\left(
 \bigcup_{B_a\in\mathcal S}[(a-H)W,(a+1)W)
 \,\cup\,[N-(H+2)W,N)\right).
\]
Let $[v_i,t_i)$, $1\le i\le l$, be the maximal intervals of
consecutive integers in $\Gamma$, ordered by increasing $v_i$. Then
\[
 \Gamma=\bigcup_{i=1}^l[v_i,t_i),\qquad
 0\le v_1<t_1<\cdots<v_l<t_l=N.
\]
Let $a_j=\lfloor\beta^j x+1/2\rfloor$. For $[v_i,t_i)$,
the initial integer is $a_{v_i}$ and the terminal integer is $a_{t_i}$. Put
\[
 q_i=\lceil\A([v_i,t_i),x)\rceil\quad(1\le i\le l),
 \qquad \sum_{i=1}^l q_i\le\A(\Gamma,x)+l\le k+l.
\]

\lead{Records.}
We shall partition a subset of the labelled columns into classes.
A \phantomsection\label{idx:code}\emph{record} is the data specifying
one class. Columns in different rows may have the same record.
The selection will be independent of the probability measure
on the columns. The partition may depend on this measure.

\begin{lemma}\label{lem:record}
Consider the family of rows and the parameters $N,k,K,W,H$
specified in this Section.
\begin{enumerate}[label=\textup{(\roman*)}]
\item \emph{Selection.}
For each column $x$ one can select a collection $\mathcal S(x)$
of marked blocks using only the values $\A(I,x)$, with
\[
 |\mathcal S(x)|\le k/K,\qquad
 \log\#\{\mathcal S(x):x\text{ is a column}\}\le C_H(1+k/K).
\]
Restricting the family to a subset of columns does not change
the selection for any remaining column. The associated set
$\Gamma$ satisfies
\[
 t_l=N,\qquad l\le1+k/K,\qquad |\Gamma|\le(2H+3)Wk/K.
\]
If $W\mid N$, then $\Gamma$ is a union of at most
$(H+1)k/K+H+2$ intervals in $\mathcal W$.

\item \emph{Reconstruction.}
Let $m_{\rm ann}$ be given by Theorem~\ref{thm:annulus}.
Take an integer $R$ sufficiently large and $\delta>0$
sufficiently small. Suppose that
\[
 W\ge m_{\rm ann}\bigl(\delta^2/\beta^d,1,1,2H(K-1)+1\bigr).
\]
For any probability measure on the labelled columns, a subset
of probability at least $1/2$ admits a partition into $D$ classes
with
\begin{equation}\label{eq:records}
 \log D\le C+C\sigma_R k+C_R\delta\log(2/\delta)k
                  +C_R\,\frac{k\log(2K)}{K}.
\end{equation}
Here $D$ counts the records in all rows together and
$\sigma_R\to0$ is as in Lemma~\ref{lem:list}.
The constants depend only on $\beta$ and $H$, except that
$C_R$ may also depend on $R$.

Each record determines $\mathcal S$, $\Gamma$ and $(q_i)_{i=1}^l$.
For a fixed row and record, $a_{v_1}$ is determined.
For $2\le i\le l$, the integers $a_{t_1},\ldots,a_{t_{i-1}}$
determine $a_{v_i}$. The full sequence $(a_{t_i})_{i=1}^l$
determines the column.
\end{enumerate}
\end{lemma}

Within a row, $a_N$ alone identifies the column.
What we need in Sections~\ref{sec:fraction} and~\ref{sec:concentration}
is that $a_{v_i}$ is known \emph{before} $a_{t_i}$ is chosen.
The two applications use different probability measures on the columns.

\begin{center}
\begin{tikzpicture}[box/.style={draw=ink!55,rounded corners=2pt,inner sep=5pt,
 align=center,font=\small,text width=5.9cm},
 arr/.style={-{Stealth[length=2mm]},color=ink!80}]
\node[box,text width=10.9cm,fill=sea!5] (a) at (0,0)
 {Fix a row and a record.\\ Earlier terminals determine the next starting integer.};
\node[box] (b) at (-3.55,-1.68)
 {Section~\ref{sec:fraction}\\ Give each column a weight from the Fourier product.};
\node[box] (c) at (3.55,-1.68)
 {Section~\ref{sec:concentration}\\ Give each column weight $|c_x|^2$ from a maximizing input.};
\node[box,fill=sea!5] (d) at (-3.55,-3.36)
 {Bound the conditional entropy\\ of the next terminal.};
\node[box,fill=sea!5] (e) at (3.55,-3.36)
 {Bound one operator norm\\ over all previous histories.};
\draw[arr](a.south-|b.north)--(b.north);
\draw[arr](a.south-|c.north)--(c.north);
\draw[arr](b)--(d);
\draw[arr](c)--(e);
\end{tikzpicture}
\end{center}

\begin{proof}
Steps~1--3 prove \textup{(i)}. In Steps~4 and~5 we choose a
common rounding threshold and specify the first part of the record.
For $j\in[0,N)\setminus\Gamma$, Step~6 determines $a'_{j+d}$
once $a'_0,\ldots,a'_{j+d-1}$ are known.
In Step~7 we complete the record, prove \eqref{eq:records}
and show how to recover each $a_{v_i}$ before choosing $a_{t_i}$.

\stage{Step 1. Selection by dyadic intervals}

Fix a column $x$ and let $B$ be a marked block.
For each integer $h\ge0$, let
\[
 I_h=[s_h,s_h+m_h),\qquad
 m_h=2^hW,\qquad s_h\in m_h\Z,
\]
be the unique interval containing $B$.
In particular,
\[
 B=I_0\subset I_1\subset I_2\subset\cdots.
\]

Put $G_0=H(H+2)+2$.
For an interval $I=[s,s+m)$ in this sequence, consider
the intervals
\[
 J_I=[s+m,s+2m),\qquad
 T_I=[s+2m,s+G_0m).
\]
The test at $I$ is available if $s+G_0m\le N$.
The relative positions of the three intervals are
shown below.

\begin{center}
\begin{tikzpicture}[font=\small]
\fill[sea!9] (0,0) rectangle (3,.67);
\fill[ink!8] (6,0) rectangle (12.2,.67);
\draw[ink!85] (0,0) rectangle (12.2,.67)
 (3,0)--(3,.67) (6,0)--(6,.67);
\node at (1.5,.335) {$I$};
\node at (4.5,.335) {$J_I$};
\node at (9.1,.335) {$T_I$};
\node[below] at (0,0) {$s$};
\node[below] at (3,0) {$s+m$};
\node[below] at (6,0) {$s+2m$};
\node[below] at (12.2,0) {$s+G_0m$};
\end{tikzpicture}
\end{center}

When the test is available, it succeeds if
\[
 \A(T_I,x)\ge K
\]
and fails otherwise.

Let $h(B)$ be the least integer $h\ge0$ for which
the test at $I_h$ either fails or is not available.
Such an integer exists since $m_h=2^hW\to\infty$.

We select $B$ if the test at $I_{h(B)}$ is not available.
Thus the collection of selected blocks is
\[
 \mathcal S=
 \{B:B\text{ is marked and }
 s_{h(B)}+G_0m_{h(B)}>N\}.
\]
For each $0\le h<h(B)$, the test at $I_h$ succeeds.

Let $\mathcal B$ be the collection of maximal intervals
among the intervals $I_{h(B)}$ at which the test fails.
Since any two dyadic intervals are either disjoint or
nested, the intervals in $\mathcal B$ are pairwise disjoint.

We claim that no $I\in\mathcal B$ contains a selected block.
Indeed, let $I=[s,s+m)\in\mathcal B$ and let $B\subset I$
be a marked block. For every $I_h\subseteq I$, we have
\[
 s_h+G_0m_h\le s+G_0m\le N.
\]
Thus all tests up to and including the test at $I$
are available. Since the test at $I$ fails, $B$ is
not selected.

Conversely, each $B\in\mathcal W_K(x)\setminus\mathcal S$
is contained in some $I\in\mathcal B$.

Each interval in $\mathcal B$ contains at least one
marked block. Since the marked blocks are pairwise
disjoint and $\A([0,N),x)\le k$, we obtain
\[
 |\mathcal S|,\ |\mathcal B|
 \le M:=\left\lfloor\frac{k}{K}\right\rfloor.
\]

\stage{Step 2. Counting the successful tests}
Put $n_*=\lfloor\A([0,N),x)/K\rfloor\le M$.
For $1\le a\le n_*$ let $i_a$ be the least $i$ with
$\A([0,i+1),x)\ge aK$. Thus
\[
            \A([0,i_a),x)<aK\le\A([0,i_a+1),x).
\]
Since $K>C_*$, the one-step bound of Lemma~\ref{lem:path} makes the
positions $i_1,\ldots,i_{n_*}$ distinct. If $I=[s,t)$ satisfies $\A(I,x)\ge K$, choose the least
multiple $aK$ strictly greater than $\A([0,s),x)$. Then
\[
 \A([0,s),x)<aK\le\A([0,t),x),\qquad i_a\in I.
\]

Let $\mathcal D$ be the set of distinct intervals $I_h$ with
$0\le h<h(B)$ as $B$ ranges over all marked blocks.
For $1\le a<n_*$, put $\Delta_a=[i_a,i_{a+1})$.

Each $I=[s,s+m)\in\mathcal D$ contains a marked block and passes
the test. Hence $\A(I,x)\ge K$ and $\A(T_I,x)\ge K$.
Choose $i_b\in I$ and $i_c\in T_I$. The intervals $\Delta_a$
with $b\le a<c$ cover $J_I=[s+m,s+2m)$ and each has length
less than $G_0m$. Since the $\Delta_a$ are disjoint,
\[
 1=\sum_{\substack{1\le a<n_*\\|\Delta_a|<G_0m}}
       \frac{|\Delta_a\cap J_I|}{m}.
\]
We sum over $I\in\mathcal D$. For each fixed $m$, the gaps
$J_I$ are disjoint. Thus a given $\Delta_a$ of length $g$
contributes at most
\[
 \sum_{\substack{h\ge0\\2^hW>g/G_0}}
       \frac{g}{2^hW}\le 2G_0 .
\]
There are at most $M-1$ intervals $\Delta_a$, so
$|\mathcal D|\le A_*:=2G_0(M-1)$. We also need
\[
             \sum_{I\in\mathcal B}\log_2(|I|/W)\le A_* .
\]
Indeed, for each $I\in\mathcal B$ choose one chain of intervals that
stopped at $I$. All its preceding tests succeeded, and the chosen
chains are disjoint.

\stage{Step 3. Counting the selected sets}

For each selected block $B\in\mathcal S$, consider
the nested intervals
\[
 B=I_0(B)\subset I_1(B)\subset\cdots
 \subset I_{h(B)}(B)
\]
defined in Step~1.
Since the tests at $I_h(B)$ succeed for
$0\le h<h(B)$, Step~2 gives $h(B)\le A_*$.

Write $I_{h(B)}(B)=[s,s+m)$, where $m=2^{h(B)}W$.
By the definition of $\mathcal S$,
\[
 s<N<s+G_0m,\qquad s/m\in\Z.
\]
Hence
\[
 \frac{N}{m}-G_0<\frac{s}{m}<\frac{N}{m}.
\]
For each fixed $m$, there are at most $G_0$ possible
values of $s$. Consequently, the collection
\[
 \{I_{h(B)}(B):B\in\mathcal S\}
\]
has at most $2^{G_0(A_*+1)}$ possible values.

We next count the possible intervals of smaller lengths.
Each interval $I=[s,s+m)$ with $m>W$ is the disjoint
union of its two halves
\[
 [s,s+m/2),\qquad [s+m/2,s+m).
\]
If $I=I_h(B)$ for some $B\in\mathcal S$ and $h\ge1$,
at least one of these halves is an interval at which
the test succeeds.

Distinct dyadic intervals have distinct halves.
By Step~2, there are at most $A_*$ distinct intervals
of length greater than $W$ in the nested families
associated with the selected blocks.
For each such interval, there are at most three
nonempty choices of its two halves.

Thus, for a fixed collection of the intervals
$I_{h(B)}(B)$, there are at most $4^{A_*}$ possible
families of nested intervals.
The intervals of length $W$ determine $\mathcal S$.
Therefore
\[
 \log\#\{\text{possible sets }\mathcal S\}
 \le\bigl(G_0(A_*+1)+2A_*\bigr)\log 2
 \le C_H(1+k/K).
\]

The selection depends only on the quantities $\A(I,x)$
for the given column $x$. Hence it is unchanged when
the family is restricted to a subset of columns.

Finally, each selected block contributes an interval
of length at most $(H+1)W$ to $\Gamma$.
Since $|\mathcal S|\le k/K$, we have
\[
 l\le1+|\mathcal S|\le1+\frac{k}{K}
\]
and
\[
 |\Gamma|
 \le(H+1)W|\mathcal S|+(H+2)W
 \le(2H+3)W\frac{k}{K}.
\]
If $W\mid N$, all endpoints are multiples of $W$.
Thus $\Gamma$ is a union of at most
$(H+1)k/K+H+2$ full blocks.
This proves \textup{(i)}.

\stage{Step 4. Choosing a common rounding threshold}

Fix a probability measure on the labelled columns.
For $u\in[1/2,3/5]$, put
\[
 a'_j=[\beta^j x]_u,\qquad
 e'_j=\sum_{i=0}^d u_i a'_{j+i}.
\]
For each column $x$, define
\[
 V_u(x)=
 \{0\le j<N:
 \dist(\beta^{j+d}x,u+\Z)\le\delta^2\}.
\]

We first choose a common threshold $u$ for which
$|V_u(x)|\le\delta k$ on a set of probability
at least $1/2$.

Let $0<\delta<1/10$. If $j\in V_u(x)$, then
\[
 |z_{j+d}|
 =\dist(\beta^{j+d}x,\Z)
 \ge\frac25-\delta^2>\frac13.
\]
By \eqref{eq:summable},
\[
 \#\{0\le j<N:|z_{j+d}|\ge1/3\}
 \le9\sum_{i=0}^{N+d-1}|z_i|^2
 \le C(k+1).
\]
On the other hand, for every $y\in\R$,
\[
 \int_{1/2}^{3/5}
 \ind_{\{\dist(y,u+\Z)\le\delta^2\}}\,du
 \le2\delta^2.
\]
Consequently,
\[
 10\int_{1/2}^{3/5}|V_u(x)|\,du
 \le C\delta^2(k+1).
\]
Taking expectation over the columns gives
\[
 10\int_{1/2}^{3/5}\E|V_u(x)|\,du
 \le C\delta^2(k+1).
\]
Hence there exists $u\in[1/2,3/5]$ such that
\[
 \E|V_u(x)|\le C\delta^2(k+1).
\]
By Markov's inequality,
\[
 \Prob\{|V_u(x)|>\delta k\}
 \le C\delta\frac{k+1}{k}\le\frac12
\]
for sufficiently small $\delta$.

Fix this $u$ for all rows and restrict attention to
the columns satisfying $|V_u(x)|\le\delta k$.

In addition to $\mathcal S$, the record contains
the integer vector
\[
 \bigl(a'_j-\lfloor\beta^j a_0\rfloor\bigr)_{0\le j<d}
\]
and the list $\mathcal U_R$ of Lemma~\ref{lem:list}
of length $B_{\rm rank}(k+1)$.
Since $|x-a_0|\le1/2$, the integer vector has at most
$C_\beta$ possible values.
By Lemma~\ref{lem:list}, the number of possible lists
is at most
\[
 \exp\bigl(C\sigma_R(k+1)\bigr).
\]

Let $I_R$ be the set in \eqref{eq:rankrule} for the path
$(a'_j)$, and let $\rho_j$ be the rank of $j\in I_R$.
We include in the record the pairs
\[
 (\rho_j,e'_j)\qquad(j\in V_u(x)\cap I_R),
\]
including those with $e'_j=0$.

By Lemma~\ref{lem:rank}, the number of ranks is at most
\[
 U=B_{\rm rank}(R+1)(k+1).
\]
Since $|e'_j|\le\sum_{i=0}^d|u_i|$, each $e'_j$
has at most
\[
 Q=1+2\sum_{i=0}^d|u_i|
\]
possible values.
As $|V_u(x)|\le\delta k$, the number of possible
collections of pairs is at most
\[
 \sum_{a=0}^{\lfloor\delta k\rfloor}\binom Ua Q^a
 \le\delta^{-\delta k}
 \sum_{a=0}^U\binom Ua(Q\delta)^a
 =\delta^{-\delta k}(1+Q\delta)^U.
\]
Taking logarithms and using $\log(1+t)\le t$, we obtain
\[
 \delta k\log(1/\delta)+UQ\delta
 \le C_R\delta\log(2/\delta)k.
\]
Together with the estimates for the initial integer vector
and $\mathcal U_R$, this gives the first three terms
on the right-hand side of \eqref{eq:records}.

\stage{Step 5. Determining the intervals in $\mathcal B$}

For each $I=[s,s+m)\in\mathcal B$, put
\[
 I^+=[s-HW,s+m)\cap[0,N).
\]
Suppose that $I^+$ contains a step with a rank.
Let $j$ be the least such index and let $\rho_j$ be
its rank. Associate with $I$ the triple
\[
 \left(\rho_j,\ \log_2\frac{m}{W},\
 \frac{s}{m}-\left\lfloor\frac{j}{m}\right\rfloor\right).
\]
Since $s-HW\le j<s+m$ and $m\ge W$, we have
\[
 0\le\frac{s}{m}-\left\lfloor\frac{j}{m}\right\rfloor
 \le H.
\]
We omit the intervals for which $I^+$ contains no
step with a rank.

The intervals $I^+$ need not be disjoint.
Thus distinct intervals may have the same first
coordinate. Arrange the triples in lexicographic order.

Recall that $|\mathcal B|\le M$ and
\[
 \sum_{I\in\mathcal B}\log_2\frac{|I|}{W}\le A_*.
\]
If there are fewer than $M$ triples, insert copies
of $(0,0,0)$ at the beginning. This causes no ambiguity,
since the ranks start at $1$.

The first coordinates form a nondecreasing sequence
of integers in $[0,U]$. The second coordinates are
nonnegative integers with sum at most $A_*$.
Each third coordinate belongs to $\{0,\ldots,H\}$.
Hence the number of possible sequences of triples
is at most
\[
 \binom{U+M}{M}\binom{A_*+M}{M}(H+1)^M.
\]
Since $U=B_{\rm rank}(R+1)(k+1)$,
$A_*\le2G_0M$ and $k<2MK$, we obtain
\[
 \log\left(
 \binom{U+M}{M}\binom{A_*+M}{M}(H+1)^M
 \right)
 \le C_R\frac{k\log(2K)}{K}.
\]

\stage{Step 6. Determination of the shifted integers
outside $\Gamma$}

Let $x$ and $\widetilde x$ belong to the same row and
have the same data specified in Steps~1--5.
Suppose that $j\notin\Gamma$ and
\[
 a'_i(x)=a'_i(\widetilde x)
 \qquad(0\le i\le j+d-1).
\]
We claim that
\[
 a'_{j+d}(x)=a'_{j+d}(\widetilde x).
\]

By \eqref{eq:rankrule}, the two paths have the same
ranks up to and including step $j$.
If $j\in\act$ and $D_j>R$, Lemma~\ref{lem:list} gives
\[
 e'_j(x)=e'_j(\widetilde x).
\]
The same equality holds if $j$ has a rank and
\[
 \dist(\beta^{j+d}x,u+\Z)\le\delta^2,
\]
since the rank and the corresponding error are included
in the record of Step~4.
In either case, the claim follows from \eqref{eq:recoverlabel}.

It remains to consider the case where $j$ has a rank and
\[
 \min\bigl\{
 \dist(\beta^{j+d}x,u+\Z),
 \dist(\beta^{j+d}\widetilde x,u+\Z)
 \bigr\}>\delta^2.
\]

Recall the triples introduced in Step~5.
For a triple $(\rho_{j_0},h,b_0)$ with $j_0\le j$,
the corresponding interval $I=[s,s+m)$ is determined by
\[
 m=2^hW,\qquad
 s=m\left(\left\lfloor\frac{j_0}{m}\right\rfloor+b_0\right).
\]
Since $j$ has a rank, every interval $I\in\mathcal B$
with $j\in I^+$ has its first ranked step in $I^+$
at some $j_0\le j$.
Thus the two paths have the same intervals
$I\in\mathcal B$ satisfying $j\in I^+$.

We shall choose an integer $r\ge W$ such that
$j+Hr\le N$ and
\[
 \#\{i\in[j+r,j+Hr):e_i(y)\ne0\}
 \le H(K-1)
 \qquad(y\in\{x,\widetilde x\}).
\]

\medskip
\noindent
\emph{Case 1.} Suppose that $j\in I^+$ for some
$I=[s,s+m)\in\mathcal B$.

Take $r=(H+2)m$. Since $s-HW\le j<s+m$,
\[
 j+r\ge s-HW+(H+2)m\ge s+2m,
\]
and
\[
 j+Hr<s+(G_0-1)m.
\]
Consequently,
\[
 [j+r,j+Hr)\subset[s+2m,s+G_0m)\subset[0,N).
\]
The test at $I$ fails for both paths. Hence
\[
 \A([j+r,j+Hr),y)<K
 \qquad(y\in\{x,\widetilde x\}).
\]
By \eqref{eq:pathcost}, each path has at most $K-1$
nonzero ordinary errors in this interval.

\medskip
\noindent
\emph{Case 2.} Suppose that $j\notin I^+$ for every
$I\in\mathcal B$.

Take $r=W$. Since $j\notin\Gamma$, we have
\[
 j<N-(H+2)W.
\]
Every block $B_a$ meeting $[j+W,j+HW)$ is therefore
a full block and satisfies
\[
 j<aW<j+HW.
\]
If $B_a$ were selected, then
\[
 j\in[(a-H)W,(a+1)W)\subseteq\Gamma,
\]
where the interval is restricted to $[0,N)$.
If $B_a$ were marked but not selected, Step~1 would give
an interval $I\in\mathcal B$ containing $B_a$,
and hence $j\in I^+$.

Both possibilities are excluded. Thus
\[
 \A(B_a,y)<K
 \qquad(y\in\{x,\widetilde x\})
\]
for every such block $B_a$.
Since at most $H$ full blocks meet $[j+W,j+HW)$,
each path has at most $H(K-1)$ nonzero ordinary errors
in this interval.

\medskip

In both cases, put
\[
 y=\beta^j(x-\widetilde x),\qquad
 c_a=a_{j+a}(x)-a_{j+a}(\widetilde x)
 \quad(r\le a\le Hr+d-1).
\]
By ordinary rounding,
\[
 |c_a-\beta^a y|\le1
 \qquad(r\le a\le Hr+d-1).
\]
Moreover, by \eqref{eq:patherror},
\[
 \sum_{i=0}^d u_i c_{a+i}
 =e_{j+a}(x)-e_{j+a}(\widetilde x)
 \qquad(r\le a<Hr).
\]
It follows that
\[
 \#\left\{a\in[r,Hr):
 \sum_{i=0}^d u_i c_{a+i}\ne0\right\}
 \le2H(K-1).
\]

Since $a'_j(x)=a'_j(\widetilde x)$, we have $|y|<1$.
If $|y|\ge\delta^2/\beta^d$, then
Theorem~\ref{thm:annulus}, together with
\[
 r\ge W\ge
 m_{\rm ann}\bigl(\delta^2/\beta^d,1,1,2H(K-1)+1\bigr),
\]
would give
\[
 \#\left\{a\in[r,Hr):
 \sum_{i=0}^d u_i c_{a+i}\ne0\right\}
 \ge2H(K-1)+1,
\]
a contradiction. Therefore
\[
 |\beta^{j+d}x-\beta^{j+d}\widetilde x|
 =\beta^d|y|<\delta^2.
\]
Since both $\beta^{j+d}x$ and
$\beta^{j+d}\widetilde x$ have distance greater than
$\delta^2$ from $u+\Z$, we conclude that
\[
 a'_{j+d}(x)=a'_{j+d}(\widetilde x).
\]

\stage{Step 7. Recovering $a'_{v_i},\ldots,a'_{t_i+d-1}$}

For each $1\le i\le l$, recall that
\[
 q_i=\left\lceil\A([v_i,t_i),x)\right\rceil.
\]
Since $1/2\le u\le3/5$, we have
\[
 a_{v_i}-a'_{v_i}\in\{0,1\}.
\]

Fix the ordinary rounded integers $a_{v_i}$ and $a_{t_i}$.
Consider all $y\in\R$ satisfying
\[
 \lfloor\beta^{v_i}y+1/2\rfloor=a_{v_i},\qquad
 \lfloor\beta^{t_i}y+1/2\rfloor=a_{t_i},
 \qquad \A([v_i,t_i),y)\le q_i.
\]
By Lemma~\ref{lem:terminal}, there are at most
$C(q_i+1)$ distinct sequences
\[
 \bigl([\beta^j y]_u\bigr)_{v_i\le j<t_i+d}.
\]
Arrange these sequences in lexicographic order.
Let $n_i$ be the index of the sequence corresponding to $x$.
Thus
\[
 1\le n_i\le C(q_i+1).
\]
In addition to the data in Steps~4 and~5, the record
contains the triples
\[
 \bigl(q_i,a_{v_i}-a'_{v_i},n_i\bigr)
 \qquad(1\le i\le l).
\]

Since $q_1,\ldots,q_l$ are nonnegative integers and
\[
 \sum_{i=1}^l q_i\le k+l,
\]
there are at most $\binom{k+2l}{l}$ possible tuples
$(q_1,\ldots,q_l)$.
For each fixed tuple, the number of possible choices
of the remaining entries is at most
\[
 \prod_{i=1}^l 2C(q_i+1)
 \le\left(2C\left(2+\frac{k}{l}\right)\right)^l,
\]
by the arithmetic--geometric mean inequality.

Consequently, the logarithm of the number of possible
collections of triples is at most
\[
 \log\binom{k+2l}{l}
 +l\log\left(2C\left(2+\frac{k}{l}\right)\right)
 \le Cl\log\left(2+\frac{k}{l}\right).
\]
Since $l\le1+k/K\le2k/K$ and the function
$t\mapsto t\log(2+k/t)$ is increasing on $(0,\infty)$,
\[
 Cl\log\left(2+\frac{k}{l}\right)
 \le C\frac{k\log(2K)}{K}.
\]
Combining this estimate with Steps~3--5 gives
\eqref{eq:records}.

It remains to prove the reconstruction property.
Fix a row and a record.
We show by induction on $i$ that
\[
 a_{t_1},\ldots,a_{t_{i-1}}
 \quad\text{determine}\quad a_{v_i}
 \qquad(1\le i\le l).
\]

The row determines $a_0$.
Hence the integer vector in Step~4 determines
$a'_0,\ldots,a'_{d-1}$.
Applying Step~6 successively for $0\le j<v_1$,
we obtain
\[
 a'_0,\ldots,a'_{v_1+d-1}.
\]
Since $a_{v_1}-a'_{v_1}$ is part of the record,
$a_{v_1}$ is determined.

Suppose that $a_{t_1},\ldots,a_{t_{i-1}}$ determine
$a_{v_i}$ and all shifted integers up to $v_i+d-1$.
Given $a_{t_i}$, the integers
\[
 a_{v_i},\qquad a_{t_i},\qquad q_i,\qquad n_i
\]
determine the sequence
\[
 a'_{v_i},\ldots,a'_{t_i+d-1}.
\]
By \eqref{eq:patherror}, the shifted errors
$e'_j$ for $v_i\le j<t_i$ are also determined.

The ranks and the positions in $\mathcal U_R$
are computed using the original length $N$.
They are therefore determined up to step $t_i-1$.

If $i<l$, applying Step~6 for $t_i\le j<v_{i+1}$
gives all shifted integers up to $v_{i+1}+d-1$.
Since $a_{v_{i+1}}-a'_{v_{i+1}}$ is part of the record,
$a_{v_{i+1}}$ is determined.
This completes the induction.

Finally, $t_l=N$, and distinct columns in the same row
have distinct terminal integers $a_N$.
Thus $(a_{t_i})_{i=1}^l$ determines the column.
\end{proof}

\section{A fractional moment for one row}\label{sec:fraction}

Changing the law on every group in Lemma~\ref{lem:tilt} would
introduce the factor $\exp((N/L)e^{-\kappa L})$, even if every path
had small cost. Let $\Gamma$ be as in Lemma~\ref{lem:record}.
We replace $\pi_w$ by $\varpi_w$ only for $L$-groups in $W$-blocks
$B$ with $B\subseteq\Gamma$ and $\A(B,x)\ge\alpha W$. Lemma~\ref{lem:sparse}
controls the remaining blocks in $\Gamma$. After averaging over
the labels we can omit all factors outside $\Gamma$. This gives \eqref{eq:rowinput}, which Lemma~\ref{lem:circle}
uses to prove \eqref{eq:circle}.

\begin{proposition}\label{prop:fraction}
Assume $\Lambda>0$ as in Section~\ref{sec:depth}. We use the independent
labels of \eqref{eq:mass-label} with law $\pi$, in the reversed order
of \eqref{eq:W}. We fix the block length $b$, the laws $P_i$ and
$\eta\in(0,1)$ in \eqref{eq:positive}. Suppose $0<p<1$ and
$c=\sum_{i\in\mathcal I_b}\pi_i A_i^p<1$, with $A_i$ from
\eqref{eq:factor}. For every $\zeta>0$ there are integers
$J\ge1$ and $b\mid L_0\mid\cdots\mid L_J$, and a constant $C_\zeta$,
such that whenever $L_J\mid N$ we have
\[
 \frac1p\log\E_\pi\left[\left(\sum_{x\in\mathcal X}
                    W_\Omega(x)\right)^p\right]
 \le \zeta k+C_\zeta .
\]
Here $\mathcal X$ is any nonempty finite deterministic row with common $a_0$ and
distinct $a_N$, and $k\ge0$ is any integer with
$\A([0,N),x)\le k$ for every $x\in\mathcal X$.
The lengths and the constant are independent of the row, its starting
integer, $k$ and $N$.
\end{proposition}

\begin{proof}
We divide the columns into classes.
For all columns in the same class, we replace $\pi_w$
by $\varpi_w$ on exactly the same intervals
$[jL,(j+1)L)$.
Within each class we estimate a weighted sum using the conditional
entropies of $a_{t_1}(X),\ldots,a_{t_l}(X)$.

\stage{Step 1. Partition of the row}
We take $0<\alpha<1/2$ as in Lemma~\ref{lem:sparse} and set
$\kappa=-b^{-1}\log c$. Suppose for now that $c^{L_0/b}\le1/2$.
For each column, we choose the first pair $L=L_j$, $W=L_{j+1}$ in
Lemma~\ref{lem:sparse}(i). We fix $H$ as in \eqref{eq:H} and
$R,\delta$ as in Lemma~\ref{lem:record}. For each pair we take an
integer threshold $K=K_j>C_*$ satisfying
\[
 K\le\alpha W,\qquad
 W\ge m_{\rm ann}(\delta^2/\beta^d,1,1,2H(K-1)+1).
\]
We shall choose these parameters at the end.  We first assume
$k\ge\max_{0\le j<J}K_j$.

Two columns belong to the same class if they give the same triple
\[
 (L,W),\qquad \mathcal S,\qquad
 \{B\subseteq\Gamma:B\text{ is a dense }W\text{-block}\}.
\]
Here $\mathcal S$ is the set in Lemma~\ref{lem:record}(i).
It determines $\Gamma$ without any probability law on the columns.
The threshold for marking a block is $K$. The threshold for density is
$\alpha W\ge K$. We check density on every $W$-block of $\Gamma$,
including the predecessors and the final blocks.

\stage{Step 2. Changing the probability within a class}
We fix a nonempty class $\mathcal C$. Fix $x\in\mathcal C$. For each $L$-group $I$, let $B$ be the
$W$-block containing $I$. We replace $\pi_w$ by $\varpi_w$ on $I$
if and only if
\[
 B\subseteq\Gamma\quad\text{and}\quad \A(B,x)\ge\alpha W.
\]
Hence the number of changed groups is
at most $(W/L)k/(\alpha W)=k/(\alpha L)$. They are fixed before
sampling the labels. Lemma~\ref{lem:tilt}(ii) therefore applies to
$Y=\sum_{x\in\mathcal C}W_\Omega(x)$.

By independence the expectation of $W_\Omega(x)$ is a product.
Group $I$ contributes $e^{-F(I,x)}$ if its law changed and
$e^{-\bar F(I,x)}$ otherwise. We drop the factors outside $\Gamma$,
each at most one. If $B\cap\Gamma=\varnothing$, we need not check whether
$\A(B,x)\ge\alpha W$.
For any union $B$ of whole groups  we put
\[
 \mathcal P_L(B)=\{[jL,(j+1)L):j\in\Z,\ j\ge0,\ [jL,(j+1)L)\subseteq B\}.
\]
We write
\[
 G_\Gamma(x)=\sum_{I\in\mathcal P_L(\Gamma)}F(I,x),\qquad
 Z=\sum_{x\in\mathcal C}e^{-G_\Gamma(x)}.
\]
Let $\mathcal U$ consist of the unchanged groups in $\Gamma$.
The remaining product equals
\[
 \exp\!\left(-G_\Gamma(x)
       +\sum_{I\in\mathcal U}\bigl(F(I,x)-\bar F(I,x)\bigr)\right).
\]
For each $I\in\mathcal U$, the $W$-block $B$ containing $I$
satisfies $\A(B,x)<\alpha W$.
Bound the last sum by Lemma~\ref{lem:sparse}(ii), sum over
$x\in\mathcal C$ and apply \eqref{eq:tilt}. This gives
\begin{equation}\label{eq:fraction-class}
 \frac1p\log\E_\pi Y^p
 \le \frac{k e^{-\kappa L}}{p\alpha L}
       +C_1 e^{-\kappa L/2}(k+1)+\frac{C_2 k}{\alpha J}+\log Z .
\end{equation}

\stage{Step 3. Bounding $\HH(T_i\mid M,T_1,\ldots,T_{i-1})$}
To estimate $Z$, we assign probability $e^{-G_\Gamma(x)}/Z$ to each
$x\in\mathcal C$ and apply Lemma~\ref{lem:record} to this law.
The retained columns have total weight $Z'\ge Z/2$.  Let $X$ have
probabilities $e^{-G_\Gamma(x)}/Z'$ on these columns.  With this
normalization we have
\[
 \log Z\le\log 2+\log Z'
          =\log 2+\HH(X)-\E G_\Gamma(X).
\]

Let $M$ be the record of $X$. For $1\le i\le l$, put
\[
 T_i=a_{t_i}(X)=\lfloor\beta^{t_i}X+1/2\rfloor.
\]
The record and the $l$ terminals determine $X$.  Writing
$\mathcal H_i=(M,T_1,\ldots,T_{i-1})$, we obtain
\[
 \HH(X)=\HH(M)+\sum_{i=1}^l\HH(T_i\mid\mathcal H_i).
\]
In particular, the gaps contribute no further choices.

We fix a history $\mathcal H_i$ of positive probability.
Lemma~\ref{lem:record}(ii) determines $a_{v_i}$ and $q_i$.
Thus
\[
 \Prob\!\left(
 a_{v_i}-\tfrac12\le\beta^{v_i}X<a_{v_i}+\tfrac12
 \,\middle|\,\mathcal H_i\right)=1 .
\]
Since $L\mid W\mid N$, both $v_i$ and $t_i$ are multiples of $L$. Thus
\[
 [v_i,t_i)=\bigcup_{j=v_i/L}^{t_i/L-1}[jL,(j+1)L).
\]
The errors on $[v_i,t_i)$ use the original integers
$a_{v_i},\ldots,a_{t_i+d-1}$.
In particular,
\[
 \A([0,t_i-v_i),\beta^{v_i}X)=\A([v_i,t_i),X)\le q_i.
\]
Lemma~\ref{lem:tilt}(i) gives \eqref{eq:admissible}.
We apply \eqref{eq:termH} with $h=t_i-v_i$ and $t=q_i$,
since the local cost is at most $q_i<q_i+1$.
Several columns may have the same terminal.
Any auxiliary shift in Theorem~\ref{thm:entropy} may be chosen afresh.
The record still uses the full horizon $N$.

Averaging over these histories, we obtain for every $\epsilon>0$
\[
 \HH(T_i\mid\mathcal H_i)
 \le \E\!\sum_{I\in\mathcal P_L([v_i,t_i))}F(I,X)
       +\epsilon\E q_i+C_{\epsilon,L} .
\]
The sum of the first terms is $\E G_\Gamma(X)$. It cancels the
corresponding term in $\log Z'$. We use $\HH(M)\le\log D$,
$\sum_{i=1}^l q_i\le k+l$ and $l\le1+k/K$ to get
\begin{equation}\label{eq:fraction-runs}
 \log Z\le\log 2+\log D+\epsilon k+
       (\epsilon+C_{\epsilon,L})(1+k/K).
\end{equation}

\stage{Step 4. Summing over the classes}
At a fixed pair $(L_j,L_{j+1})$, the logarithm of the number of
possible sets $\mathcal S$ is at most $C_H(1+k/K_j)$.
Each set determines $\Gamma$, with at most $(H+1)k/K_j+H+2$ blocks.
One binary digit per block specifies whether it is dense.
Let $\mathfrak C$ be the family of all nonempty classes.
Increasing $C_H$ gives
\[
 \log|\mathfrak C|\le\log J+\max_{0\le j<J}C_H(1+k/K_j).
\]
Since $0<p<1$,
\[
 \E_\pi\left(\sum_{x\in\mathcal X} W_\Omega(x)\right)^p
 \le \sum_{\mathcal C\in\mathfrak C}
      \E_\pi\left(\sum_{x\in\mathcal C} W_\Omega(x)\right)^p .
\]
Thus it suffices to add $p^{-1}\log|\mathfrak C|$ to the largest
bound in \eqref{eq:fraction-class}.

\stage{Step 5. Choice of parameters}
To make the coefficient of $k$ at most $\zeta$, we combine
\eqref{eq:fraction-class} and \eqref{eq:fraction-runs} with
\eqref{eq:records}.  First we choose $\epsilon$ small, $R$ large,
$\delta$ small and $J$ large, in this order, so that
\[
 \epsilon+C\sigma_R+C_R\delta\log(2/\delta)
                +C_2/(\alpha J)<\zeta/4 .
\]
Next we choose a multiple $L_0$ of $b$ so large that $c^{L_0/b}\le1/2$ and
\[
 C_1e^{-\kappa L/2}+\frac{e^{-\kappa L}}{p\alpha L}<\frac\zeta4
 \qquad(L\ge L_0).
\]

The constant $C_{\epsilon,L}$ need not be uniform in $L$.  For each $L=L_j$, let $\varpi$ be given by
\eqref{eq:group-law} with $\ell=L/b$.
We first fix the constant $C_{\epsilon,L}$ for $\varpi$.  We can
then take $K=K_j>C_*$ so large that
\[
 \frac{C_R\log(2K)+\epsilon+C_{\epsilon,L}}{K}
       <\frac{\zeta}{4},\qquad
 \frac{C_H}{pK}<\frac{\zeta}{4}.
\]
We choose a positive integer $n$ large enough that $W=nL$ satisfies
\[
 W\ge K/\alpha,\qquad
 W\ge m_{\rm ann}(\delta^2/\beta^d,1,1,2H(K-1)+1).
\]
Set $L_{j+1}=W$. This completes the construction of the chain.
The additive constants have a finite maximum over the pairs
$(L_j,L_{j+1})$.
Finally, if $k<\max_{0\le j<J}K_j$, the expression on the left in
the proposition is at most $\log|\mathcal X|\le C(k+1)$ by
$W_\Omega\le1$ and Lemma~\ref{lem:list}. Increasing $C_\zeta$
covers these values of $k$ as well.
\end{proof}

\subsection{Proof of Theorem~\ref{thm:B} for \texorpdfstring{$1<r\le2$}{1 < r <= 2}}\label{sec:proof-B-low}

\begin{proof}
\emph{Necessity.} Proposition~\ref{prop:strictPower} gives
$h_r(v)>\chi$ whenever $\mu_{\lambda,v}$ has an $L^r$ density.
This excludes equality.

\emph{Sufficiency.} Suppose $h_r(v)>\chi$ and put $p=1-1/r$.
Then $\Lambda>0$ by Section~\ref{sec:split}.
We choose $b,\delta_0,\eta$ as in Lemma~\ref{lem:bins}. The construction in
Section~\ref{sec:conditional} gives
\[
 \E\nu_\omega=\mu_{\lambda,v},\qquad
 \sum_{i\in\mathcal I_b}\pi_i A_i^p<1 .
\]
Independent replacement gives the Fourier bound of Lemma~\ref{lem:reserve}.

We fix $\zeta>0$. Let $L_J$ and $C_\zeta$ be as in
Proposition~\ref{prop:fraction}, with $b\mid L_J$.
Exponentiating the estimate gives \eqref{eq:rowinput} for
$N=L_J,2L_J,3L_J,\ldots$.
The constant $e^{p C_\zeta}$ is independent of the row,
$k$ and $N$.
Since these values of $N$ are unbounded, we can apply
Lemma~\ref{lem:circle}.
Using $e^{2\sigma C(h)}\ge1$ in \eqref{eq:circle}, we obtain
\[
 \E Z_\omega^p
 =\E\left(\sum_{h\in\Z}|b_h(\omega)|^2\right)^p<\infty .
\]
Lemma~\ref{lem:average} now gives an $L^r(\R)$ density. At $r=2$
this is a second proof of the density conclusion of
Theorem~\ref{thm:square}.
\end{proof}

\subsection{Proof of Theorem~\ref{thm:A}}\label{sec:proof-A}

\begin{proof}
\emph{Necessity and singularity.}
By Proposition~\ref{prop:strictShannon},
\[
 \mu_{\lambda,v}\ll dx\quad\Longrightarrow\quad h_1(v)>\chi.
\]
If $h_1(v)\le\chi$, Lemma~\ref{lem:positivity} therefore gives singularity.

\emph{Sufficiency.}
Suppose $h_1(v)>\chi$. By continuity at $r=1$
(Section~\ref{sec:split}), we have $h_r(v)>\chi$ for some $1<r\le2$.
Section~\ref{sec:proof-B-low} then gives an $L^r(\R)$ density for
$\mu_{\lambda,v}$. In particular $\mu_{\lambda,v}\ll dx$.
\end{proof}

Thus every absolutely continuous measure in Theorem~\ref{thm:A}
has a density in some $L^r(\R)$ with $r>1$. For prescribed orders
above two we will use the weight in \eqref{eq:weighted} for the
original measure.

\section{Improving integrability by convolution}\label{sec:rest}

When $r>2$, the inequality $h_r(v)>\chi$ implies $h_2(v)>\chi$.
We use Theorem~\ref{thm:square} to write the density as the
convolution of an $L^2$ function with a probability measure.
We use \eqref{eq:rest} to show that this density belongs to $L^r(\R)$.
The argument here and in the following five sections builds on
\cite[Sections~16--22]{Rational}.

The proof of the following theorem ends in Section~\ref{sec:fair}.

\begin{theorem}[Restriction]\label{thm:rest}
Take $\lambda,v,\beta$ as in Theorem~\ref{thm:B}. On $\R/T\Z$,
$T>L_*=(1-\lambda)^{-1}$, use $\varphi_h$ in \eqref{eq:coefficients} and the sets
$E_K=\{h\in\Z:C(h)\le K\}$ from \eqref{eq:phaseweight}.
Let $2\le s<\infty$ satisfy $h_s(v)>\chi=\log\beta$ and set
$\omega=1-1/s$, $q=2\omega$. For every $\eps>0$ there is a
constant $A_\eps$ such that for every $K\ge1$, every finite
$\mathcal H\subseteq E_K$ and all complex coefficients $(c_h)_{h\in\mathcal H}$,
\begin{equation}\label{eq:rest}
 \left\|\sum_{h\in\mathcal H}c_h\varphi_h\right\|_{L^q(\mu_{\lambda,v})}
 \le A_\eps e^{\eps K}\left(\sum_{h\in\mathcal H}|c_h|^2\right)^{1/2}.
\end{equation}
\end{theorem}

We apply \eqref{eq:rest} only on finite subsets of $E_K$, so
we need no bound on $|E_K|$. Taking $\eps$ arbitrarily small
will let us apply the convolution operators for arbitrarily
small positive times.

\subsection{A convolution estimate}

We assume \eqref{eq:rest} at $v,s$ with $s>2$.
On $\R/T\Z$ we use Haar probability $dm=dx/T$ and write
$\mu=\mu_{\lambda,v}$, $b_h=b_h(v)$ as in \eqref{eq:coefficients}.
We also assume the weighted estimate \eqref{eq:weighted},
\[
       M_\sigma^2:=\sum_{h\in\Z} e^{2\sigma C(h)}|b_h|^2<\infty
       \qquad\text{for some }\sigma>0.
\]
In particular $d\mu=F\,dm$ with $F\in L^2(m)$. In this section
unqualified function norms use $m$.

\phantomsection\label{idx:smooth}For $t\ge0$ let $T_t$ be the Fourier multiplier with symbol
$e^{-tC(h)}$. It is convolution by a probability measure.
Let $P_j^+,P_j^-$, $j\ge0$, be mutually independent with
$P_j^\pm\sim\operatorname{Poisson}(t/4)$. For $t=0$, take
$P_j^\pm=0$ almost surely. Since
\[
 \sum_{j=0}^\infty\lambda^j\E|P_j^+-P_j^-|
 \le\frac{t}{2(1-\lambda)},
\]
the sum $\sum_{j=0}^\infty\lambda^j(P_j^+-P_j^-)$ converges absolutely
almost surely. Its law modulo $T$ has $h$th Fourier coefficient
\[
 \prod_{j=0}^\infty\exp\!\left(\frac t2
 \bigl(\cos(2\pi\lambda^j h/T)-1\bigr)\right)=e^{-tC(h)} .
\]
Consequently $T_t$ is a contraction on every $L^a(m)$, $a\ge1$,
and $T_tT_u=T_{t+u}$ for $t,u\ge0$.

We claim that for $t>0$ and $G\in L^2(m)$,
\begin{equation}\label{eq:heat}
        \|T_t G\|_{L^q(\mu)}\le B_t\|G\|_2.
\end{equation}
Suppose first that $G$ is a trigonometric polynomial.
For each integer $j\ge0$, let $F_j$ be the sum of the Fourier
terms of $T_tG$ over the frequencies $h$ with
$j\le C(h)<j+1$.
Parseval's identity gives
\[
    \|F_j\|_2\le e^{-tj}\|G\|_2.
\]
By \eqref{eq:rest} with $K=j+1$ and $\eps=t/2$, we have
\[
   \|F_j\|_{L^q(\mu)}
   \le A_{t/2}e^{t(j+1)/2}e^{-tj}\|G\|_2
   =A_{t/2}e^{t/2}e^{-tj/2}\|G\|_2.
\]
The triangle inequality and the sum of the geometric series
give \eqref{eq:heat} for trigonometric polynomials, with
\[
    B_t=\frac{A_{t/2}e^{t/2}}{1-e^{-t/2}}.
\]

Now let $G\in L^2(m)$ and let $(G_n)$ be a sequence of
trigonometric polynomials converging to $G$ in $L^2(m)$.
The contraction property of $T_t$ gives
\[
    T_tG_n\to T_tG \quad\text{in }L^2(m),
\]
while \eqref{eq:heat} for trigonometric polynomials implies
that $(T_tG_n)$ is a Cauchy sequence in $L^q(\mu)$.
Hence
\[
    T_tG_n\to H \quad\text{in }L^q(\mu)
\]
for some $H\in L^q(\mu)$.
There exists a subsequence $(G_{n_k})$ such that
\[
\begin{aligned}
    T_tG_{n_k}&\to T_tG
        &&\text{$m$-almost everywhere},\\
    T_tG_{n_k}&\to H
        &&\text{$\mu$-almost everywhere}.
\end{aligned}
\]
Since $\mu\ll m$, the two limits agree $\mu$-almost everywhere.
Thus $H=T_tG$ $\mu$-almost everywhere, and \eqref{eq:heat}
holds for every $G\in L^2(m)$.

For $2\le p<\infty$ and $G\in L^p(m)$, Jensen's inequality for
the convolution probability gives $|T_tG|^{p/2}\le T_t(|G|^{p/2})$.
Applying \eqref{eq:heat} to $|G|^{p/2}$ gives
\[
      \|T_tG\|_{L^{p\omega}(\mu)}
           \le B_t^{2/p}\|G\|_p .
\]
Since $pq/2=p\omega$ and $d\mu=F\,dm$, any representation
$F=T_tG$ with $G\in L^p(m)$ and $t>0$ yields
\begin{equation}\label{eq:gain}
 \int_{\R/T\Z} F^{1+p\omega}\,dm
 =\int_{\R/T\Z}|T_tG|^{p\omega}\,d\mu<\infty .
\end{equation}
For $0<t<\sigma$, we define $G_t$ by
\begin{equation}\label{eq:inverse-smoothing}
                 \widehat G_t(h)=e^{tC(h)}b_h\qquad (h\in\Z).
\end{equation}
By \eqref{eq:weighted}, $G_t\in L^2(m)$ and $T_tG_t=F$.
Taking $p=2$ in \eqref{eq:gain} gives $F\in L^{1+2\omega}(m)$,
where $1+2\omega>2$ since $s>2$.

\subsection{Inverting the convolution for small times}

To apply \eqref{eq:gain} again, we need $G_t\in L^p(m)$ for some
$p>2$. Suppose that $F\in L^a(m)$ with $2<a<\infty$.
For each $2<p<a$, we show that $G_t\in L^p(m)$ for all sufficiently
small $t>0$. We approximate $G_t$ by linear combinations of $T_u F$
with $u\ge0$ and use interpolation between $L^2(m)$ and $L^a(m)$.

\begin{lemma}\label{lem:factor}
On $\R/T\Z$, let $dm=dx/T$ and $d\mu_{\lambda,v}=F\,dm$. Assume \eqref{eq:weighted} for some $\sigma>0$, and define
$G_t$ by \eqref{eq:inverse-smoothing}. Suppose $F\in L^a(m)$,
$2<p<a<\infty$, and $1/p=\vartheta/2+(1-\vartheta)/a$.
Then $G_t\in L^p(m)$ for every $0<t<\sigma$ satisfying
\[
       \rho^\vartheta 9^{1-\vartheta}<1,\qquad \rho=\frac{4t}{\sigma-t}.
\]
\end{lemma}
\begin{proof}
For an integer $l\ge1$ expand the polynomial
\[
 Q_l(z)=\sum_{j=l}^{2l}\binom{2l}{j}z^j(1-z)^{2l-j}
       =\sum_{j=l}^{2l}c_{l,j}z^j .
\]
Expanding the powers of $1-z$ gives
\[
 \sum_{j=l}^{2l}|c_{l,j}|
 \le\sum_{j=l}^{2l}\binom{2l}{j}2^{2l-j}\le9^l.
\]
The omitted terms satisfy $0\le 1-Q_l(z)\le4^l(1-z)^l$ for $0\le z\le1$.
We put
\[
 J_l=\sum_{j=l}^{2l}c_{l,j}T_{(j-l)t/l}F.
\]
All convolution times are nonnegative. Hence $\|J_l\|_a\le9^l\|F\|_a$.
The identity $T_tT_{(j-l)t/l}=T_{jt/l}$ gives $T_tJ_l=Q_l(T_{t/l})F$.
For $u=C(h)$ and $y=(\sigma-t)u/l$, we obtain
\begin{align*}
 |\widehat G_t(h)-\widehat J_l(h)|
  &=e^{tu}\big(1-Q_l(e^{-tu/l})\big)|b_h|\\
  &\le e^{\sigma u}|b_h|\,e^{-(\sigma-t)u}(4tu/l)^l
   = e^{\sigma u}|b_h|\,(\rho y e^{-y})^l .
\end{align*}
Here we use $1-e^{-tu/l}\le tu/l$. Since $ye^{-y}\le1$,
Parseval's identity gives $\|G_t-J_l\|_2\le M_\sigma\rho^l$.

By interpolation,
\[
 \|J_{l+1}-J_l\|_p
 \le \big((1+\rho)M_\sigma\rho^l\big)^\vartheta
        \big(10\cdot9^l\|F\|_a\big)^{1-\vartheta}.
\]
The right side is summable since $\rho^\vartheta9^{1-\vartheta}<1$.
Thus $J_l$ converges in $L^p(m)$. The $L^2$ estimate identifies
its limit as $G_t$.
\end{proof}

\begin{proposition}\label{prop:gain}
On $\R/T\Z$, let $dm=dx/T$. Suppose the Fourier coefficients of $\mu_{\lambda,v}$ satisfy
\eqref{eq:weighted}. Assume also that for some $s>2$,
\eqref{eq:rest} holds for every $\eps>0$.
Then the density $F=d\mu_{\lambda,v}/dm$ belongs to $L^r(m)$ for
every $1\le r<s$.
\end{proposition}
\begin{proof}
We put $\omega=1-1/s$ and $b=\sup\{a\in[1,\infty):F\in L^a(m)\}$.
Taking $p=2$ in \eqref{eq:gain} gives $b\ge1+2\omega>2$.

Suppose $b<s$. For every $2<p<b$, choose $a=(p+b)/2$.
Since $a<b$ and $m$ is a probability measure, we have
$F\in L^a(m)$. Lemma~\ref{lem:factor} gives $G_t\in L^p(m)$
for sufficiently small $t>0$, which may depend on $p$.
Now $F=T_tG_t$, so \eqref{eq:gain} gives
$b\ge1+p\omega$. Letting $p\uparrow b$ gives
\[
 b\ge1+b\omega \quad\Longrightarrow\quad b/s\ge1,
\]
contrary to $b<s$. This argument requires no integrability at $b$.
\end{proof}

\begin{example}\label{ex:gains}
We take $\beta=\sqrt\theta$ from \eqref{eq:quartic} and $v=1/2$.
By \eqref{eq:evenpowers}, $h_\infty(v)>\chi$. Thus
Theorem~\ref{thm:square} applies, and Theorem~\ref{thm:rest}
gives \eqref{eq:rest} at $s=13/4$. We illustrate how to reach
order three. With $\omega=9/13$, \eqref{eq:gain} first gives
order $31/13$. We choose
$t=\sigma/(1+4\cdot9^{52})$, so $\rho=9^{-52}$. Each line uses
Lemma~\ref{lem:factor} followed by \eqref{eq:gain}.
\[
\begin{array}{cccc}
\toprule
\text{Available order }a&\text{Order }p\text{ for }G_t&
 \vartheta&\text{New order }1+9p/13\\
\midrule
31/13&7/3&4/35&34/13\\
34/13&13/5&1/52&14/5\\
14/5&25/9&1/50&38/13\\
38/13&26/9&1/39&3\\
\bottomrule
\end{array}
\]
Indeed each line has $2<p<a$ and $52\vartheta>1-\vartheta$,
so a single choice of $t$ suffices.
\end{example}

Now suppose $r>2$ and $h_r(v)>\chi$. By continuity in the order,
we can choose $s>r$ with $h_s(v)>\chi$. This puts $r$ in the
range of Proposition~\ref{prop:gain}.
Since $h_2(v)\ge h_r(v)$, Theorem~\ref{thm:square} gives
\eqref{eq:weighted}. It remains to prove \eqref{eq:rest}.

\section{All rows use the same random digits}\label{sec:operator}

To prove \eqref{eq:rest} we evaluate every character at the same
random point. With the common length in Lemma~\ref{lem:frequencies},
all rows therefore use the same digit sequence, even when they
correspond to different residue classes. We need an estimate uniform
in the number of rows. Indeed, the successive choices of $a_{t_1},\ldots,a_{t_l}$ in Lemma~\ref{lem:record} will give a separate row for each
possible history of choices.

We fix $2\le s<\infty$ and put $\omega=1-1/s$, $q=2\omega$.
For a positive integer $N$ take a nonempty finite family
$(\mathcal X_\alpha)_{\alpha\in\mathcal R}$ of rows of length $N$
as in Section~\ref{sec:paths}. Repetitions are allowed. In each row, $a_0=\lfloor x+1/2\rfloor$ is constant
and the values $a_N=\lfloor\beta^Nx+1/2\rfloor$ are distinct. Let $D=(D_j)_{j=0}^{N-1}$ consist of independent binary
digits of bias $v$. For complex coefficients $c_{\alpha,x}$, define
\begin{equation}\label{eq:joint-array}
 (Vc)_\alpha(D)=\sum_{x\in\mathcal X_\alpha} c_{\alpha,x}
       e\left(\sum_{j=0}^{N-1}D_j\beta^jx\right)
       \qquad(\alpha\in\mathcal R).
\end{equation}
We use one word $D$ for all rows. The norm of $V$ is
\begin{equation}\label{eq:joint-norm}
 \|V\|=\sup_{\|c\|_2=1}
     \left(\E_v\Big(\sum_{\alpha\in\mathcal R}|(Vc)_\alpha(D)|^2\Big)^{q/2}\right)^{1/q}.
\end{equation}
Here $\E_v$ denotes expectation under $\Prob_v$, where
\[
 \Prob_v(D=z)=\prod_{j=0}^{N-1}v^{z_j}(1-v)^{1-z_j}
 \qquad(z\in\{0,1\}^N).
\]
We write
\[
 \mathcal X=\{(\alpha,x):\alpha\in\mathcal R,\ x\in\mathcal X_\alpha\},
 \qquad
 \|c\|_2^2=\sum_{(\alpha,x)\in\mathcal X}|c_{\alpha,x}|^2.
\]
We often include the row index in $x$ and write $c_x$.
We regard $V$ as an operator from $\ell^2(\mathcal X)$ to
$L^q(\Prob_v;\ell^2(\mathcal R))$. Thus $c$ has one coefficient
per column and $Vc$ has one coordinate per row.
We use the same convention for other finite complex arrays
on the word space.
Restricting the columns to $S\subseteq\mathcal X$ gives an operator
$V_S$, possibly with empty rows.

The dependence between rows matters even for a single input.
For example, we choose two identical rows $\{0,x\}$ with $N=1$ and
$1/(2\beta)<x<1/2$. When all coefficients are one, the squared modulus of each
coordinate has the same law as the nonconstant random variable
$Z=|1+e(D_0x)|^2$. Let $Z'$ be an independent copy of $Z$.
Let $Y_1,Y_2$ be the sums in the two rows. Then
\[
 \|(Y_1,Y_2)\|_{L^q(\ell^2)}^q=
 \begin{cases}
  \E(2Z)^{q/2} & \text{if both rows use the same }D_0,\\
  \E(Z+Z')^{q/2} & \text{if the two rows use independent digits}.
 \end{cases}
\]
The latter is strictly larger by strict concavity of $u^{q/2}$
on $[0,\infty)$, since $q<2$.

\begin{theorem}\label{thm:vec}
We fix $2\le s<\infty$, $q=2(1-1/s)$, and a compact set
$\mathcal K\subset\{v\in(0,1):h_s(v)>\chi\}$, where $\chi=\log\beta$.
For any integer $k\ge0$ suppose every column of \eqref{eq:joint-array}
satisfies $\A([0,N),x)\le k$ in \eqref{eq:pathcost}. Then for every
$\xi>0$ the norm in \eqref{eq:joint-norm} satisfies
\begin{equation}\label{eq:vector}
               \|V\|\le C_{\xi,\mathcal K}e^{\xi k}
                 \qquad (v\in\mathcal K).
\end{equation}
The bound is uniform in $N$, the number of rows, their starting
integers and the representatives $x$.
\end{theorem}

To deduce \eqref{eq:rest}, we take a finite $\mathcal H\subseteq E_K$
and choose $N$ as in Lemma~\ref{lem:frequencies}. We put
$x_h=\beta^{1-N}h/T$ and $D_j=X_{N-1-j}$ for $0\le j<N$. Then
\[
 \varphi_h(S)=e\left(\frac hT\sum_{j=N}^\infty\lambda^j X_j\right)
           e\left(\sum_{j=0}^{N-1} D_j\beta^j x_h\right).
\]
Conditioning on the digits $X_j$ with $j\ge N$ makes the first
factor a fixed rotation, which preserves the coefficient norm.
The columns split into a bounded number of rows, and
\eqref{eq:frequencycost} bounds their costs by $C_3(1+K/4)$.
Applying \eqref{eq:vector} with $\xi$ sufficiently small gives
\eqref{eq:rest} after summing the rows. We give the details
in Section~\ref{sec:fair}.

\subsection{Bounds for \texorpdfstring{$\|V\|$}{the norm of V}}

\begin{lemma}[Estimates for the array]\label{lem:operator}
Let $V$ be as in \eqref{eq:joint-array} with $2\le s<\infty$ and
$q=2(1-1/s)$. We write $x$ for an element of
\[
 \mathcal X=\{(\alpha,y):\alpha\in\mathcal R,\ y\in\mathcal X_\alpha\}.
\]
All norms are as in
\eqref{eq:joint-norm}.
\begin{enumerate}[label=\textup{(\roman*)}]
\item For a partition $(S_i)_{i\in\mathcal I}$ of $\mathcal X$,
$\|V\|^2\le\sum_{i\in\mathcal I}\|V_{S_i}\|^2$.
If $V$ attains its norm at a unit vector $c$, then for every
$S\subseteq\mathcal X$,
\[
 \|V_S\|\ge\|V\|\left(\sum_{x\in S}|c_x|^2\right)^{1/2}.
\]

\item Suppose the entries are $e(\sum_j t_{j,x}D_j)$, where
$t_{j,x}\in\R$ and the digits $D_j$ are independent.
Omitting the same indices $j$ from every sum cannot decrease the norm.
On an interval $[l,t)\subseteq[0,N)$ the phases are
$\beta^jx=\lambda^{t-j}(\beta^t x)$ for $l\le j<t$. If we change
each terminal value $\beta^t x$ by at most one, the two norms differ
by a factor of at most $\exp(C_\lambda)$ in either direction, where
$C_\lambda=2\pi\lambda/(1-\lambda)$. The factors multiply over
disjoint intervals.

More generally, take $U\subseteq\{0,\ldots,N-1\}$ and complex numbers
$d_{jx}$ indexed by $j\in U$, $x\in\mathcal X$. Multiplying each entry
in column $x$ of any array by $\prod_{j\in U}(1+d_{jx}D_j)$ increases
the norm by a factor at most
\begin{equation}\label{eq:change}
 \min\left\{\exp\left(\sum_{j\in U}\max_{x\in\mathcal X}|d_{jx}|\right),
          \exp\left(\frac{|U|a+E_*/a}{2}\right)\right\}
\end{equation}
for every $a>0$, where $E_*=\max_{x\in\mathcal X}\sum_{j\in U}|d_{jx}|^2$.

\item Suppose the row and $b$ successive choices determine the
column. At stage $i$, form an array with one row for each original row
and each possible sequence of the first $i-1$ choices.
The columns in this row correspond to the possible $i$th choices.
Each entry depends only on the row, the $i$th choice and the
digits in the interval for stage $i$.
Let $A_i$ be the norm of this array. If the intervals are disjoint,
the array of products has norm at most $\prod_{i=1}^b A_i$.

\item For every compact $\mathcal J\subset\{v\in(0,1):h_s(v)>\chi\}$ and
$\xi>0$, the bound $\|V\|\le C_{\xi,\mathcal J}e^{\xi N}$ holds
uniformly for $v\in\mathcal J$, all lengths and all arrays of
\eqref{eq:joint-array}. The bound also holds for entries $e(aY_N)$,
where $Y_N=\sum_{j=1}^N\lambda^j D_{N-j}$ and the frequencies $a$
in each row are distinct integers of span at most $2\beta^N$.
\end{enumerate}
\end{lemma}

\begin{proof}
We use \eqref{eq:joint-norm} to prove (i)--(iii). For (iv) we first
estimate the masses of intervals of length $\lambda^N$.

\stage{Step 1. Restriction to a set of columns}
For (i), let $c$ be a unit vector and $c_i$ its restriction
to $S_i$. By the triangle inequality and the Cauchy--Schwarz inequality
\[
 \|Vc\|_{L^q(\ell^2)}
 \le\sum_{i\in\mathcal I}\|V_{S_i}\|\|c_i\|_2
 \le\left(\sum_{i\in\mathcal I}\|V_{S_i}\|^2\right)^{1/2}.
\]
We choose $c$ attaining the norm. Such a vector exists by compactness.
Let $g$ be a linear functional of norm one with
$\langle Vc,g\rangle=\|V\|$. We use pairings linear in the first
variable. The functional $b\mapsto\langle Vb,g\rangle$ on
$\ell^2(\mathcal X)$ has norm $\|V\|$ and attains it at $c$.
Equality in the Cauchy--Schwarz inequality gives
\begin{equation}\label{eq:norming}
       \langle Vb,g\rangle=\|V\|\langle b,c\rangle
                \qquad (b\in\ell^2(\mathcal X)).
\end{equation}
For $b=c\ind_S$ this yields
\[
 \|V\|\|b\|_2^2=\langle Vb,g\rangle\le\|V_S\|\|b\|_2.
\]
We divide by $\|b\|_2$ if it is positive. This proves (i) for arbitrary
arrays, including $q=1$.

\stage{Step 2. Deleting digits and changing phases}
In (ii), we condition on the digits to be deleted. This multiplies each coefficient $c_x$ by a scalar of modulus one
and leaves the joint law of the remaining digits unchanged. Let $J$ be the set of deleted indices and $W$ the resulting array.
For $\|c\|_2=1$,
\[
 \E_v\!\left[\|(Vc)(D)\|_2^q\mid (D_j)_{j\in J}\right]\le\|W\|^q.
\]
Taking expectations and then the supremum over $\|c\|_2=1$
gives $\|V\|\le\|W\|$.

To prove \eqref{eq:change}, we write $A$ for the original array.
Expand the product over subsets $S\subseteq U$. In the term for $S$,
the input and output multiplier are
\[
 c^S_x=c_x\prod_{j\in S}d_{jx},\qquad
 \prod_{j\in S}D_j\in\{0,1\}.
\]
By the triangle inequality,
\[
 \left\|\sum_{S\subseteq U}\Big(\prod_{j\in S}D_j\Big)A c^S
 \right\|_{L^q(\ell^2)}
 \le\sum_{S\subseteq U}\|A c^S\|_{L^q(\ell^2)}
 \le\|A\|\sum_{S\subseteq U}\|c^S\|_2.
\]
For the first bound in \eqref{eq:change}, we use $1+u\le e^u$ and
\[
 \sum_{S\subseteq U}\|c^S\|_2
 \le \|c\|_2\prod_{j\in U}(1+\max_{x\in\mathcal X}|d_{jx}|).
\]
For the second, we apply the Cauchy--Schwarz inequality with weights $a^{|S|}$ to get
\[
 \left(\sum_{S\subseteq U}\|c^S\|_2\right)^2
 \le (1+a)^{|U|}\sum_{x\in\mathcal X}|c_x|^2
       \prod_{j\in U}(1+|d_{jx}|^2/a)
 \le e^{|U|a+E_*/a}\|c\|_2^2 .
\]

On $[l,t)$ a terminal value $y$ gives phases $\lambda^{t-j}y$.
If this value changes by $\Delta y_x$ with $|\Delta y_x|\le1$,
the corresponding multipliers have
$d_{jx}=e(\lambda^{t-j}\Delta y_x)-1$. Thus
\[
 \sum_{j=l}^{t-1}\max_{x\in\mathcal X}|d_{jx}|
 \le2\pi\sum_{j=l}^{t-1}\lambda^{t-j}
 \le\frac{2\pi\lambda}{1-\lambda}=C_\lambda.
\]
Reversing the changes gives the same bound, and on disjoint
intervals the factors multiply.

\stage{Step 3. Products over disjoint intervals}
We use the $b$ stages of (iii). Index $S_i$ by all histories through
choice $i$, including the original row. Start with $S_b=c$.
Applying the array at stage $i$ to $S_i$ gives $S_{i-1}$ by summing
over choice $i$. The vector $S_i$ depends only on digits from later
stages. We condition on these digits and use the bound $A_i$ to get
\[
 \E\|S_{i-1}\|_2^q\le A_i^q\E\|S_i\|_2^q
 \qquad(1\le i\le b).
\]
Iteration gives $(\E\|S_0\|_2^q)^{1/q}\le \|c\|_2\prod_{i=1}^b A_i$.

\stage{Step 4. Masses of intervals at a fixed bias}
For (iv), first we fix $v$ with $h_s(v)>\chi$. For a length $\ell\ge1$ we put
$h=\lambda^\ell$ and $Y=Y_\ell$. We write
\[
 I_i=[ih,(i+1)h),\qquad m_i=\Prob_v(Y\in I_i)
 \qquad(i\in\Z).
\]
For every $\xi>0$ we claim that
\[
 \left(\sum_{i\in\Z}m_i^s\right)^{1/s}
 =\|(m_i)\|_{\ell^s}\le C_\xi e^{q\xi\ell}h^\omega .
\]
We apply Theorem~\ref{thm:dimension} to $\mu_{\lambda,v}$ at order $s$.
The ratio and translations are algebraic. After rescaling, the
translation masses at level $n$ are $p_{n,v}$. By \eqref{eq:rates},
\[
 \lim_{n\to\infty}-\frac1n\log\sum_{z\in\V_n}p_{n,v}(z)^s
 =(s-1)h_s(v)>(s-1)\chi .
\]
Hence $D_s(\mu_{\lambda,v})=1$, so
\[
 \left(\sum_{I\in\mathcal D_j}\mu_{\lambda,v}(I)^s\right)^{1/s}
 \le 2^{-j\omega+o(j)} .
\]

We couple $Y$ to $\lambda S$ using the first $\ell$ digits of $S$.
Then $|Y-\lambda S|\le\lambda hL_*$. Hence
\[
 Y\in I_i\quad\Longrightarrow\quad
 S\in J_i:=
 \left[\frac{ih}{\lambda}-hL_*,
       \frac{(i+1)h}{\lambda}+hL_*\right).
\]
We choose $j$ so that $h\le 2^{-j}<2h$.
Since $|J_i|=h/\lambda+2hL_*$ and
$J_{i+1}=J_i+h/\lambda$, we have
\[
\begin{aligned}
 \#\{D\in\mathcal D_j:D\cap J_i\ne\varnothing\}
 &\le 4+2L_* \qquad (i\in\Z),\\
 \#\{i\in\Z:J_i\cap D\ne\varnothing\}
 &\le 4+2L_* \qquad (D\in\mathcal D_j).
\end{aligned}
\]
H\"older's inequality now gives the claim.

\stage{Step 5. From $e(aY_N)$ with $a\in\Z$ to $V$}
For $\alpha\in\mathcal R$, let $\mathcal F_\alpha\subset\Z$ be the set
of distinct frequencies in row $\alpha$. Assume
\[
 |a-a'|\le 2/h\qquad(a,a'\in\mathcal F_\alpha).
\]
We define
\[
 P_\alpha(y)=\sum_{a\in\mathcal F_\alpha} c_{\alpha,a}e(ay),
 \qquad R(y)=\sum_{\alpha\in\mathcal R}|P_\alpha(y)|^2 .
\]
Modulating each row places its frequencies in $[0,2/h]$ without
changing $R$. On each cell $I_i$ of length $h$,
\[
 \sup_{y\in I_i} R(y)\le h^{-1}\int_{I_i} R(y)\,dy+\int_{I_i}|R'(y)|\,dy .
\]
By Parseval's identity and the Cauchy--Schwarz inequality,
\[
 \int_0^1 R(y)\,dy=\|c\|_2^2,\qquad
 \int_0^1 |R'(y)|\,dy\le 8\pi h^{-1}\|c\|_2^2 .
\]
The cells meeting $[0,\lambda L_*]$ lie in boundedly many periods.
Since $\omega=1-1/s$ and $q=2\omega$, H\"older's inequality gives
\[
 \E_v R(Y)^\omega\le\|(m_i)\|_{\ell^s}
 \left(\sum_{\substack{i\in\Z\\m_i>0}}\sup_{y\in I_i} R(y)\right)^\omega
 \le C'_\xi e^{q\xi\ell}\|c\|_2^q .
\]

We set $\ell=N$ and take the $q$th root.
For fixed $v$, this gives the bound in (iv) for arrays
whose entries in row $\alpha$ are
$e(aY_N)$, $a\in\mathcal F_\alpha\subset\Z$. For the original array replace $\beta^N x$ by $a_N$.
The starts in each row lie in one unit cell. Thus the span of the
frequencies $a_N$ is at most $\beta^N+1\le2\beta^N$.
Each entry now has the form
\[
 e(a_NY_N),\qquad Y_N=\sum_{j=1}^N\lambda^jD_{N-j}.
\]
All rows use the same $(D_{N-1},\ldots,D_0)$.
Since $|\beta^N x-a_N|\le1/2$, part (ii) shows that replacing
$a_N$ by $\beta^N x$ can increase the norm by a factor of at most
$e^{C_\lambda}$.

\stage{Step 6. Uniformity for $v\in\mathcal J$}
At each $v_0\in\mathcal J$ we apply Step 5 with exponent $\xi/2$.
In a neighbourhood of $v_0$ we have
\[
 \max\{v/v_0,(1-v)/(1-v_0)\}\le e^{q\xi/2}.
\]
Thus $\Prob_v(D=w)\le e^{q\xi N/2}\Prob_{v_0}(D=w)$ for each word
$w$ of length $N$. For any $c$,
\[
 \big(\E_v\|(Vc)(D)\|_2^q\big)^{1/q}
 \le e^{\xi N/2}\big(\E_{v_0}\|(Vc)(D)\|_2^q\big)^{1/q}
 \le C_{\xi/2,v_0} e^{\xi N}\|c\|_2 .
\]
The same inequalities hold for the arrays in Step~5 with entries
$e(aY_N)$, $a\in\mathcal F_\alpha\subset\Z$.
We take a finite subcover of $\mathcal J$ and the maximum of its constants.
\end{proof}

Part (iv) bounds $\|V\|$ by $C_{\xi,\mathcal J}e^{\xi N}$ for
every $\xi>0$. To prove Theorem~\ref{thm:vec}, we need to replace
$N$ in this exponent by the bound $k$ on the cost. The difficulty
arises when $k/N$ is small.

\section{\texorpdfstring{$\A([0,N)\setminus\Gamma,x)\le\tau k$}{A bound on the cost outside Gamma} for all retained columns}\label{sec:concentration}

Suppose that Theorem~\ref{thm:vec} fails for some compact set
$\mathcal J\subset\{v\in(0,1):v\ne1/2,\ h_s(v)>\chi\}$.
We will find arrays of
large norm and, for each fixed $0<\tau<1/2$, a common set of
$O_\tau(k)$ steps outside which the cost of each column is at most
$\tau k$. The next two sections rule out such growth of the norm.

For probability measures $\mu,\nu$ on a grid of spacing $2^{-m}$,
Shmerkin (see \cite[Theorem~2.1]{Shmerkin} and
\cite[Theorem~1.2]{ShInverse}) used bounds of the form
\[
 \|\mu*\nu\|_p\ge 2^{-\eps m}\|\mu\|_p,\qquad 1<p<\infty,
\]
to describe how the mass of each measure is distributed at
different scales. Our question concerns the columns of
an array with a large norm. Since every row uses the same random
digits, we seek one set of times for all the retained columns.

We fix $2\le s<\infty$, let $q=2(1-1/s)$ and take a nonempty compact set
\begin{equation}\label{eq:biascompact}
  \mathcal J\subset\{v\in(0,1):v\ne 1/2,\ h_s(v)>\chi\}.
\end{equation}
In particular, $\Lambda>0$ by Section~\ref{sec:split}. For each
integer $m\ge0$, let $\Psi(m)$ be the supremum of $\log\|V\|$ over
all nonempty arrays in \eqref{eq:joint-array} with $v\in\mathcal J$
and $\A([0,N),x)\le m$ in every column. We allow all lengths $N$.
All rows of a given array use the same $v$ and the same word $D$.
By Lemma~\ref{lem:list}, each row has at most $e^{C(m+1)}$ columns.
Applying the Cauchy--Schwarz inequality in each row gives
$\Psi(m)\le C(m+1)$. The array with a single column $x=0$ has
norm one, so $\Psi(m)\ge0$.

We measure the growth of this supremum by
\begin{equation}\label{eq:array-growth}
   \gamma=\limsup_{m\to\infty}\frac{\Psi(m)}m .
\end{equation}
For every $\xi>0$ there is a constant $A_\xi\ge 0$ such that
\begin{equation}\label{eq:costgrowth}
    \Psi(m)\le (\gamma+\xi)m+A_\xi \qquad(m\ge 0).
\end{equation}
On intervals $I$ with $\A(I,x)=0$ for every column $x$,
we use \eqref{eq:costgrowth} with $m=0$.
If $\gamma=0$, this inequality gives $\|V\|\le e^{A_\xi+\xi k}$
on $\mathcal J$, as required in \eqref{eq:vector}.

Suppose $\gamma>0$. We choose integers $k\to\infty$ along which
$\Psi(k)/k\to\gamma$. For each $k$ we choose an array with
$\log\|V\|\ge\Psi(k)-1$. Then $\log\|V\|/k\to\gamma$ and
$k/N\to0$.
Indeed, if $k\ge\rho N$ along a subsequence for some $\rho>0$,
the length bound of Lemma~\ref{lem:operator} with exponent
$\rho\gamma/2$ would give $\log\|V\|\le\gamma k/2+O(1)$ there.

\begin{proposition}\label{prop:concentration}
We fix $2\le s<\infty$ and $\mathcal J$ as in \eqref{eq:biascompact}.
Assume $\gamma>0$ in \eqref{eq:array-growth}. We consider a sequence
of arrays $V$ as in \eqref{eq:joint-array}, of lengths $N$ and
biases $v\in\mathcal J$. Let $k$ tend to infinity through integers.
Suppose that
\[
 \A([0,N),x)\le k\quad\text{for every column }x,\qquad
 \frac{\log\|V\|}{k}\longrightarrow\gamma ,
\]
where $\A$ is defined in \eqref{eq:pathcost}.
For every $0<\tau<1/2$ there is a constant $M_\tau$ with the
following property. For all sufficiently large $k$ in the sequence,
one can restrict $V$ to a nonempty set of columns and choose a
single set $\Gamma\subset[0,N)$ such that
\begin{enumerate}[label=\textup{(\roman*)}]
\item the restriction $V_0$ satisfies $\log\|V_0\|\ge\gamma k/2$,
\item $|\Gamma|\le M_\tau k$ and $\A([0,N)\setminus\Gamma,x)\le\tau k$
for every column $x$ of $V_0$.
\end{enumerate}
\end{proposition}

\begin{proof}
We apply Lemma~\ref{lem:record} to the columns of $V$.
For one record we bound the norm from below by its mass and
from above by the costs on $\Gamma$.

\stage{Step 1. Restriction to one record}
We choose $c$ with $\|c\|_2=1$ and $\|Vc\|_{L^q(\ell^2)}=\|V\|$.
Assign mass $|c_{\alpha,x}|^2$ to each $(\alpha,x)\in\mathcal X$.
For $k\ge K$, Lemma~\ref{lem:record} puts at least half the mass
in at most $D$ records across all rows. We choose the parameters
$R,\delta,K,W$ in Step~3. Some record has mass at least $1/(2D)$.
We restrict $V$ to this record. By Lemma~\ref{lem:operator}(i),
\begin{equation}\label{eq:recordnorm}
    \log\|V_0\|\ge\log\|V\|-\tfrac12\log(2D).
\end{equation}

\stage{Step 2. The norm on the selected intervals}
As in Section~\ref{sec:record}, write
\[
 \Gamma=\bigcup_{i=1}^l[v_i,t_i),\qquad
 0\le v_1<t_1<\cdots<v_l<t_l=N.
\]
Lemma~\ref{lem:record} shows that the row and the integers
$a_{t_1},\ldots,a_{t_l}$ determine the column. For $1\le i\le l$, put
\[
 h=(\text{row},a_{t_1},\ldots,a_{t_{i-1}}).
\]
This history determines $a_{v_i}$. By Lemma~\ref{lem:operator}(ii)
we may omit all digits outside $\Gamma$ in bounding $\|V_0\|$ from above.

Even with $h$ and $a=a_{t_i}$ fixed, the values $\beta^j x$
for $v_i\le j<t_i$ may depend on the later choices $a_{t_k}$, $k>i$. Replacing $\beta^{t_i}x$ by $a$ may increase the cost.
For example, take $\beta=3/2$ and $[v_i,t_i)=[0,2)$.
The errors are $2a_{j+1}-3a_j$, and the two choices give
\[
\begin{array}{c|c|c|c}
 \beta^2 x&(a_0,a_1,a_2)&(e_0,e_1)&\text{cost}\\ \hline
 2/3 &(0,0,1)&(0,2)&1\\
 1 &(0,1,1)&(2,-1)&2
\end{array}
\]

For each pair $(h,a)$ that occurs we choose a column $x(h,a)$
before sampling the digits. We use its phases on this interval
for every column $x$ with the same pair. Since $\beta^{t_i}x,\beta^{t_i}x(h,a)\in[a-1/2,a+1/2)$,
for $v_i\le j<t_i$ we have
\[
   |\beta^j x-\beta^j x(h,a)|
   =\lambda^{t_i-j}|\beta^{t_i}x-\beta^{t_i}x(h,a)|
   <\lambda^{t_i-j}.
\]
Thus by Lemma~\ref{lem:operator}(ii), restoring the original
phases on the $l$ intervals increases the norm by a factor of at
most $e^{C_\lambda l}$.

For each interval $[v_i,t_i)$, we form an array with one row for each $h$.
The columns in row $h$ correspond to the possible integers $a$.
The starting points are $\beta^{v_i}x(h,a)$.
Here $h$ determines $a_{v_i}(x(h,a))$,
and $a_{t_i}(x(h,a))=a$. The record fixes
\[
               q_i=\lceil\A([v_i,t_i),x)\rceil .
\]
Each representative has cost at most $q_i$, since rounding uses
the original sites through $t_i+d-1$. All rows $h$ use the same digits $(D_j)_{v_i\le j<t_i}$. Hence the array has norm at most $e^{\Psi(q_i)}$.

For $i\ne k$, we have $[v_i,t_i)\cap[v_k,t_k)=\varnothing$. The $i$th factor
\[
 e\left(\sum_{j=v_i}^{t_i-1}D_j\beta^j x(h,a)\right)
\]
depends only on $h$, $a$ and $(D_j)_{v_i\le j<t_i}$. Lemma~\ref{lem:operator}(iii) and
\eqref{eq:costgrowth} give
\[
   \log\|V_0\|\le C_\lambda l+\sum_{i=1}^l\Psi(q_i)
   \le (\gamma+\xi)\sum_{i=1}^l q_i+(A_\xi+C_\lambda)l .
\]
For every column in the record, rounding each interval cost up to
an integer gives $\sum_{i=1}^l q_i\le\A(\Gamma,x)+l$.

\stage{Step 3. Choice of parameters}
We take $\xi=\gamma\tau/16$ and fix $A_\xi$ in
\eqref{eq:costgrowth}. By \eqref{eq:records} we can choose $R$
large, then $\delta$ small and then $K>C_*$ large enough that,
for $k\ge K$,
\[
   \tfrac12\log(2D)\le\xi k,\qquad
   \frac{2}{K}(A_\xi+C_\lambda+\gamma+\xi)\le\xi .
\]
Finally we take $W$ large enough for Lemma~\ref{lem:record}.
Neither bound increases with $W$. Eventually
$\log\|V\|\ge(\gamma-\xi)k$. Combining \eqref{eq:recordnorm} with
the upper bound and $l\le 1+k/K\le 2k/K$ gives
\[
   (\gamma-2\xi)k\le\log\|V_0\|
      \le (\gamma+\xi)\A(\Gamma,x)+\xi k .
\]
The left side exceeds $\gamma k/2$. For every retained column,
\[
   \A([0,N)\setminus\Gamma,x)
   \le k-\A(\Gamma,x)\le\frac{4\xi}{\gamma+\xi}\,k<\tau k .
\]
By Lemma~\ref{lem:record}, $|\Gamma|\le(2H+3)Wk/K$, with $H$ as in
\eqref{eq:H}. We may therefore take $M_\tau=(2H+3)W/K$.
\end{proof}

The restriction leaves the original digits and phases unchanged.
Since $k/N\to0$, we have $|\Gamma|/N\to0$ for each fixed $\tau$.
In the next estimate we allow $M_\tau$ to grow as $\tau$ decreases.

\section{Adding phases with random shifts and signs}\label{sec:add}

Proposition~\ref{prop:concentration} gives a set $\Gamma$ outside
which the cost of each column is at most $\tau k$. We now translate
several copies of the array independently and add their phases
with random signs. At a given step of one translated set, the
probability of meeting another translated set is small if we take
few enough copies. When exactly one copy is marked, its error is
determined by the sum of the errors and the errors of the other
copies. This lets us apply the length estimate of
Lemma~\ref{lem:operator}(iv) once to the sum.

\begin{proposition}\label{prop:add}
We fix $2\le s<\infty$ and a nonempty compact set $\mathcal J$ as in
\eqref{eq:biascompact}. Let $0<\tau<1/2$ and $0\le M<\infty$.
We consider a sequence of nonempty arrays $V$ in \eqref{eq:joint-array}
with $v\in\mathcal J$, length $N$ and integer cost
bound $k$, where $k\to\infty$ and $k/N\to0$. Suppose that for
each array there is a common set $\Gamma\subset[0,N)$ such that
$|\Gamma|\le Mk$ and every column satisfies
\[
 \A([0,N),x)\le k,\qquad \A([0,N)\setminus\Gamma,x)\le\tau k.
\]
For every sufficiently large integer $R$, with $\sigma_R$ from
Lemma~\ref{lem:list},
\begin{equation}\label{eq:add}
 \limsup_{k\to\infty}\frac{\log\|V\|}{k}
 \le C_{\mathcal J}\tau+C\sigma_R+C_R\tau\log(2/\tau).
\end{equation}
Here the upper limit is taken along the sequence. The constants
are independent of $M$ and $\tau$.
\end{proposition}

We allow the number of copies to depend on $M$. The estimates
in Section~\ref{sec:recover} will show why $M$ does not occur in
\eqref{eq:add}. Throughout this proof $C$ may depend on $\beta,s$.
Subscripts indicate any further dependence.

\subsection{Choosing \texorpdfstring{$s_i$ and $\epsilon_i$}{si and epsilon i} at random}\label{sec:displacements}

First we enlarge $\Gamma$ to account for the geometric terms in
\eqref{eq:res} and for the extra sites of the recurrence.

For a positive integer $b_0$ with $\kappa_0^{b_0}\le\tau$ we mark
\[
 A=\{j\in[0,N):\dist(j,\Gamma\cup\{0,N\})\le b_0+d\}.
\]
With $D_*=(2b_0+2d+1)(2+M)$ we have $|A|\le D_*k$ for $k\ge1$.
For each $x$, put $z_j=\beta^jx-\lfloor\beta^jx+1/2\rfloor$. We put $r_j=\sum_{h=0}^d|z_{j+h}|^2$ for $0\le j<N$.
We claim that
\begin{equation}\label{eq:marked-weights}
      \sum_{j=0}^{N-1}r_j\le Ck,\qquad
      \sum_{j\in[0,N)\setminus A}r_j\le C\tau k.
\end{equation}
The first bound follows from \eqref{eq:summable} since $k\ge1$.
For the second, apply \eqref{eq:res} on $[0,N)$. There are at most $\tau k$
indices $j\notin\Gamma$ with $e_j\ne0$. Each contributes a
bounded geometric sum. Errors inside $\Gamma$ and the two endpoints
contribute only tails starting at least $b_0$ steps away. Their
total contribution is $O((k+2)\kappa_0^{b_0})=O(\tau k)$. If $j\in[0,N)\setminus A$ and $0\le h\le d$, then
\[
 \dist(j+h,\Gamma\cup\{0,N\})
 \ge \dist(j,\Gamma\cup\{0,N\})-h>b_0.
\]
Thus the bound applies to roots with $|\alpha|<1$ and to those
with $|\alpha|>1$. Since $N-j>b_0+d$, we also have
$j+h\in[0,N)\setminus\Gamma$. Each $i=j+h$ occurs at most $d+1$ times. Thus, by
\eqref{eq:pathcost},
\[
 \sum_{j\in[0,N)\setminus A}\sum_{h=0}^d \nu_{j+h}
 \le (d+1)\sum_{i\in[0,N)\setminus\Gamma}\nu_i
 \le (d+1)\tau k.
\]

We may increase $D_*$ by a constant depending only on $\beta$ to
ensure $V_*\le1$ in the proof of Lemma~\ref{lem:retainsigns}. Set
\begin{equation}\label{eq:copies}
  \delta=(\tau/D_*)^2,\qquad m=\lfloor\delta N/k\rfloor,\qquad K=mk.
\end{equation}
Since $k/N\to0$, eventually $m\ge1$ and $\delta/2\le K/N\le\delta$.
For $1\le i\le m$, we choose displacements $s_i$ uniformly from
$\{0,\ldots,N-1\}$ and signs $\epsilon_i$ uniformly from $\{-1,1\}$,
all independently.

We put $j_i(t)=t-s_i$. For each $t\in[0,2N)$, define the sets $I_t^*$ and
$\mathcal M_t\subseteq I_t^*$ by
\[
 I_t^*=\{1\le i\le m:0\le j_i(t)<N\},\qquad
 \mathcal M_t=\{i\in I_t^*:j_i(t)\in A\}.
\]
We put $O=\{0\le t<2N:|\mathcal M_t|=1\}$. For $t\in O$ we write $\mathcal M_t=\{i(t)\}$.
We separate this copy from the others by putting
\[
 \mathcal B_t=
 \begin{cases}
 I_t^*\setminus\{i(t)\},& t\in O,\\
 I_t^*,&t\notin O .
 \end{cases}
\]
These sets depend only on the displacements. Each copy has $|A|$
marks, so $|O|\le m|A|\le D_*K$.

\begin{center}
\begin{minipage}{\linewidth}
\centering
\begin{tikzpicture}[x=14pt,y=19pt,font=\small]
\node[anchor=east] at (-.25,1) {Time $t$};
\foreach \ttime in {0,...,23}
  \node[font=\scriptsize] at (\ttime+.5,1) {\ttime};
\foreach \copyid/\offsettime/\level in {1/0/0,2/3/-1,3/7/-2}{
  \node[anchor=east] at (-.25,\level) {Copy \copyid};
  \foreach \localtime in {0,...,11}
    \draw[draw=black!35,fill=black!4]
      (\offsettime+\localtime,\level-.35) rectangle ++(1,.70);
  \foreach \localtime in {0,1,2,9,10,11}{
    \fill[ink] (\offsettime+\localtime,\level-.35) rectangle ++(1,.70);
    \fill[white] (\offsettime+\localtime+.5,\level) circle[radius=1.15pt];
  }
}
\node[anchor=east] at (-.25,-3.13) {$|\mathcal M_t|$};
\foreach \ttime in {6,15,19,20,21,22,23}
  \node[font=\scriptsize] at (\ttime+.5,-3.13) {0};
\foreach \ttime in {0,1,2,3,4,5,7,8,10,11,12,13,14,16,17,18}{
  \fill[sea] (\ttime,-3.49) rectangle ++(1,.72);
  \node[white,font=\scriptsize\bfseries] at (\ttime+.5,-3.13) {1};
}
\fill[black!17] (9,-3.49) rectangle ++(1,.72);
\node[font=\scriptsize\bfseries] at (9.5,-3.13) {2};
\draw[sea,thick] (8,.43) rectangle (9,-2.43);
\draw[ink,thick,dashed] (9,.43) rectangle (10,-2.43);
\end{tikzpicture}

\smallskip
\begin{minipage}{.94\linewidth}\small
\textbf{Counting marks.} To illustrate the counting rule alone,
we take $N=12$, $(s_1,s_2,s_3)=(0,3,7)$ and the marking set
$A=\{0,1,2,9,10,11\}$ without imposing the preceding parameter bounds.
Dots indicate marks. At $t=8$, only copy $3$ is marked, so
$\mathcal B_8=\{1,2\}$. At $t=9$, copies $1$ and $3$ are marked,
so $\mathcal B_9=\{1,2,3\}$.
\end{minipage}
\end{minipage}
\end{center}

\subsection{A probability on column tuples independent of the signs}

To average over the signs, we use the same probability measure
$\pi$ on $m$-tuples of columns for every choice of signs.
The set $\mathcal F$ of tuples we retain may depend on the signs.
Lemma~\ref{lem:tensor} gives a lower bound for the norm after
restriction to $\mathcal F$ in terms of $\pi(\mathcal F)$.

\phantomsection\label{idx:product}For a fixed choice of signs,
we form an array $\cP$ from $m$ copies of $V$ evaluated on
independent digit words. Its rows are indexed by $m$-tuples
of rows of $V$. Each entry is the product of the corresponding
entries of the $m$ copies, with the $i$th factor conjugated
if $\epsilon_i=-1$. This replaces the phase $\beta^j x_i$
by $\epsilon_i\beta^j x_i$ without changing the law of the
digit words.

Include the row in the label $x$. Choose $c=(c_x)$ such that
\[
 \|c\|_2=1,\qquad \|Vc\|_{L^q(\ell^2)}=\|V\|.
\]
On labelled tuples put
\begin{equation}\label{eq:column-law}
              \pi(x_1,\ldots,x_m)=\prod_{i=1}^m |c_{x_i}|^2.
\end{equation}
\begin{lemma}\label{lem:tensor}
Let $V$ be as in Proposition~\ref{prop:add}.
Let $c$ satisfy $\|c\|_2=1$ and $\|Vc\|_{L^q(\ell^2)}=\|V\|$,
and define $\pi$ by \eqref{eq:column-law}. Let $\cP$ be the product of $m$ copies of $V$ on independent
words, conjugating the factors with negative signs. For any set
$\mathcal F$ of column tuples and any choice of signs, the
restriction $\cP_{\mathcal F}$ satisfies
\begin{equation}\label{eq:tensor}
          \|\cP_{\mathcal F}\|\ge \|V\|^m\sqrt{\pi(\mathcal F)} .
\end{equation}
\end{lemma}
\begin{proof}
Let $1/q+1/q'=1$, with $q'=\infty$ for $q=1$.
By finite dimensionality, we choose $g$ such that
\[
   \|g\|_{L^{q'}(\ell^2)}=1,\qquad \langle Vc,g\rangle=\|V\|.
\]
We take the pairing linear in its first argument. By \eqref{eq:norming},
$\langle V\mathbf e_x,g\rangle=\|V\|\overline{c_x}$ for each
coordinate vector $\mathbf e_x$. For a conjugated factor, we use
$\bar g,\bar c$ and the conjugate identity. We put
\[
 (g_i,c_i)=
 \begin{cases}
   (g,c),&\epsilon_i=1,\\
   (\bar g,\bar c),&\epsilon_i=-1,
 \end{cases}
 \qquad G=\bigotimes_{i=1}^m g_i,\qquad c^*=\bigotimes_{i=1}^m c_i .
\]
At each tuple of words the Euclidean norm of $G$ over row tuples
is the product of the individual norms. Independence gives
$\|G\|_{L^{q'}(\ell^2)}=1$, also when $q'=\infty$.
Multiplying the coordinate identities yields
\[
    \langle\cP(c^*\ind_{\mathcal F}),G\rangle
          =\|V\|^m\sum_{\mathbf x\in\mathcal F}|c^*_{\mathbf x}|^2
          =\|V\|^m\pi(\mathcal F).
\]
Since $\|c^*\ind_{\mathcal F}\|_2=\sqrt{\pi(\mathcal F)}$,
division gives \eqref{eq:tensor} when $\pi(\mathcal F)>0$.
For $\pi(\mathcal F)=0$ the bound is immediate.
\end{proof}

We take the tuple with law $\pi$ independently of signs and displacements.
The set retained below can depend on all the chosen signs and
displacements. We do not need $c^*$ to maximize the product norm.

\subsection{Bounds for
\texorpdfstring{$L_0+L_{\rm out}$, $L_1$ and $L_2$}
{L0 + Lout, L1 and L2}}\label{sec:cuts}

Fix $(x_1,\ldots,x_m)$. Set $z_{i,j}=\beta^jx_i-\lfloor\beta^jx_i+1/2\rfloor$ and $r_{i,j}=\sum_{h=0}^d\lvert z_{i,j+h}\rvert^2$. We write
\[
   l_t=\sum_{i\in\mathcal B_t}r_{i,j_i(t)},\qquad
   \zeta_t=\sum_{i\in\mathcal B_t}\epsilon_i z_{i,j_i(t)}.
\]
Thus the sum defining $\zeta_t$ runs over $I_t^*$,
with the term indexed by $i(t)$ omitted when $t\in O$. We use $L_0$ to count the extra errors and $L_1$ to compare
phases at $t\in O$. We use $L_{\rm out}$ to bound
\[
 \prod_{t\in[0,2N)\setminus O}|1-v+v e(\zeta_t)|^{-1}.
\]
We put
\begin{equation}\label{eq:residual-totals}
 L_0=\sum_{t=0}^{2N-1} l_t,\qquad
 L_{\rm out}=\sum_{t\in[0,2N)\setminus O}\zeta_t^2,\qquad
 L_1=\sum_{t\in O}\zeta_t^2 .
\end{equation}
Conditional on the displacements, independence and symmetry give
$\E_\epsilon\zeta_t^2=\sum_{i\in\mathcal B_t}z_{i,j_i(t)}^2\le l_t$.

For each local step of a copy, we condition on its own displacement.
The probability of a mark from another copy at that time is at
most $(m-1)|A|/N\le D_*\delta$. By \eqref{eq:marked-weights}, the contribution to $L_0$
from steps with $j_i(t)\notin A$ is at most $C\tau K$.
A step with $j_i(t)\in A$ contributes to $L_0$ only if
$|\mathcal M_t|\ge2$. In
$\sum_{t\in O} l_t$ every contribution requires a mark from
another copy. Since the total of the weights before any steps
are removed is at most $CK$, we obtain
\begin{equation}\label{eq:interference}
 \E(L_0+L_{\rm out})\le C(\tau+D_*\delta)K,\qquad
 \E L_1\le C D_*\delta K .
\end{equation}

We cut $[0,2N)$ at every $s_i$ and $s_i+N$. Let $\I$ be the resulting
collection of $l\le2m+1$ nonempty intervals $I=[a,b)$. Put $I^*=I_a^*$. Then
\[
 I_t^*=I^*=\{1\le i\le m:s_i\le a<s_i+N\}
 \qquad(a\le t<b).
\]
The set $I^*$ may be empty.
Independently of all previous choices, we choose one threshold $u$
uniformly on $[1/2,3/5]$ for all copies and intervals. We put
$a'_{i,j}=[\epsilon_i\beta^j x_i]_u$ for $0\le j<N+d$.
For $I=[a,b)\in\I$ and $a\le t<b+d$ we set
\begin{align}
 y_{I,t}&=\sum_{i\in I^*}\epsilon_i\beta^{t-s_i}x_i,
 & B_{I,t}&=[y_{I,t}]_u,\notag\\
 \mathfrak c_{I,t}&=B_{I,t}-\sum_{i\in I^*}a'_{i,t-s_i},
 & L_2&=\sum_{[a,b)\in\I}\sum_{t=a}^{b+d-1}|\mathfrak c_{I,t}| .
 \label{eq:sum-carry}
\end{align}
Thus $\mathfrak c_{I,t}\in\Z$.
The same $I^*$ is used through all $d$ extra sites, even when
other copies enter or leave at $b$. This is what lets us add the
errors up to the last step of $I$.

\begin{lemma}\label{lem:retainsigns}
For a sequence as in Proposition~\ref{prop:add}, take $m,K,\delta$
as in \eqref{eq:copies} and $\pi$ as in \eqref{eq:column-law}.
For all sufficiently large $k$ in the sequence, one can choose
displacements, signs, a threshold $u$ and a set $\mathcal F$ of
tuples with $\pi(\mathcal F)\ge1/2$. For these choices and all
tuples in $\mathcal F$, the sums in
\eqref{eq:residual-totals} and \eqref{eq:sum-carry} satisfy
\begin{equation}\label{eq:retainsigns}
 L_0+L_{\rm out}\le C\tau K,\qquad L_1\le CD_*\delta K,\qquad
 L_2\le C\sqrt\delta K .
\end{equation}
\end{lemma}
\begin{proof}
In view of \eqref{eq:interference}, the remaining estimate is for $\E L_2$.

\stage{Step 1. Proving $\E L_2\le C\sqrt{\delta}\,K$}
We assign a term of $L_2$ at time $t$ from $I=[a,b)$ to the step
$w=\min(t,b-1)$. For fixed $t$, different intervals give distinct
steps $w$. Sum over all deterministic pairs
\[
           0\le t<2N+d,\qquad w\in[t-d,t]\cap[0,2N).
\]
This avoids conditioning on a cut, which could destroy independence
of the displacements.

We fix a column tuple and a pair $(t,w)$. We put
\[
 b_i=
 \begin{cases}
 z_{i,t-s_i},&0\le w-s_i<N,\\
 0,&\text{otherwise}.
 \end{cases}
\]
Each nonzero term uses a site in $[0,N+d)$.
The displacements are independent, so the $b_i$ are independent.
We have $|b_i|\le1/2$. By \eqref{eq:summable},
\[
 V_*=\sum_{i=1}^m\E b_i^2
 \le \frac1N\sum_{i=1}^m\sum_{j=0}^{N+d-1}|z_{i,j}|^2
 \le Cmk/N\le C\delta\le1.
\]
The last inequality holds by taking $D_*$ large enough initially.
For every deterministic pair $(t,w)$ in the indicated range, put
\[
 C_{t,w}=\left[\sum_{i=1}^m\epsilon_i b_i\right]_u
                  -\sum_{i=1}^m[\epsilon_i b_i]_u .
\]
Whenever a term from $I$ is assigned to $(t,w)$, we have $I^*=I_w^*$.
Translation invariance of rounding under integer shifts then gives
$\mathfrak c_{I,t}=C_{t,w}$. Since the assignment is injective,
$L_2\le\sum_{t,w}|C_{t,w}|$ for every realization.
Lemma~\ref{lem:carry} gives $\E|C_{t,w}|\le CV_*^{3/2}$.
For each fixed pair $(t,w)$ we only need
$b_1,\ldots,b_m,\epsilon_1,\ldots,\epsilon_m,u$ to be mutually
independent. Thus we can use the same $u$ for all pairs and
the same $\epsilon_i$ at every step of copy $i$. There are at most $(2N+d)(d+1)$ pairs, so
\[
       \E L_2\le C(2N+d)(d+1)\delta^{3/2}
                     \le C\sqrt\delta K .
\]
\stage{Step 2. A set of tuples of large probability}
Since $D_*\delta\le\tau$, \eqref{eq:interference} and the bound
on $\E L_2$ give
\[
 \E Y\le C,\qquad
 Y=\frac{L_0+L_{\rm out}}{\tau K}
       +\frac{L_1}{D_*\delta K}+\frac{L_2}{\sqrt\delta K}.
\]
We average also over the tuple with law $\pi$. We fix the displacements,
signs and threshold so that $\E_\pi Y\le C$.
By Markov's inequality, $\mathcal F=\{Y\le2C\}$ has
$\pi(\mathcal F)\ge1/2$. Each summand is nonnegative, proving
\eqref{eq:retainsigns}.
\end{proof}

\section{Recovering the individual columns}\label{sec:recover}

Lemma~\ref{lem:retainsigns} allows us to fix the displacements,
signs, threshold and set $\mathcal F$ of tuples. We now prove
Proposition~\ref{prop:add}. We replace the independent digit
words by one word and bound the norm of the resulting array
from below. For an upper bound we count the tuples that give the
same value of $B_{I,b}$ for each $I=[a,b)\in\I$.

\subsection{Comparison with a single digit word}

Let $D_t$, $0\le t<2N$, be independent digits of bias $v$.
On the tuples in $\mathcal F$,  we define the array $W$ with the same
rows as $\cP_{\mathcal F}$ and entries
\[
                   e\left(\sum_{I\in\I}\sum_{t\in I}D_t y_{I,t}\right).
\]
We write $W_O$ for the same array using just the steps in $O$.
From $\cP_{\mathcal F}$ delete all digits except the selected
one of copy $i(t)$ at each $t\in O$, obtaining $W_{\rm sel}$. These are
distinct independent digits, so they can be represented by the
corresponding $D_t$. Lemma~\ref{lem:operator}(ii) gives
$\|\cP_{\mathcal F}\|\le\|W_{\rm sel}\|$.

\lead{Times outside $O$.}
For each $x\in\mathcal F$, put
\[
 M_x=\prod_{I\in\I}\prod_{t\in I\setminus O}
       \big(1-v+v e(y_{I,t})\big),
\]
where the phases $y_{I,t}$ correspond to $x$.
Since $\E e(D_t y)=1-v+v e(y)$, independence gives
\[
 \E[Wc\mid(D_t)_{t\in O}]=W_O c',
 \qquad c'_x=M_xc_x,
\]
for every coefficient vector $c$.
Here we use $v\ne1/2$.
Each factor has modulus at least $|1-2v|\ge\min_{w\in\cJ}|1-2w|>0$ and
\[
        -\log |1-v+v e(y)|\le C_{\cJ}\dist(y,\Z)^2 .
\]
Indeed the squared modulus equals $1-4v(1-v)\sin^2(\pi y)$
and $\log$ is Lipschitz on the range of these squared moduli.
For $t\notin O$ we have $y_{I,t}=\zeta_t$ modulo one.
By \eqref{eq:retainsigns},
\[
 |M_x|^{-1}\le \exp(C_{\cJ}L_{\rm out})
             \le \exp(C'_{\cJ}\tau K).
\]
Replacing $c_x$ by $c_x/M_x$ in the conditional expectation
identity and using the contraction property of conditional
expectation on $L^q(\ell^2)$, we obtain
\[
 \|W_O\|\le e^{C'_{\cJ}\tau K}\|W\|.
\]

\lead{Times in $O$.}
For a tuple $x\in\mathcal F$ we write $\zeta_{t,x}$ for $\zeta_t$.
To obtain $W_{\rm sel}$ from $W_O$, we remove the phase
$\zeta_{t,x}$ modulo one at each $t\in O$. This multiplies the
entry by $1+d_{tx}D_t$ with $d_{tx}=e(-\zeta_{t,x})-1$.
Since $|d_{tx}|\le 2\pi|\zeta_{t,x}|$, we have
\[
 \sum_{t\in O}|d_{tx}|^2\le4\pi^2 L_1\le C D_*\delta K.
\]
We apply \eqref{eq:change} with $U=O$ and $a=\sqrt{\delta}$.
Since $|O|\le D_*K$, the exponent there satisfies
\[
       (|O|a+E_*/a)/2\le C D_*\sqrt{\delta}K=C\tau K .
\]
Together with \eqref{eq:tensor} and $\pi(\mathcal F)\ge1/2$ this gives
\begin{equation}\label{eq:compare}
       \|V\|^m/\sqrt2\le\|W_{\rm sel}\|\le e^{C_{\cJ}\tau K}\|W\|.
\end{equation}
If we applied \eqref{eq:change} to all $2N$ times, the exponent
divided by $K$ would contain $N\sqrt\delta/K\ge1/\sqrt\delta$.

\subsection{Recovery of the errors on one interval}

We fix a tuple of rows and an interval $I=[a,b)\in\I$.
For each $i\in I^*$, suppose we know
\begin{enumerate}[label=\textup{(\roman*)}]
\item $(a'_{i,j_i(a)},\ldots,a'_{i,j_i(a)+d-1})$,
\item the list for $i$ from Lemma~\ref{lem:list},
\item the integer $n_i(j_i(a))$, where
\[
 n_i(j)=\#\{0\le k<j:e'_{i,k}\ne0\},
 \qquad 0\le j\le N.
\]
\end{enumerate}
At time $a$ we also keep the count
\[
 \sum_{t=0}^{a-1}|\mathcal R_t|,
\]
where $\mathcal R_t$ is defined below. This sum includes
the contributions of copies that have already ended.
This count starts at zero. We update it during reconstruction,
so we need not record it separately.
Suppose also that $B_{I,t}$ and $\mathfrak c_{I,t}$ are given for
$a\le t<b+d$.
For $t\in I$, the errors $e'_{i,j_i(t)}$ of \eqref{eq:patherror}
then satisfy
\begin{equation}\label{eq:summederrors}
 \sum_{i\in I^*}e'_{i,j_i(t)}
   =\sum_{h=0}^d u_h\big(B_{I,t+h}-\mathfrak c_{I,t+h}\big).
\end{equation}
Indeed, by \eqref{eq:sum-carry}, $B_{I,t+h}-\mathfrak c_{I,t+h}$
is the sum of the individual shifted labels over the same set
$I^*$ for every $0\le h\le d$.

For $1\le i\le m$, let $D_j^{(i)}$ and $\act^{(i)}$
denote $D_j$ and $\act$ in \eqref{eq:rankrule}
for the sequence $(a'_{i,j})_{0\le j<N+d}$.

For $0\le t<2N$, put
\[
 \mathcal R_t=
 \left\{i\in I_t^*:
 D_{j_i(t)}^{(i)}\le R
 \text{ or }j_i(t)\notin\act^{(i)}
 \right\}.
\]
For each $i\in\mathcal R_t$, put
\[
 g(t,i)=
 \sum_{\ell=0}^{t-1}|\mathcal R_\ell|
 +\#\{k\in\mathcal R_t:k\le i\}.
\]
We record the set
\[
 \left\{
 \bigl(g(t,i),e'_{i,j_i(t)}\bigr):
 \begin{array}{l}
 0\le t<2N,\\
 i\in\mathcal R_t\cap\mathcal B_t,\\
 e'_{i,j_i(t)}\ne0
 \end{array}
 \right\}.
\]

For each $i\in I_t^*$, put $j=j_i(t)$.
We already know
\[
 a'_{i,j},\ldots,a'_{i,j+d-1}.
\]
Using these integers and $N$, we check whether $j$
satisfies \eqref{eq:rankrule} for sequence $i$.
This determines $\mathcal R_t$ before we read
$e'_{i,j_i(t)}$ for any $i\in I_t^*$.
For each $i\in\mathcal R_t$, we have
\[
 g(t,i)=
 \sum_{s=0}^{t-1}|\mathcal R_s|
 +\#\{k\in\mathcal R_t:k\le i\}.
\]

For $i\in I_t^*\setminus\mathcal R_t$, Lemma~\ref{lem:list}
gives $e'_{i,j_i(t)}$ from the list.
For $i\in\mathcal R_t\cap\mathcal B_t$, use the value recorded
with $g(t,i)$, or $0$ if no value was recorded.

If $t\in O$ and $i(t)\in\mathcal R_t$, only
$e'_{i(t),j_{i(t)}(t)}$ remains to be determined.
Then \eqref{eq:summederrors} gives
\[
 e'_{i(t),j_{i(t)}(t)}
   =\sum_{h=0}^d u_h(B_{I,t+h}-\mathfrak c_{I,t+h})
      -\sum_{i\in\mathcal B_t}e'_{i,j_i(t)} .
\]
For $t\in I$ and $i\in I^*$, put $j=j_i(t)$.
By \eqref{eq:recoverlabel},
\[
 a'_{i,j+d}
 =\frac{e'_{i,j}-\sum_{h=0}^{d-1}u_h a'_{i,j+h}}{u_d}
 \in\Z.
\]
We also have
\[
 n_i(j+1)=
 \begin{cases}
 n_i(j)+1,& e'_{i,j}\ne0,\\
 n_i(j),& e'_{i,j}=0.
 \end{cases}
\]

If $s_i<b<s_i+N$, put $j=b-s_i$. We have determined
\[
 (a'_{i,j},\ldots,a'_{i,j+d-1}),\qquad
 n_i(j)=\#\{0\le k<j:e'_{i,k}\ne0\}.
\]
If $s_i=b$, then $j_i(b)=0$, and we use
\[
 (a'_{i,0},\ldots,a'_{i,d-1}),\qquad n_i(0)=0.
\]
When copy $i$ leaves, we know $a'_{i,N}$. Giving the correction
$a_{i,N}-\epsilon_i a'_{i,N}$ determines $a_{i,N}$, which identifies the column in its row.
At each cut $b$, we keep the total
$\sum_{t=0}^{b-1}\lvert\mathcal R_t\rvert$.
For each $i$ with $s_i<b<s_i+N$, we also keep $n_i(b-s_i)$.

\subsection{Counting the data}

We use one record per tuple of columns, taking all intervals in
order. We count the possible records across all row tuples together.
The displacements, signs and threshold are fixed. Given the row
tuple and the record, it will suffice to specify one integer
$B_{I,b}$ per interval $I=[a,b)$.

\lead{Individual data.}
For each copy, we record the initial shifted labels as offsets from
$\lfloor\epsilon_i\beta^j a_{i,0}\rfloor$ for $0\le j<d$.
The offsets are bounded in terms of $\beta$ since
$|x_i-a_{i,0}|\le1/2$. Include $a_{i,N}-\epsilon_i a'_{i,N}\in\{-1,0,1\}$
as in \eqref{eq:shifts} and the full list padded to
$B_{\rm rank}(k+1)$ slots. By Lemma~\ref{lem:list} the logarithm
of the number of choices is at most $C\sigma_R K+Cm$.

\lead{The integers $\mathfrak c_{I,t}$.}
We record $\mathfrak c_{I,t}$ for $I=[a,b)\in\I$ and $a\le t<b+d$.
For $b\le t<b+d$, we still use $I^*=I_a^*$ in \eqref{eq:sum-carry}. There are $2N+dl\le CK/\delta$ entries with total
absolute value $L_2\le C\sqrt\delta K$. Let $n$ be the number of possible sequences. Each has weight
$(\delta^2)^{L_2}\ge(\delta^2)^{C\sqrt\delta K}$. Thus
\[
 n(\delta^2)^{C\sqrt\delta K}
 \le \left(\sum_{c\in\Z}(\delta^2)^{|c|}\right)^{2N+dl}
 =\left(\frac{1+\delta^2}{1-\delta^2}\right)^{2N+dl}.
\]
Taking logarithms gives
\[
 \log n\le 2C\sqrt\delta K\log(1/\delta)
 +(2N+dl)\log\frac{1+\delta^2}{1-\delta^2}
 \le C'\sqrt\delta K\log(2/\delta).
\]

\lead{The indices $g(t,i)$.}
By Lemma~\ref{lem:rank},
\[
 \#\{g(t,i):0\le t<2N,\ i\in\mathcal R_t\}
 =\sum_{t=0}^{2N-1}|\mathcal R_t|
 \le C(R+1)K.
\]
For every recorded error, \eqref{eq:shifts} gives
$1\le |e'_{i,j}|^2\le (3E/2)^2r_{i,j}$. Thus the number recorded
is at most $(3E/2)^2L_0\le C\tau K$ by \eqref{eq:retainsigns}.
We give weight one to a missing entry and $\tau$ to each $e\in\{-E,\ldots,-1,1,\ldots,E\}$. We pad each record with missing
entries up to the common bound for the number of ranks. The
logarithm of the number of possibilities is then at most
\[
 C\tau K\log(1/\tau)+C(R+1)K\log(1+2E\tau)
       \le C_R\tau\log(2/\tau) K.
\]

\lead{Sequences $(B_{I,t})_{a\le t<b+d}$.}
Given $B_{I,b}$, the possible values of $y=y_{I,b}$ lie in
$[B_{I,b}+u-1,B_{I,b}+u)$. Each $[\beta^{t-b}y]_u$ is nondecreasing in $y$.
As $y$ increases over this interval, list each distinct sequence
\[
       \big([\beta^{t-b}y]_u\big)_{a\le t<b+d}
\]
once. Each earlier site changes at most
once, the terminal is fixed and site $b+h$ has at most
$\lceil\beta^h\rceil$ jumps for $1\le h<d$. Thus the index to
record has at most $|I|+C_\beta$ possibilities, where
$C_\beta=1+\sum_{h=1}^{d-1}\lceil\beta^h\rceil$.
We record this index for each interval. By concavity of the logarithm,
the logarithm of the number of choices is at most
\[
 l\log(C_\beta+2N/l)\le3m\log(C_\beta+4k/(3\delta)).
\]
Here $l\le3m$, $N/m\le2k/\delta$ and the first expression is
increasing in $l$.

We group identical records across all rows. Given a record and a row
tuple, each successive choice of $B_{I,b}$ determines the whole
string on $I$ by its index. By \eqref{eq:summederrors} and the
reconstruction on each interval, the sequence of these choices
determines the tuple of columns.

\subsection{The norm for one record}

\begin{proof}[Proof of Proposition~\ref{prop:add}]
We estimate the norm on each record and then sum over the records.

\stage{Step 1. Possible values of $B_{I,b}$}
We fix a record and an interval $I=[a,b)$. The row tuple and the values $B_{I',b'}$ for
$I'=[a',b')\in\I$ with $b'\le a$ determine
\[
 (a'_{i,a-s_i},\ldots,a'_{i,a-s_i+d-1})
 \qquad(i\in I^*).
\]
If $s_i=a$, these are $a'_{i,0},\ldots,a'_{i,d-1}$.
Thus, we know
\[
 B_{I,a}=\mathfrak c_{I,a}+\sum_{i\in I^*}a'_{i,a-s_i}.
\]
Thus $y_{I,a}$ lies in an interval of length one. Since
$y_{I,b}=\beta^{|I|}y_{I,a}$, the possible integers $B_{I,b}$ have span at most
$\beta^{|I|}+1\le2\beta^{|I|}$. If $I^*=\varnothing$, then $y_{I,b}=0$ and $B_{I,b}=[0]_u=0$.

\stage{Step 2. The norm on one record}
We replace $y_{I,b}$ by $B_{I,b}$ and use the phases
$\lambda^{b-t}B_{I,b}$ on $I$. The factor on this interval is now
\[
        e\left(B_{I,b}\sum_{t=a}^{b-1}\lambda^{b-t}D_t\right).
\]
It depends only on $B_{I,b}$ and the digits on $I$.
The span estimate in Step~1 allows us to apply
Lemma~\ref{lem:operator}(iv) to all incoming histories together.
For every $\xi>0$ the norm is at most $C_{\xi,\mathcal J}e^{\xi |I|}$.
No estimate of the cost of the sum is needed.

The intervals are disjoint. We can multiply these bounds by
Lemma~\ref{lem:operator}(iii). Since $|y_{I,b}-B_{I,b}|\le1$,
part (ii) bounds the factor for restoring the phases by $e^{C_\lambda l}$.
Thus the norm on this record is at most
\[
 e^{C_\lambda l}\prod_{I\in\I}\big(C_{\xi,\mathcal J}e^{\xi |I|}\big)
     =\exp(2\xi N+C_{\xi,\mathcal J}'l).
\]

\stage{Step 3. Summation over the records}
Let $D$ be the total number of records. By the partition estimate
in Lemma~\ref{lem:operator}(i) the norm of $W$ is bounded by
$\sqrt D$ times this last bound. Taking logarithms in
\eqref{eq:compare} and dividing by $K=mk$ gives
\[
 \frac{\log\|V\|}{k}\le C_{\mathcal J}\tau+\frac{\log(2D)}{2K}
               +4\xi/\delta+3C_{\xi,\mathcal J}'/k .
\]
We set $\xi=\tau\delta$ and take the upper limit along the sequence.
For fixed $\delta$, the terms $Cm$ and
$l\log(C_\beta+2N/l)$ in the bound for $\log D$ satisfy
\[
 \frac{Cm+l\log(C_\beta+2N/l)}{2K}
 \le C'\frac{1+\log(C_\beta+k/\delta)}{k}
 \longrightarrow0 .
\]
Since
$\delta\le\tau^2$, we have
$\sqrt\delta\log(2/\delta)\le C\tau\log(2/\tau)$.
Combining the bounds for the lists, the integers
$\mathfrak c_{I,t}$ and the ranks gives \eqref{eq:add}
with constants independent of $M$.
\end{proof}

\lead{The norm estimate for $v\in\mathcal J$.}
Suppose $\gamma>0$ in \eqref{eq:array-growth}. First  we choose $R$
large enough that $C\sigma_R<\gamma/4$ in \eqref{eq:add}. Then fix $\tau$ small
enough that the remaining terms total less than $\gamma/4$.
We apply Proposition~\ref{prop:concentration} with this $\tau$.
The choice of $R$ in that proof is independent of
the choice of $R$ in \eqref{eq:add}.
The restrictions $V_0$ still have $k/N\to0$, and
Proposition~\ref{prop:add} applies with $M=M_\tau$. It gives
$\limsup_{k\to\infty} k^{-1}\log\|V_0\|<\gamma/2$, contrary to
$\log\|V_0\|\ge\gamma k/2$. Thus $\gamma=0$, and
\eqref{eq:costgrowth} gives \eqref{eq:vector} on every compact
set $\mathcal J$ satisfying \eqref{eq:biascompact}.

\section{The fair bias and the integrability criterion}\label{sec:fair}

To prove \eqref{eq:compare} we divided by $1-v+v e(y)$, which
vanishes at $v=1/2$ for half-integer $y$. For $v\ne v'$, the ratio
$\Prob_v(D=w)/\Prob_{v'}(D=w)$ can grow exponentially
in the length $N$ of $w$. Instead, we compare the norms of
the arrays by analytic continuation. The bound depends on the
sum of squared phases in a column and the number of columns in a
row. This will give the missing case of Theorem~\ref{thm:vec}
and complete the proof of Theorem~\ref{thm:B}.

\begin{theorem}[Extending the bound on $\|V\|_v$ from $U\setminus\{1/2\}$ to $U$]\label{thm:transfer}
Fix $1\le q\le2$. We consider a family of finite arrays $V$ with
row index set $\mathcal R$, columns $\cX_\alpha$ in row $\alpha$,
and norm $\|V\|_v$ as in \eqref{eq:joint-norm}. The entries are
\[
       e\left(\sum_{j=0}^{N-1}D_j t_{j,x}\right),
       \qquad x\in\cX_\alpha,\quad \alpha\in\mathcal R ,
\]
where $x$ includes the row label. All entries use the same word
$D=(D_0,\ldots,D_{N-1})$ of independent digits of bias $v$.
The real numbers $t_{j,x}$ and the index sets do not depend on $v$.
Assign a parameter $k\ge0$ to each array. Assume the following bounds hold with constants
$C_1,C_2$ independent of the array.
\begin{enumerate}[label=\textup{(\roman*)}]
\item $\displaystyle\sum_{j=0}^{N-1} t_{j,x}^2\le C_1(k+1)$ for every
column $x$,
\item $|\cX_\alpha|\le e^{C_2(k+1)}$ for every row $\alpha\in\mathcal R$.
\end{enumerate}
Let $U\subset (0,1)$ be open and invariant under $v\mapsto1-v$.
Assume that for every compact $J\subset U\setminus\{1/2\}$ and
every $\eta>0$, all the arrays satisfy
\[
                     \sup_{v\in J}\|V\|_v\le A_{J,\eta}e^{\eta k}.
\]
Then for every compact $J\subset U$ and every $\eta>0$, the
same bound holds with a constant $A_{J,\eta}$ independent of
the array.
\end{theorem}

\begin{proof}
Complementing the digits replaces each column by its conjugate
times $e(\sum_{j=0}^{N-1}t_{j,x})$. Complex conjugation and multiplication by scalars of modulus
one preserve the $\ell^2$ norm. Hence $\|V\|_v=\|V\|_{1-v}$. By symmetry it suffices to work
on a compact set $\mathcal K\subset U\cap[1/2,1)$.
We put $d_v=1-v$ and $v_z=v+d_vz$. By compactness choose $0<a\le1/2$
so that $v_z\in U$ for $v\in\mathcal K$ and $0\le z\le a$.
For $0<b<a$ the set
\[
 J_b=\{v_z:v\in\mathcal K,\ b\le z\le a\}
       \subset U\cap[(1+b)/2,1)
\]
is compact. The hypothesis applies to $J_b$. We will pass from
$[b,a]$ to $z=0$ using a bound on the unit disk independent of $N$ and $b$.

\stage{Step 1. Centering the columns}
We fix $v\in\mathcal K$ and a unit vector $c$. Let $u_{j,x}=e(t_{j,x})$.
For $0\le z\le a$, we change each zero independently to one with
probability $z$. After averaging, a zero at position $j$ contributes
the factor $1+z(u_{j,x}-1)$. The mean change of phase in column
$x$ is $d_vz\sum_{j=0}^{N-1}t_{j,x}$. Subtracting this mean will
cancel the linear term in the second moment estimate.

Under $\Prob_v$, the digits $D_0,\ldots,D_{N-1}$
are independent and
\[
 \Prob_v(D_j=1)=v,\qquad
 \Prob_v(D_j=0)=1-v,\qquad 0\le j<N.
\]
We set
$X=L^q(\Prob_v;\ell^2(\mathcal R))$ and
$I_{a'}(D)=\{0\le j<N:D_j=a'\}$ for $a'\in\{0,1\}$.
For $z\in\mathbb C$ we define
\begin{align*}
 g_x(z,D)&=\exp\left(-2\pi\ii d_v z\sum_{j=0}^{N-1}t_{j,x}\right)
    \prod_{j\in I_1(D)}u_{j,x}\prod_{j\in I_0(D)}(1+z(u_{j,x}-1)),\\
 F(z)_\alpha(D)&=\sum_{x\in\cX_\alpha} c_x g_x(z,D)
     \qquad(\alpha\in\mathcal R).
\end{align*}
The function $F$ is entire and $F(0)=Vc$.

\stage{Step 2. The bound on the real interval}
For $0\le z\le a$ let $D'$ be the changed word from Step~1.
We use this same word in every row and column. The digits $D'_j$ are independent, with
$\Prob(D'_j=1)=v_z=v+(1-v)z$. Set
\[
 c_x(z)=c_x\exp\left(-2\pi\ii d_v z\sum_{j=0}^{N-1}t_{j,x}\right).
\]
Then $\|c(z)\|_2=1$ and $F(z)(D)=\E[(Vc(z))(D')\mid D]$.
Jensen's inequality gives $\|F(z)\|_X\le\|V\|_{v_z}$. Hence
\begin{equation}\label{eq:realbias}
      \sup_{b\le z\le a}\|F(z)\|_X\le A_{J_b,\eta}e^{\eta k}.
\end{equation}

\stage{Step 3. The bound on the unit disk}
We use independence of the \emph{original} digits. For a single
site write $y=2\pi t_{j,x}$ and $\Delta_y=e^{\ii y}-1$. Its
factor in $\E_v|g_x(z,D)|^2$ is
\begin{align*}
 e^{2d_v y\Im z}\big(v+d_v|1+z\Delta_y|^2\big)
 &\le \exp\left(2d_v\Re\big(z(\Delta_y-\ii y)\big)
                          +d_v |z|^2|\Delta_y|^2\right)\\
 &\le \exp\big(d_v(|z|+|z|^2)y^2\big).
\end{align*}
Indeed $1+t\le e^t$, $|\Delta_y|\le |y|$ and
$|\Delta_y-\ii y|\le y^2/2$ by integration. These estimates hold
for all real $y$ and do not involve division by a Fourier factor.

We multiply these inequalities for $|z|\le1$. Since $q\le2$,
the Cauchy--Schwarz inequality in each row gives, with $C_0=4\pi^2C_1+C_2/2$,
\begin{align*}
 \|F(z)\|_X^2
 &\le \E_v\sum_{\alpha\in\mathcal R}|F(z)_\alpha|^2\\
 &\le \sum_{\alpha\in\mathcal R}
       \left(\sum_{x\in\cX_\alpha}|c_x|^2\right)
       \sum_{x\in\cX_\alpha}\E_v|g_x(z,D)|^2
 \le e^{2C_0(k+1)}.
\end{align*}

\stage{Step 4. The estimate at zero}
We set $D_{\rm Tay}=1+C_0/\log2$ and
$m=\lceil D_{\rm Tay}(k+1)\rceil$. Let $Q$ be the Taylor polynomial
of $F$ at zero of degree at most $m$. Cauchy's estimate bounds the
norm of every coefficient by $e^{C_0(k+1)}$. Thus $Q(0)=F(0)$ and,
since $a\le1/2$,
\[
  \sup_{0\le z\le a}\|F(z)-Q(z)\|_X
  \le e^{C_0(k+1)}\sum_{j=m+1}^\infty 2^{-j}
  =e^{C_0(k+1)}2^{-m}\le1.
\]

For $0<b<a$ we put
\[
 \rho=\frac{\sqrt a+\sqrt b}{\sqrt a-\sqrt b},\qquad
 A(w)=\frac{a+b}2+\frac{a-b}4(w+w^{-1}).
\]
The function $w^m Q(A(w))$ extends to a polynomial. We have
\[
 A(e^{\ii t})=\frac{a+b}2+\frac{a-b}2\cos t\in[b,a],
 \qquad A(-1/\rho)=0 .
\]
If $Q(0)=0$, then $Vc=0$. Otherwise we choose $\ell\in X^*$ with
$\|\ell\|=1$ and $\ell(Q(0))=\|Q(0)\|_X$. We apply the maximum modulus
principle to $\ell(w^m Q(A(w)))$ at $w=-1/\rho$. By \eqref{eq:realbias},
\[
 \rho^{-m}\|Vc\|_X
 \le\sup_{b\le z\le a}\|Q(z)\|_X\le 1+A_{J_b,\eta}e^{\eta k}.
\]
Given $\xi>0$, we put $\eta=\xi/2$. We fix $b>0$ small enough that
$D_{\rm Tay}\log\rho\le\xi/2$, which is possible because
$\rho\to1$ as $b\downarrow0$. The constant $A_{J_b,\eta}$ is now
fixed. Since $m\le D_{\rm Tay}k+D_{\rm Tay}+1$, taking the supremum over unit vectors gives the required
bound with exponent $\xi$.
The argument includes $q=1$ and $q=2$.
\end{proof}

\subsection{From Theorem~\ref{thm:vec} to Theorem~\ref{thm:rest}}

\begin{proof}[Proof of Theorem~\ref{thm:vec}]
We fix $2\le s<\infty$ and put
\[
 q=2(1-1/s),\qquad U=\{v\in(0,1):h_s(v)>\chi\}.
\]
Section~\ref{sec:split} gives continuity in $v$, so $U$ is open.
Replacing each $X_j$ by $1-X_j$ gives
\[
 p_{n,1-v}(z)=p_{n,v}\!\left(\frac{\beta^n-1}{\beta-1}-z\right)
 \qquad(z\in\V_n).
\]
Thus $h_s(1-v)=h_s(v)$.

We take $t_{j,x}=z_j(x)$ in each column. Removing integer parts
leaves the entries unchanged. Equation~\eqref{eq:summable} gives
condition (i) of Theorem~\ref{thm:transfer}, and
Lemma~\ref{lem:list} gives (ii). The required estimate on compact
subsets of $U\setminus\{1/2\}$ follows from Section~\ref{sec:recover}.
Theorem~\ref{thm:transfer} gives \eqref{eq:vector} on every compact
subset of $U$.
\end{proof}

\begin{proof}[Proof of Theorem~\ref{thm:rest}]
Given a finite $\mathcal H\subset E_K$, we choose a common length $N$
by Lemma~\ref{lem:frequencies}. We  group the starts
$x_h=\beta^{1-N}h/T$ according to $h$ modulo $b=\lceil T/\beta\rceil$.
This gives at most $b$ rows. By \eqref{eq:frequencycost} every
column has cost at most $k=\lceil C_3(1+K/4)\rceil$.
We condition on the tail $\sum_{j=N}^{\infty}\lambda^jX_j$.
As in Section~\ref{sec:operator}, set
\[
 c'_h=c_h\,e\left(\frac hT\sum_{j=N}^\infty\lambda^j X_j\right)
 \qquad(h\in\mathcal H).
\]
Since $|c'_h|=|c_h|$, we have $\|c'\|_2=\|c\|_2$.
All rows use the same reversed digits $D_j=X_{N-1-j}$ for $0\le j<N$.
With $\sum_{j=N}^\infty\lambda^j X_j$ fixed, the Cauchy--Schwarz inequality
and Theorem~\ref{thm:vec} give
\[
 \left\|\sum_{\alpha\in\mathcal R}(Vc')_\alpha\right\|_{L^q}
 \le\sqrt b\,\|Vc'\|_{L^q(\ell^2)}
 \le\sqrt b\, C_{\xi,\{v\}}e^{\xi k}\|c\|_2 .
\]
We take $\xi=\eps/C_3$ and average the $q$th powers over the tail.
Since $\xi k\le\eps K/4+\eps(1+1/C_3)$, the constant in
\eqref{eq:rest} is independent of $K$ and $\mathcal H$. This
argument allows frequencies of either sign.
\end{proof}

\subsection{Completion of the proof of Theorem~\ref{thm:B}}\label{sec:proof-B}

\begin{proof}
\emph{Necessity.}
Let $1<r<\infty$. If $\mu_{\lambda,v}$ has an $L^r(\R)$ density,
Proposition~\ref{prop:strictPower} gives $h_r(v)>\chi$.
This excludes equality.

\emph{Sufficiency.}
Assume $h_r(v)>\chi$. Section~\ref{sec:proof-B-low} covers
$1<r\le2$. Let $r>2$. By continuity in the order, we choose a finite
$s>r$ with $h_s(v)>\chi$. Monotonicity gives
\[
             h_2(v)\ge h_r(v)\ge h_s(v)>\chi .
\]
Theorem~\ref{thm:square} gives \eqref{eq:weighted}.
Theorem~\ref{thm:rest} gives \eqref{eq:rest} at $s$ for every
$\eps>0$. Proposition~\ref{prop:gain} now yields
\[
             d\mu_{\lambda,v}=F\,dm,\qquad F\in L^r(m).
\]
The support lies in $[0,T)$, where $dm=dx/T$.
Hence $d\mu_{\lambda,v}=f\,dx$ on $\R$, where
\[
   f(x)=
   \begin{cases}
      F(x)/T,&0\le x<T,\\
      0,&x\notin[0,T).
   \end{cases}
\]
Thus
\[
  \int_{\R}|f(x)|^r\,dx=T^{1-r}\int_{[0,T)}|F(x)|^r\,dm(x)<\infty .
\]
This proves sufficiency for the remaining orders.
\end{proof}

\subsection{Proof of Corollary~\ref{cor:C}}\label{sec:proof-C}

\begin{proof}
\emph{Necessity.}
Suppose that $\mu_{\lambda,v}$ has a density in every $L^r(\R)$,
$1\le r<\infty$. By Theorem~\ref{thm:B}, $h_r(v)>\chi$ for
$1<r<\infty$. Monotonicity and \eqref{eq:minlimit} give
\[
 h_1(v)\ge h_2(v)>\chi,\qquad
 h_\infty(v)=\lim_{r\to\infty}h_r(v)\ge\chi .
\]
The strict inequality need not persist in the limit.

\emph{Sufficiency.}
Suppose $h_1(v)>\chi$ and $h_\infty(v)\ge\chi$.
We fix $1<r<\infty$. Then $h_r(v)\ge h_\infty(v)\ge\chi$.
If $h_r(v)=\chi$, Lemma~\ref{lem:crossing} gives
\[
       \chi\le h_\infty(v)\le h_s(v)<\chi
                       \qquad (r<s<\infty),
\]
a contradiction. Thus $h_r(v)>\chi$ at every finite $r>1$.
By Theorem~\ref{thm:B} each such $r$ gives an $L^r(\R)$ density.
These densities agree almost everywhere and have $L^1$ norm one.
The argument gives no uniform bound on their norms as $r\to\infty$.
\end{proof}

\section{\texorpdfstring{Prescribing the range $1\le r<r_*$ for $L^r$ densities at fixed $\beta$}{Prescribing the range of exponents at fixed beta}}\label{sec:examples}

Theorem~\ref{thm:B} describes all finite integrability exponents
in terms of the rates $h_r(v)$. We fix $\beta=\sqrt\theta$ as in \eqref{eq:quartic} and vary $v$.
Here $[\Q(\beta):\Q]=8$.
To prove Theorem~\ref{thm:cutoffs}, we will find, for each finite
$r>2$, a bias $v_r$ such that $h_1(v_r)>\chi$ and $h_r(v_r)=\chi$.

First we consider any base as in Theorem~\ref{thm:A}. If
$\mu_{\lambda,v}$ is absolutely continuous, then $h_1(v)>\chi$.
When $h_\infty(v)\ge\chi$, Corollary~\ref{cor:C} gives a
density in every finite $L^r(\R)$, $r\ge1$. Otherwise
Lemma~\ref{lem:crossing} gives a unique $r_*>1$ with
$h_{r_*}(v)=\chi$. Let $f$ be the density of $\mu_{\lambda,v}$.
We have $f\in L^1(\R)$ and $\int_\R f(x)\,dx=1$.
Applying Theorem~\ref{thm:B} for $1<r<\infty$ gives
\[
 \{r\in[1,\infty):f\in L^r(\R)\}=[1,r_*).
\]

When all binary word values of each length are distinct,
$h_r(v)=H_r(1-v,v)$. This holds for every rational
$\beta\in(1,2)$, since by Lemma~\ref{lem:split} an exact overlap
would make $\beta$ a rational algebraic integer. In the absence
of exact overlaps the condition for all finite orders reduces to
\[
                     \max(v,1-v)\le\beta^{-1}.
\]
Indeed, $h_\infty=-\log\max(v,1-v)$ and the Shannon entropy
strictly exceeds this unless $v=1/2$, when both equal
$\log2>\chi$. For $\beta\in\Q\cap(1,2)$, this gives the condition in
\cite[Corollary~C]{Rational}. For the nonmonic polynomial in
Example~\ref{ex:quartic}, the one-digit criterion of Theorem~\ref{thm:B} at $v=1/5$ gives
a density in $L^{3/2}(\R)$ whose square has infinite integral.

\lead{Changing the threshold while preserving the rates.}
The separation into even and odd powers in \eqref{eq:parity}
extends to $\beta_m=\theta^{1/m}$ for $m=2^j$, $j\ge1$.
Each $\beta_m$ has minimal polynomial
\[
               T^{4m}-T^{3m}-T^{2m}-T^m+1 .
\]
Section~\ref{sec:split} proves the formula for $m=2$.
Suppose it holds for $m$. Since the polynomial is even,
$-\beta_m$ is a conjugate of $\beta_m$. The real embedding
that sends $\beta_m$ to $-\beta_m$ shows that $\beta_m$
cannot be a square in $\Q(\beta_m)$. Hence
$\beta_{2m}=\sqrt{\beta_m}$ has degree $8m$ over $\Q$,
which proves the formula for $2m$.
Each base has an exact overlap, conjugates on the unit circle,
and a second conjugate $-\beta_m$ of modulus greater than one.

At length $mn$ split the powers into residue classes modulo $m$.
This gives a sum $\sum_{a=0}^{m-1}\beta_m^a A_a$ of independent
terms, where $A_a$ has law $p_n^\theta$. The total determines
each $A_a$ because $[\Q(\beta_m):\Q(\theta)]=m$ and
$A_a\in\Q(\theta)$. Since the $A_a$ are independent, for $1\le r\le\infty$ we have
\[
 H_r(p_{mn}^{\beta_m})
 =H_r\bigl((p_n^\theta)^{\otimes m}\bigr)
 =mH_r(p_n^\theta).
\]
Dividing by $mn$ and letting $n\to\infty$, we obtain
\[
      h_r(\beta_m,v)=h_r(\theta,v),\qquad
      \log\beta_m=\frac{\log\theta}{m}.
\]
For each fixed $0<v<1$, conditioning on the odd powers in base
$\theta$ as in Section~\ref{sec:split} gives
$h_\infty(\theta,v)\ge-\tfrac12\log\max(v,1-v)>0$. For all
sufficiently large $m=2^j$ this exceeds $\log\beta_m$. Thus
Corollary~\ref{cor:C} gives a density in every finite $L^r(\R)$,
$r\ge1$, for $\mu_{\beta_m^{-1},v}$.

For any fixed algebraic contraction and fixed bias, Varj\'u
\cite[Section~1.3.2]{Varju} proved absolute continuity for all
sufficiently high roots of the contraction. In the family above,
Theorems~\ref{thm:A} and~\ref{thm:B} give an exact test for
each $m=2^j$, $j\ge1$, and each $1\le r<\infty$.
The density exists and belongs to $L^r(\R)$ if and only if
$m h_r(\theta,v)>\log\theta$.

\subsection{Keeping two positions out of three}

We return to $\beta=\sqrt\theta$ and write $h_r(v)=h_r(\beta,v)$
and $\chi=\tfrac12\log\theta$. The words $100000001$ and $001010100$
have equal value by \eqref{eq:quartic}. Thus \eqref{eq:split} yields
\begin{equation}\label{eq:strictmerge}
        h_r(v)\le\tfrac19 H_r(p_{9,v})<H_r(1-v,v)
                      \qquad(1<r<\infty).
\end{equation}
The strict inequality holds because merging two positive masses
strictly increases the sum of their $r$th powers. For lower bounds, we use $h_r(\beta,v)=h_r(\theta,v)$
from \eqref{eq:parity} and work with $S_n^\theta$. The threshold remains $\tfrac12\log\theta$.

By \eqref{eq:evenpowers}, $h_\infty(1/2)>\chi$, so
Corollary~\ref{cor:C} applies to $\mu_{\lambda,1/2}$. To prove
$h_\infty(3/8)>\chi$, we write the digits in base $\theta$ in
descending powers, numbering the positions from zero.
We keep the positions congruent to $0$ or $1$ modulo three and
condition on the other digits. The total and the fixed digits
determine the remaining digits. To see this, we compare two words
with the same fixed digits. At the first difference, we
divide by the corresponding power of $\theta$. The first
difference now has modulus one. The modulus of the sum of
all later differences is bounded by one of
\[
 \frac{\theta^{-1}+\theta^{-3}}{1-\theta^{-3}},\qquad
 \frac{\theta^{-2}+\theta^{-3}}{1-\theta^{-3}},
\]
depending on the position of the first difference. The larger
bound is less than one, since $\theta^3>\theta^2+2$ by
\eqref{eq:thetabounds}.

We write $H(v)=H_1(1-v,v)$ and $p_*=\max(v,1-v)$. At length $n$,
the number $b_n$ of retained digits is $2n/3+O(1)$. For each choice of the fixed digits, let $p$ be the conditional
distribution of $S_n^\theta$. Then
\[
 \max_z p(z)=p_*^{b_n},\qquad H_1(p)=b_n H(v).
\]
Averaging gives $\max_z p_n^\theta(z)\le p_*^{b_n}$ and, by
concavity of $H_1$, $H_1(p_n^\theta)\ge b_n H(v)$.
Consequently
\begin{equation}\label{eq:twoofthree}
      h_\infty(v)\ge-\tfrac23\log p_*,
             \qquad h_1(v)\ge\tfrac23 H(v).
\end{equation}
In particular, $h_\infty(3/8)\ge\tfrac23\log(8/5)>\chi$ since
$(8/5)^4>\theta^3$. Hence Corollary~\ref{cor:C} applies also to
$\mu_{\lambda,3/8}$.

\subsection{A lower bound for \texorpdfstring{$h_1(v)$}{h1(v)}}

We will show that $h_1(v)>\chi$ for $1/8\le v\le1/2$.
By Lemma~\ref{lem:crossing}, for each such $v$ there is
at most one $r\in(1,\infty)$ with $h_r(v)=\chi$.

\begin{lemma}\label{lem:biasmargin}
Let $\theta>1$ satisfy \eqref{eq:quartic} and set
$\beta=\sqrt\theta$. Then
\[
  h_1(v)=h_1(\beta,v)>\chi=\tfrac12\log\theta
  \qquad (1/8\le v\le1/2).
\]
\end{lemma}
\begin{proof}
Put $u=1723/1000$. By \eqref{eq:thetabounds}, $\theta<u$.
If $1/6\le v\le1/2$, monotonicity of $H$ and \eqref{eq:twoofthree} give
\[
 h_1(v)\ge\tfrac23 H(v)\ge\tfrac23 H(1/6)>\tfrac12\log u .
\]
The last inequality is equivalent to $6^{12}>5^{10}u^9$.
For the rest of the proof let $1/8\le v\le1/6$.

\stage{Step 1. The entropy increment}
We put $Z_0=0$ and
\[
          Z_n=\sum_{j=0}^{n-1}\theta^{-j}X_j\qquad(n\ge1).
\]
Since $\theta^{n-1}Z_n=S_n^\theta$, \eqref{eq:rates} and
\eqref{eq:parity} give
\[
 \frac{\HH(Z_n)}{n}=\frac{H_1(p_n^\theta)}{n}
 \longrightarrow h_1(\theta,v)=h_1(v).
\]
Given $X_0$, the law of $Z_n$ is a translate of the law of
$\theta^{-1}Z_{n-1}$. The chain rule yields
\[
 \HH(Z_n)+\HH(X_0\mid Z_n)=\HH(X_0,Z_n)=H(v)+\HH(Z_{n-1}).
\]
Thus
\begin{equation}\label{eq:digitincrement}
      \HH(Z_n)-\HH(Z_{n-1})=H(v)-\HH(X_0\mid Z_n).
\end{equation}

\stage{Step 2. The two possible first digits}
Let $n\ge4$. If $X_0=0$ then $Z_n\le 1/(\theta-1)$.
If $X_0=1$ then $Z_n\ge1$. Thus only on
$J=[1,1/(\theta-1)]$ can the same sum arise from both first digits.
We put $a_i=\Prob(X_0=i,\ Z_n\in J)$ for $i=0,1$.
The bounds in \eqref{eq:thetabounds} give
\[
 1+\theta^{-1}>\frac1{\theta-1},\qquad
 \frac{\theta^{-1}}{\theta-1}<1,\qquad
 \theta^{-1}+\frac{\theta^{-3}}{\theta-1}<1 .
\]
The first inequality excludes the prefix $11$ on $\{Z_n\in J\}$.
The other two exclude $00$ and $0100$, respectively.
Thus on $\{Z_n\in J\}$ we have
\[
 X_0=1\ \Longrightarrow\ X_1=0,\qquad
 X_0=0\ \Longrightarrow\ X_1=1,\ X_2+X_3\ge1 .
\]
Independence gives
\[
    a_1\le v(1-v)\le\frac5{36},\qquad
    a_0\le v(1-v)(2v-v^2)\le\frac{55}{1296}.
\]

\stage{Step 3. The conditional entropy}
For $z\in J$ with $\Prob(Z_n=z)>0$, let
$p_i=\Prob(X_0=i\mid Z_n=z)$ for $i=0,1$. We take $q_0=1/4$ and
$q_1=3/4$. Since $\log t\le t-1$ for $t>0$,
\[
 \sum_{\substack{0\le i\le1\\p_i>0}}p_i\log(q_i/p_i)
 \le\sum_{\substack{0\le i\le1\\p_i>0}}(q_i-p_i)\le0.
\]
Hence $H_1(p_0,p_1)\le-\sum_{i=0}^1 p_i\log q_i$.
Outside $J$ the conditional entropy vanishes. Averaging over
$Z_n$ gives
\[
      \HH(X_0\mid Z_n)\le a_0\log 4+a_1\log(4/3).
\]
Summing \eqref{eq:digitincrement} over the first $n$ lengths gives
\[
 \frac{\HH(Z_n)}n=H(v)-\frac1n\sum_{j=1}^n\HH(X_0\mid Z_j).
\]
The first three summands contribute $O(1/n)$ after division by $n$.
Let $n\to\infty$ and use $H(v)\ge H(1/8)$. We obtain
\begin{align*}
 h_1(v)
   &\ge H(1/8)-\frac{55}{1296}\log4-\frac5{36}\log(4/3)\\
   &=\frac{47}{162}\log2+\frac78\log(8/7)-\frac5{36}\log(4/3)
     >\tfrac12\log u .
\end{align*}
To verify the last inequality, we take $x>1$ and put $y=(x-1)/(x+1)$.
Integrating the geometric series for $2/(1-t^2)$ over $[0,y]$ gives
\[
   2(y+y^3/3)\le\log x\le 2\left(y+\frac{y^3}{3(1-y^2)}\right).
\]
These bounds give $\log2>0.69$, $\log(8/7)>2/15$,
$\log(4/3)<0.29$ and $\log u<0.545$.
Substitution gives the lower bound $2987/10800>0.545/2$.
\end{proof}

At $v=1/8$ the one-digit upper bound already gives
\begin{equation}\label{eq:smallbias}
       h_2(1/8)\le H_2(7/8,1/8)=\log(32/25)<\chi ,
\end{equation}
since $(32/25)^2<\theta$. By Lemma~\ref{lem:biasmargin} and
continuity at one, $h_{1+\varepsilon}(1/8)>\chi$ for some
$\varepsilon>0$. Thus by Theorem~\ref{thm:B} the density of
$\mu_{\lambda,1/8}$ belongs to $L^{1+\varepsilon}(\R)$ and its
square has infinite integral. By Lemma~\ref{lem:crossing}, the equation $h_r(1/8)=\chi$
has a unique solution $r_*>1$, and $1<r_*<2$.

\subsection{Proof of Theorem~\ref{thm:cutoffs}}\label{sec:proof-D}

\begin{proof}
\emph{(i) The biases $1/8$ and $1/2$.}
By \eqref{eq:smallbias} and Lemma~\ref{lem:biasmargin},
$h_2(1/8)<\chi<h_1(1/8)$. Continuity at one gives
$h_{1+\eps}(1/8)>\chi$ for some $0<\eps<1$.
Theorem~\ref{thm:B} gives an $L^{1+\eps}(\R)$ density but excludes
an $L^2(\R)$ density. At $v=1/2$, \eqref{eq:evenpowers} gives
$h_1(1/2)\ge h_\infty(1/2)>\chi$. We apply Corollary~\ref{cor:C}.

\smallskip
\emph{(ii) A prescribed finite endpoint.}
We fix $2<r<\infty$ and set
\[
     A_r=\{v\in[1/8,3/8]:h_r(v)\ge\chi\}.
\]
This set is closed by continuity in $v$. By \eqref{eq:smallbias}
and \eqref{eq:twoofthree},
\[
 h_r(1/8)\le h_2(1/8)<\chi,\qquad
 h_r(3/8)\ge h_\infty(3/8)>\chi.
\]
Hence $A_r$ excludes $1/8$ and contains a left neighbourhood of
$3/8$. \phantomsection\label{idx:threshold}We put $v_r=\min A_r$.
Then $1/8<v_r<3/8$ and $h_r(v_r)=\chi$. Indeed, if $h_r(v_r)>\chi$, then by continuity
$h_r(v)>\chi$ for some $v\in(1/8,v_r)$,
contradicting $v_r=\min A_r$.

By Lemma~\ref{lem:biasmargin}, $h_1(v_r)>\chi$.
Lemma~\ref{lem:crossing} gives
\[
 h_s(v_r)>\chi\quad(1\le s<r),\qquad
 h_s(v_r)<\chi\quad(r<s<\infty).
\]
By Theorem~\ref{thm:A}, $\mu_{\lambda,v_r}$ has a density
$f_r\in L^1(\R)$. Since $h_r(v_r)=\chi$, the inequalities above
and Theorem~\ref{thm:B} imply that, for $1<s<\infty$,
$f_r\in L^s(\R)$ if and only if $s<r$.
At $s=r$, \eqref{eq:strictmerge} gives
$H_r(1-v_r,v_r)>h_r(v_r)=\chi$.
In fact, the necessary condition \eqref{eq:weakpower} holds
strictly at every finite length, even though $f_r\notin L^r(\R)$.
Fix $n\ge1$.
To see this, prepend $n-1$ zeros to each of $100000001$ and
$001010100$ and append zeros to reach a common length $kn\ge n+8$.
The first blocks of length $n$ have different values, yet the
two totals agree. Thus summing the $k$ block values with their
respective powers of $\beta$ merges two positive masses of
$p_{n,v_r}^{\otimes k}$. By \eqref{eq:split},
\[
 kn\chi=knh_r(v_r)\le H_r(p_{kn,v_r})<kH_r(p_{n,v_r}).
\]
\smallskip
\emph{(iii) The limit of the biases.}
For $2<r<t<\infty$, monotonicity in the order gives $A_t\subseteq A_r$.
Since $h_t(v_r)<\chi$, we have $v_r\notin A_t$. Thus $v_r<v_t$.
We write $v_\infty=\lim_{r\to\infty}v_r\le3/8$. By \eqref{eq:minlimit},
\[
           0\le\chi-h_\infty(v_r)\le\frac{\log2}{r-1}.
\]
By continuity, $h_\infty(v_\infty)=\chi$.
Since $h_\infty(3/8)>\chi$, we have $v_\infty<3/8$.
Lemma~\ref{lem:biasmargin} and Corollary~\ref{cor:C} give a density
in every $L^s(\R)$ with $1\le s<\infty$.
\end{proof}

\clearpage
\phantomsection
\addcontentsline{toc}{section}{Index of Mathematical Terms}
\section*{Index of Mathematical Terms}
\begingroup
\normalsize
\setlength{\tabcolsep}{0pt}
\renewcommand{\arraystretch}{1.16}
\setlength{\aboverulesep}{3pt}
\setlength{\belowrulesep}{3pt}
\newcommand{\TermHead}[1]{%
  {\sffamily\bfseries\fontsize{9.5}{11}\selectfont\color{sea}#1}}
\newcommand{\TermGuide}{%
  \noalign{\vskip 1.5pt{\color{ink!23}\hrule height .35pt}\vskip 1.5pt}}
\noindent
\color{ink}%
\begin{tabular}{@{}w{l}{.47\linewidth}
  >{\color{black}}w{l}{.25\linewidth}
  w{r}{.12\linewidth}w{r}{.16\linewidth}@{}}
\toprule[.85pt]
\TermHead{Term}&\TermHead{Notation}&\TermHead{Sec.}&\TermHead{Page}\\
\midrule[.45pt]
\TermEntry{Absolute continuity}{\mu_{\lambda,v}\ll dx}{thm:A}{sec:main}
\TermEntry{Algebraic unit}{\beta}{lem:split}{sec:split}
\TermEntry{Bernoulli convolution}{\mu_{\lambda,v}}{eq:series}{sec:main}
\TermEntry{Bernoulli parameter}{v}{eq:series}{sec:main}
\TermEntry{Block probabilities}{P_i(z)}{idx:block}{sec:dimension}
\TermGuide
\TermEntry{Character}{\varphi_h}{eq:coefficients}{sec:paths}
\TermEntry{Column}{x}{idx:rows}{sec:paths}
\TermEntry{Conditional distribution}{\nu_\omega}{eq:condcoef}{sec:square}
\TermEntry{Conditional entropy}{\HH(B\mid C)}{idx:conditional}{sec:necessity}
\TermEntry{Contraction ratio}{\lambda}{eq:series}{sec:main}
\TermGuide
\TermEntry{Convolution operator}{T_t}{idx:smooth}{sec:rest}
\TermEntry{Entropy of $(e_0,\ldots,e_{h-1})$}{\HH(E_h)}{eq:det}{sec:det}
\TermEntry{Entropy rate}{h_r(v)}{eq:rates}{sec:main}
\TermEntry{Exact overlap}{S_n^\beta}{idx:words}{sec:main}
\TermEntry{Fourier coefficient}{b_h(v)}{eq:coefficients}{sec:paths}
\TermGuide
\TermEntry{Fourier product}{\lvert b_h(v)\rvert^2}{eq:fourierproduct}{sec:paths}
\TermEntry{Fractional moment}{\E Z_\omega^p}{lem:average}{sec:conditional}
\TermEntry{Frequency set}{E_K}{eq:phaseweight}{sec:paths}
\TermEntry{Interval for $S$ given $S_n^\beta=z$}{J_{n,z}}{idx:interval}{sec:main}
\TermEntry{Inverse multiplier}{G_t}{eq:inverse-smoothing}{sec:rest}
\TermGuide
\TermEntry{$L^q$ dimension}{D_q(\nu)}{eq:dimensiondef}{sec:dimension}
\TermEntry{List of pairs $(D_i,e_i)$}
{\mathcal U_R}{idx:list}{sec:list}
\TermEntry{Maximal interval in $\Gamma$}{[v_i,t_i)}{idx:cover}{sec:record}
\TermEntry{Minimal polynomial}{P}{idx:poly}{sec:split}
\TermEntry{Phase sum}{C(h)}{eq:phaseweight}{sec:paths}
\TermGuide
\TermEntry{Pisot number}{\beta}{idx:pisot}{sec:necessity}
\TermEntry{Prescribed threshold $r$}{v_r=\min A_r}{idx:threshold}{sec:examples}
\TermEntry{Probability of equal sums}{m_i^0}{idx:block}{sec:dimension}
\TermEntry{Product array}{\cP}{idx:product}{sec:add}
\TermEntry{Pure type}{\mu_{\lambda,v}}{lem:positivity}{sec:necessity}
\TermGuide
\TermEntry{Record count}{D}{idx:code}{sec:record}
\TermEntry{R\'enyi entropy}{H_r}{idx:entropy}{sec:main}
\TermEntry{R\'enyi entropy of order $\infty$}{H_\infty(P)}{idx:entropy}{sec:main}
\TermEntry{Row}{\mathcal X}{idx:rows}{sec:paths}
\TermEntry{Salem number}{\beta}{idx:sal}{sec:main}
\TermGuide
\TermEntry{Shannon entropy}{H_1}{idx:entropy}{sec:main}
\TermEntry{Signed translates}{s_i,\epsilon_i}{eq:copies}{sec:add}
\TermEntry{Square estimate}{M_\sigma}{eq:weighted}{sec:square}
\bottomrule[.65pt]
\end{tabular}
\par
\endgroup
\clearpage

\subsection*{Funding}
G.~C. is supported by the National Natural Science Foundation of China (NSFC), grant no.~12371126.
X.~F. is supported by the National Science and Technology Council (NSTC), Taiwan, grant no.~114-2115-M-A49-003-MY3.

\subsection*{Use of AI}
The research began before the AI age, and the current proof was developed by the authors over an extended period, during which conversations with OpenAI's ChatGPT (including GPT-4, GPT-4o, GPT-o3, GPT-4.1, GPT-5, GPT-5.1, GPT-5.2, GPT-5.3, GPT-5.4, GPT-5.5, GPT-5.6, GPT-6, GPT-6.1, GPT-6.2, and GPT-6.3) assisted with language editing, \LaTeX{} formatting, and localized mathematical development.
The authors have written the manuscript and take full responsibility for its content.

\phantomsection
\addcontentsline{toc}{section}{References}
\begingroup
\small
\setlength{\parskip}{1pt}

\endgroup

\bigskip
\begingroup
\small
\raggedright
\interlinepenalty=10000
\noindent\textbf{Guozheng Cheng}\hfill\texttt{gzhcheng@dlut.edu.cn}\par\nobreak\noindent School of Mathematical Sciences, Dalian University of Technology, Dalian, 116024, P. R. China\par\medskip
\noindent\textbf{Xiang Fang}\hfill\texttt{xfang@nycu.edu.tw}\par\nobreak\noindent Department of Applied Mathematics, National Yang Ming Chiao Tung University, Hsinchu, 300093, Taiwan\par\medskip
\noindent\textbf{Xueqing Ma}\hfill\texttt{maxueqing4680@mail.dlut.edu.cn}\par\nobreak\noindent School of Mathematical Sciences, Dalian University of Technology, Dalian, 116024, P. R. China\par\medskip
\noindent\textbf{Hongli Zhang}\hfill\texttt{zhanghongli1@mail.dlut.edu.cn}\par\nobreak\noindent School of Mathematical Sciences, Dalian University of Technology, Dalian, 116024, P. R. China\par\medskip
\endgroup

\end{document}